\documentclass[12pt]{article}
\usepackage{graphicx}
\usepackage{amsmath,amsthm,amssymb,enumerate}
\usepackage{euscript,mathrsfs}
\IfFileExists{yfonts.sty}{\usepackage{yfonts}}{}
\usepackage{color}
\IfFileExists{dsfont.sty}{\usepackage{dsfont}}{\let\mathds\mathbf}
\usepackage[left=2cm,right=2cm,top=3.5cm,bottom=3.5cm]{geometry}
\usepackage[framemethod=tikz]{mdframed}
\usepackage{bm}
\IfFileExists{soul.sty}{\usepackage{soul}}{}
\usepackage{float}
\usepackage{tikz}
\usetikzlibrary{decorations.pathreplacing,arrows.meta}
\usepackage{hyperref}
\allowdisplaybreaks

\usepackage{comment}

\catcode`\@=11 \@addtoreset{equation}{section}

\catcode`\@=12

\newtheorem{Theorem}{Theorem}[section]
\newtheorem{Proposition}[Theorem]{Proposition}
\newtheorem{Lemma}[Theorem]{Lemma}
\newtheorem{Corollary}[Theorem]{Corollary}

\newtheorem{Definition}[Theorem]{Definition}

\newtheorem{Remark}[Theorem]{Remark}

\newcommand{\bTheorem}[1]{
\begin{Theorem} \label{T#1} }
\newcommand{\eT}{\end{Theorem}}

\newcommand{\bProposition}[1]{
\begin{Proposition} \label{P#1}}
\newcommand{\eP}{\end{Proposition}}

\newcommand{\bLemma}[1]{
\begin{Lemma} \label{L#1} }
\newcommand{\eL}{\end{Lemma}}

\newcommand{\bCorollary}[1]{
\begin{Corollary} \label{C#1} }
\newcommand{\eC}{\end{Corollary}}

\newcommand{\bRemark}[1]{
\begin{Remark} \label{R#1} }
\newcommand{\eR}{\end{Remark}}

\newcommand{\bDefinition}[1]{
\begin{Definition} \label{D#1} }
\newcommand{\eD}{\end{Definition}}

\newcommand{\bfvarphi}{\boldsymbol{\varphi}}

\newcommand{\bFormula}[1]{
\begin{equation} \label{#1}}
\newcommand{\eF}{\end{equation}}

\newcommand{\Ov}[1]{\overline{#1}}

\newcommand{\vr}{\varrho}

\newcommand{\vt}{\vartheta}
\newcommand{\vu}{\vc{u}}

\newcommand{\vc}[1]{{\bf #1}}
\newcommand{\Ome}{\Omega_\ep}

\newcommand{\Div}{{\rm div}_x}
\newcommand{\Grad}{\nabla_x}

\newcommand{\dx}{\,{\rm d} {x}}

\newcommand{\dt}{\,{\rm d} t }

\newcommand{\vU}{\vc{U}}

\newcommand{\dxdt}{\dx  \dt}

\newcommand{\pt}{\partial_t}

\newcommand{\ep}{\varepsilon}

\newcommand{\R}{\mathbb{R}}

\newcommand{\rH}{\hat{\vr}}
\newcommand{\tH}{\hat{\vt}}
\newcommand{\uH}{\hat{\vc{u}}}
\newcommand{\pH}{\hat{p}}
\newcommand{\sH}{\hat{s}}
\newcommand{\eH}{\hat{e}}
\newcommand{\gH}{\hat{g}}
\def\softd{{\leavevmode\setbox1=\hbox{d}%
	\hbox to 1.05\wd1{d\kern-0.4ex{\char039}\hss}}}
	\definecolor{Cgrey}{rgb}{0.85,0.85,0.85}
	\definecolor{Cblue}{rgb}{0.50,0.85,0.85}
	\definecolor{Cred}{rgb}{1,0,0}
	\definecolor{fancy}{rgb}{0.10,0.85,0.10}

	\newcommand\Cbox[2]{%
\newbox\contentbox%
\newbox\bkgdbox%
\setbox\contentbox\hbox to \hsize{%
	\vtop{
		\kern\columnsep
		\hbox to \hsize{%
			\kern\columnsep%
			\advance\hsize by -2\columnsep%
			\setlength{\textwidth}{\hsize}%
			\vbox{
				\parskip=\baselineskip
				\parindent=0bp
				#2
			}%
			\kern\columnsep%
		}%
		\kern\columnsep%
	}%
}%
\setbox\bkgdbox\vbox{
	\color{#1}
	\hrule width  \wd\contentbox %
	height \ht\contentbox %
	depth  \dp\contentbox
	\color{black}
}%
\wd\bkgdbox=0bp%
\vbox{\hbox to \hsize{\box\bkgdbox\box\contentbox}}%
\vskip\baselineskip%
}

\makeatletter

\def\XXint#1#2#3{{\setbox0=\hbox{$#1{#2#3}{\int}$}
	\vcenter{\hbox{$#2#3$}}\kern-.5\wd0}}
	
	\makeatother
	
	\mdfdefinestyle{MyFrame}{%
linecolor=black,
outerlinewidth=1pt,
roundcorner=5pt,
innertopmargin=\baselineskip,
innerbottommargin=\baselineskip,
innerrightmargin=10pt,
innerleftmargin=10pt,
backgroundcolor=white!20!white}

	\newif\ifshowmarks \showmarkstrue
	\ifshowmarks\else \fi

	\hypersetup{hidelinks}
	\newcommand{\draftcitekey}[2][]{[\textnormal{#2}\if\relax\detokenize{#1}\relax\else, #1\fi]}
	\IfFileExists{ref.bib}{}{\let\cite\draftcitekey}
	
\begin{document}


\title{The incompressible limit for the Rayleigh--B\'enard convection problem}

\author{Nilasis Chaudhuri\thanks{Institute of Applied Mathematics and Mechanics, Faculty of Mathematics, Informatics and Mechanics, University of Warsaw, ul. Banacha 2, 02-097 Warsaw, Poland. Email: \texttt{nchaudhuri@mimuw.edu.pl}}
	\and Mahendranath Perisetti\thanks{Institute of Mathematics of the Czech Academy of Sciences, \v{Z}itn\'a 25, 115 67 Praha 1, Czech Republic. Email: \texttt{perisetti@math.cas.cz, mahendranathuoh@gmail.com}}}

\date{}

\maketitle

\bigskip


\begin{abstract}
	Bella, Feireisl and Oschmann (Comm. Math. Phys. \textbf{403}, 2023) showed that the incompressible limit of the Rayleigh--B\'enard problem on $\mathbb{T}^{d-1}\times(0,1)$ gives rise to a non-local boundary condition for the temperature deviation. We show that this non-local term disappears when the horizontal period tends to infinity, at an arbitrary rate, as the Mach number vanishes. We consider weak solutions of the Navier--Stokes--Fourier system with Mach number $\varepsilon$, Froude number $\sqrt{\varepsilon}$ and compactly supported temperature perturbations of order $\varepsilon$ on the plates. For well-prepared initial data, we establish local strong convergence to the standard Oberbeck--Boussinesq system on $\mathbb{R}^{d-1}\times(0,1)$, $d=2,3$, on the whole lifespan of its strong solution. The proof uses a relative energy estimate uniform in the horizontal period and requires no decay rate of the limit solution at horizontal infinity.
\end{abstract}


\medskip


\bigskip

\section{Introduction}
\label{intro}

The Rayleigh--B\'enard problem describes a fluid confined between two horizontal plates and heated from below. When the temperature difference between the plates exceeds a critical value, the conduction state becomes unstable and convection cells appear. It is a classical model of thermally driven flows, see the monograph of Chandrasekhar \cite{Chandra}. It is studied extensively in physics, also with additional effects such as rotation, see e.g. Ecke and Shishkina \cite{EcSh}.

\paragraph{Compressible fluid: Navier--Stokes--Fourier system.} 
The compressible counterpart of the Rayleigh--B\'enard problem is the Navier--Stokes--Fourier system for the density $\vr$, the temperature $\vt$ and the velocity $\vu$ of a viscous and heat conducting fluid. The fluid occupies the layer
\[
\Omega_D := D \times (0,1), \qquad D = \mathbb{T}^{d-1} \ \mbox{or} \ D = \R^{d-1}, \qquad \partial \Omega_D = D \times \{ 0, 1 \} .
\]
In the non-dimensional form, the system reads
\begin{equation} \label{I:NSF}
	\begin{aligned}
		\pt \vr + \Div (\vr \vu) &= 0, \\
		\pt (\vr \vu) + \Div (\vr \vu \otimes \vu) + \frac{1}{\mathrm{Ma}^2} \Grad p(\vr, \vt) &= \Div \mathbb{S}(\vt, \Grad \vu) + \frac{1}{\mathrm{Fr}^2} \vr \Grad G, \\
		\pt (\vr e(\vr, \vt)) + \Div (\vr e(\vr, \vt) \vu) + \Div \vc{q}(\vt, \Grad \vt) &= \mathrm{Ma}^2 \, \mathbb{S}(\vt, \Grad \vu) : \Grad \vu - p(\vr, \vt) \Div \vu,
	\end{aligned}
\end{equation}
with the no-slip condition for the velocity and the temperature prescribed on the plates,
\begin{equation} \label{I:BC}
	\vu|_{\partial \Omega_D} = 0, \qquad \vt|_{\partial \Omega_D} = \vt_B .
\end{equation}
Here $G = G(z)$ is the gravitational potential, $\mathrm{Ma}$ is the Mach number, the ratio between the fluid velocity and the speed of sound, and $\mathrm{Fr}$ is the Froude number, the ratio between inertial and gravitational forces. Heat enters and leaves the fluid through the plates, so the fluid is an open system in the sense of Feireisl and Novotn\'y \cite{FeiNovOpen}. A concept of weak solution for \eqref{I:NSF}, \eqref{I:BC} was developed only recently by Chaudhuri and Feireisl \cite{ChauFei} and Feireisl and Novotn\'y \cite{FeiNovOpen}. The stability of equilibria was studied by Feireisl, Lu and Sun \cite{FLS}.

\paragraph{Oberbeck--Boussinesq system.} In the classical formulation of the Rayleigh--B\'enard problem, the fluid is incompressible, and its motion is described by the Oberbeck--Boussinesq system for the velocity $\vU$, the temperature deviation $\Theta$ and the pressure $\Pi$:
\begin{equation} \label{OB}
	\begin{aligned}
		\Div \vU &= 0, \\
		\Ov{\vr} \big( \pt \vU + \vU \cdot \Grad \vU \big) + \Grad \Pi &= \Ov{\mu} \Delta \vU - \Ov{\vr} \alpha \Theta \Grad G, \\
		\Ov{\vr} \, \Ov{c}_p \big( \pt \Theta + \vU \cdot \Grad \Theta \big) - \Ov{\vr} \Ov{\vt} \alpha \vU \cdot \Grad G &= \Ov{\kappa} \Delta \Theta,
	\end{aligned}
\end{equation}
with constant coefficients given in Section \ref{RE}. The density is constant, except in the gravity term. There, the density variation is replaced by $- \Ov{\vr} \alpha \Theta$, proportional to the (negative) temperature deviation. This is the Oberbeck--Boussinesq relation. The resulting buoyancy force drives the convection. The Oberbeck--Boussinesq system is widely used in geophysics and meteorology \cite{Gill, Pedlosky, Majda} and in numerical simulations \cite{Klein2001}.

System \eqref{OB} is expected to be the singular limit of \eqref{I:NSF} as $\mathrm{Ma}, \mathrm{Fr} \to 0$. The formal derivation is classical, see Zeytounian \cite{Zeyt}. Here the stratification is weak, $\mathrm{Ma} = \ep$, $\mathrm{Fr} = \ep^{1/2}$. The hydrostatic density differs from a constant only by $O(\ep)$, and no anelastic effects appear. Strong stratification, with $\mathrm{Ma}$ and $\mathrm{Fr}$ of the same order, leads to a different limit, see Basari\'c et al. \cite{BBFOT}.\par 
Most of the mathematical theory concerns a thermally insulated fluid, where the heat flux vanishes on the boundary, $\vc{q} \cdot \vc{n}|_{\partial \Omega_D} = 0$. The existence of global weak solutions goes back to Lions \cite{Lions98} for barotropic fluids, and to Feireisl \cite{Fei04} and Feireisl and Novotn\'y \cite{FeNo6A} for the full Navier--Stokes--Fourier system. The low Mach number limit is classical for smooth solutions, see Klainerman and Majda \cite{KlMa81}, Schochet \cite{Sch86}, M\'etivier and Schochet \cite{MeSch01}, and Alazard \cite{Alazard} for the full Navier--Stokes equations. For weak solutions of barotropic fluids, see Lions and Masmoudi \cite{LiMa98} and Desjardins, Grenier, Lions and Masmoudi \cite{DGLM99}. For weak solutions of the Navier--Stokes--Fourier system with conservative boundary conditions, the Oberbeck--Boussinesq limit was justified by Feireisl and Novotn\'y \cite{FeNoOB09}, \cite[Chapter 5]{FeNo6A}. \par

For the Rayleigh--B\'enard problem \eqref{I:NSF}, \eqref{I:BC}, the picture is different. Bella, Feireisl and Oschmann \cite{BeFeOs} studied the limit in a horizontally periodic layer of fixed size, $D = \mathbb{T}^{d-1}$. Surprisingly, the limit is not the standard Oberbeck--Boussinesq system. The temperature satisfies an additional non-local boundary condition, see \cite[Theorem 4.1]{BeFeOs}. Fanelli and Feireisl \cite{FaneFeir} found the same type of term for ill-prepared data in a bounded cavity.

The non-local term is a mean pressure effect. In a closed container, the heat entering through the plates changes the mean temperature, and hence the mean pressure of the whole fluid. This change is felt everywhere at once. It equals the total heat flux through the plates divided by the volume, see \eqref{FL:nonlocal}. In physics, however, the layer is usually very wide compared with its height, and the problem is posed on the infinite layer, $D = \R^{d-1}$. This raises the following questions: 
\begin{itemize}
	\item Is the non-local term a genuine feature of thermal convection, or an effect of the bounded geometry?
	\item If the layer becomes wide as the Mach number vanishes, does the non-local term disappear? Is a relation between the width of the layer and the Mach number needed?
	\item Can the standard Oberbeck--Boussinesq system on the infinite layer be obtained as a limit of weak solutions, without a decay rate of the limit solution at infinity?
\end{itemize}

		%

We show that the presence of the non-local term is an effect of the geometry. On a layer of width $L_\ep \to \infty$, at an arbitrary rate, it disappears. The limit is the standard Oberbeck--Boussinesq system on the infinite layer, and no decay rate of the limit solution is needed.

\paragraph{Approach.} We do not start from the infinite layer. The existence theory of weak solutions with Dirichlet data for the temperature \cite{ChauFei}, \cite{FeiNovOpen} is available on bounded domains. We therefore approximate the infinite layer by the expanding periodic layers
\[
\Ome = \mathbb{T}^{d-1}_{L_\ep} \times (0,1), \qquad L_\ep \to \infty \ \mbox{as} \ \ep \to 0 .
\]
The Navier--Stokes--Fourier system is solved on $\Ome$, while the limit system lives on $\Omega = \R^{d-1} \times (0,1)$. The heating on the plates is localized, and the two plates carry independent temperature profiles. For well-prepared initial data, the weak solutions converge to the strong solution of the standard Oberbeck--Boussinesq system, uniformly in time, on every bounded part of the layer.

Expanding domains were used before by Feireisl, Ne\v{c}asov\'a and Sun \cite{FeiNecSun14} in the inviscid incompressible limit, where the large domain helps to control the acoustic waves. Here, the large domain plays a different role. It removes the non-local term. Singular limits of rotating compressible fluids were studied in \cite{CDGG}, \cite{FGGN}, \cite{FeNo14}, \cite{DFSW}, \cite{FGSG}. We do not consider rotation here.

The paper is organized as follows. Section \ref{f} states the problem. Section \ref{RE} gives the hypotheses, the weak solutions, the main result, Theorem \ref{MT}, and the relative energy inequality. Section \ref{UB} gives the uniform bounds. Section \ref{CV} contains the convergence proof. The Appendix contains the formal asymptotic analysis and the proofs of the auxiliary results.

\subsection{Problem formulation}
\label{f}

Let $d = 2,3$ and $x = (x_h, z)$. The fluid occupies
\begin{equation} \label{f:dom}
	\Ome := \mathbb{T}^{d-1}_{L_\ep} \times (0,1), \qquad
	\mathbb{T}^{d-1}_{L_\ep} := \Big( [-L_\ep, L_\ep] \big|_{\{ -L_\ep, L_\ep \}} \Big)^{d-1}, \qquad
	L_\ep \to \infty \ \mbox{as} \ \ep \to 0 .
\end{equation}
Functions on $\Ome$ are $2 L_\ep$-periodic in $x_h$, $|\Ome| = (2 L_\ep)^{d-1}$, and $\partial \Ome = \mathbb{T}^{d-1}_{L_\ep} \times \{ 0, 1 \}$.

\paragraph{Equations.} With $\mathrm{Ma} = \ep$ and $\mathrm{Fr} = \ep^{1/2}$, system \eqref{I:NSF} reads
\begin{align}
	\pt \vr + \Div (\vr \vu) &= 0, \label{NSF1}\\
	\pt (\vr \vu) + \Div (\vr \vu \otimes \vu) + \frac{1}{\ep^2} \Grad p(\vr, \vt)
	&= \Div \mathbb{S}(\vt, \Grad \vu) + \frac{1}{\ep} \vr \Grad G, \label{NSF2}\\
	\pt (\vr e(\vr, \vt)) + \Div (\vr e(\vr, \vt) \vu) + \Div \vc{q}(\vt, \Grad \vt)
	&= \ep^2 \mathbb{S}(\vt, \Grad \vu) : \Grad \vu - p(\vr, \vt) \Div \vu, \label{NSF3}
\end{align}
with $G = G(z) \in C^2[0,1]$. The viscous stress is given by Newton's law
\begin{equation} \label{NR}
	\mathbb{S}(\vt, \Grad \vu) = 2 \mu(\vt) \Big( \mathbb{D}_x \vu - \frac{1}{d} \Div \vu \, \mathbb{I} \Big) + \eta(\vt) \Div \vu \, \mathbb{I},
	\qquad
	\mathbb{D}_x \vu = \frac{1}{2} \big( \Grad \vu + \Grad^t \vu \big),
\end{equation}
and the heat flux by Fourier's law
\begin{equation} \label{FL}
	\vc{q}(\vt, \Grad \vt) = - \kappa(\vt) \Grad \vt .
\end{equation}
The hypotheses on $\mu$, $\eta$ and $\kappa$ are given in Section \ref{cr}. The pressure $p$, the internal energy $e$ and the entropy $s$ satisfy Gibbs' equation
\begin{equation} \label{Gib}
	\vt D s = D e + p D \Big( \frac{1}{\vr} \Big) .
\end{equation}
For weak solutions, the internal energy equation \eqref{NSF3} is replaced by the entropy inequality
\begin{equation} \label{NSF4}
	\pt (\vr s) + \Div (\vr s \vu) + \Div \Big( \frac{\vc{q}}{\vt} \Big)
	\geq \frac{1}{\vt} \Big( \ep^2 \mathbb{S}(\vt, \Grad \vu) : \Grad \vu - \frac{\vc{q} \cdot \Grad \vt}{\vt} \Big) .
\end{equation}
For smooth solutions, \eqref{NSF3} is equivalent to \eqref{NSF4} with equality.

\paragraph{Boundary conditions.} As in \eqref{I:BC}, the velocity satisfies the no-slip condition, and the temperature is prescribed on the plates:
\begin{equation} \label{BC:Vel}
	\vu|_{\partial \Ome} = 0,
\end{equation}
\begin{equation} \label{BC:Temp}
	\vt|_{\partial \Ome} = \vt_B := \Ov{\vt} + \ep \Theta_B, \qquad
	\Theta_B(x_h, 0) = \Theta^0_B(x_h), \qquad \Theta_B(x_h, 1) = \Theta^1_B(x_h),
\end{equation}
with a constant $\Ov{\vt} > 0$ and
\begin{equation} \label{BC:data}
	\Theta^0_B, \ \Theta^1_B \in C^3_c \big( (-\ell, \ell)^{d-1} \big), \qquad \ell > 0 \ \mbox{fixed}, \qquad L_\ep \geq 2 \ell .
\end{equation}
We assume no relation between $\Theta^0_B$ and $\Theta^1_B$. Both are identified with their $2 L_\ep$-periodic extensions.

\paragraph{Limit system.} The expected limit is the Oberbeck--Boussinesq system \eqref{OB} on the infinite layer
\begin{equation} \label{f:Omega}
	\Omega := \R^{d-1} \times (0,1),
\end{equation}
for the unknowns $\vU = \vU(t,x)$, $\Theta = \Theta(t,x)$, $\Pi = \Pi(t,x)$, $(t,x) \in (0,T) \times \Omega$, with the initial, boundary and far-field conditions
\begin{align}
	\vU|_{\partial \Omega} = 0, \qquad \Theta|_{z = 0} = \Theta^0_B, \qquad \Theta|_{z = 1} = \Theta^1_B, \qquad
	\vU(0, \cdot) = \vU_0, \qquad \Theta(0, \cdot) = \Theta_0 , \label{OB:bc} \\
	\vU(t, x_h, z) \to 0, \qquad \Theta(t, x_h, z) \to 0 \qquad \mbox{as} \ |x_h| \to \infty . \label{OB:fc-intro}
\end{align}
The constants $\alpha$ and $\Ov{c}_p$ are given in \eqref{FL:alpha}, $\Ov{\mu} = \mu(\Ov{\vt})$ and $\Ov{\kappa} = \kappa(\Ov{\vt})$. In the main result, the far-field condition \eqref{OB:fc-intro} is understood in the sense of integrability, see Section \ref{MT:sec}. In contrast with \cite{BeFeOs}, the limit system contains no non-local term.

\paragraph{Why the non-local term disappears.} We send $\ep \to 0$ and $L_\ep \to \infty$ together. There is no intermediate limit on a domain of fixed size. In both settings, the low Mach number limit makes the pressure fluctuation constant in space, $\Ov{p}_\vr R + \Ov{p}_\vt \Theta = \chi_\ep(t)$, see \eqref{FL:split}. Averaging over $\Ome$ and using the conservation of mass gives the mean pressure relation \eqref{FL:chi1},
\[
\chi_\ep(t) - \chi_\ep(0) = \frac{\Ov{p}_\vt}{|\Ome|} \int_{\Ome} \big( \Theta(t, \cdot) - \Theta(0, \cdot) \big) \dx .
\]
On a domain of fixed size, as in \cite{BeFeOs}, the heat supplied through the plates changes the mean temperature by $O(1)$. The mean pressure follows, and $\chi_\ep'$ survives as the non-local term \eqref{FL:nonlocal}. Here the heating is localized, and the energy bound \eqref{FL:unifL2} is uniform in $L_\ep$. This gives
\[
|\chi_\ep(t) - \chi_\ep(0)| \leq \frac{C}{|\Ome|^{1/2}} \big\| \Theta(t, \cdot) - \Theta(0, \cdot) \big\|_{L^2(\Ome)} \leq C L_\ep^{- \frac{d-1}{2}} \to 0 .
\]
Physically, the far part of the wide layer acts as a reservoir. The heat spreads over a large mass of fluid, and the mean pressure does not change. In the rigorous proof, the same mean appears over the cut-off region of size $\lambda_\ep^{d-1}$, see \eqref{CV:varpi} and Lemma \ref{CV:Lmean}.

\paragraph{Main new points.}
\begin{itemize}
	\item Only $\ep \to 0$ and $L_\ep \to \infty$ are assumed, at any rate and with no relation between them. Formally, $\chi_\ep = O\big(L_\ep^{-\frac{d-1}{2}}\big)$, see \eqref{FL:chirate}.
	\item All estimates are independent of the size of the domain. The reference density is the hydrostatic profile, and the reference temperature is a periodic harmonic lifting, exponentially close to the lifting on the infinite layer.
	\item The limit solution is not periodic, and no decay rate is assumed. We cut it off at a horizontal distance $\lambda_\ep \to \infty$, e.g.\ $\lambda_\ep = \min\{ L_\ep/2, \ep^{-1/2} \}$. A corrector, built with the Bogovskii operator on boxes of size $\lambda_\ep$, describes the small compression of the fluid created by heating. Its cost $\lambda_\ep$ is compensated by $\ep \lambda_\ep \to 0$.
\end{itemize}

\section{Mathematical setting, main result and relative energy}
\label{ms}\label{RE}

\subsection{Constitutive relations}
\label{cr}

\paragraph{Equation of state.} As in Feireisl and Novotn\'y \cite{FeNo6A}, the pressure is
\begin{equation} \label{pressure0}
	p(\vr, \vt) = p_m(\vr, \vt) + p_r(\vt),
\end{equation}
\begin{equation} \label{pressure}
	p_m(\vr, \vt) = \vt^{\frac{5}{2}} P(Z), \qquad p_r(\vt) = \frac{a}{3} \vt^4, \qquad a > 0, \qquad Z = \frac{\vr}{\vt^{\frac{3}{2}}} .
\end{equation}
Here $p_m = \frac{2}{3} \vr e_m$ is the pressure of a monoatomic gas and $p_r$ is the radiation pressure \cite{BATT}. Gibbs' equation \eqref{Gib} gives the internal energy and the entropy
\begin{equation} \label{internal energy0}
	e(\vr, \vt) = e_m(\vr, \vt) + e_r(\vr, \vt), \qquad
	e_m(\vr, \vt) = \frac{3}{2} \frac{\vt^{\frac{5}{2}}}{\vr} P(Z), \qquad e_r(\vr, \vt) = \frac{a}{\vr} \vt^4,
\end{equation}
\begin{equation} \label{entropy0}
	s(\vr, \vt) = \mathcal{S}(Z) + \frac{4a}{3} \frac{\vt^3}{\vr}, \qquad
	\mathcal{S}'(Z) = - \frac{3}{2} \frac{\frac{5}{3} P(Z) - P'(Z) Z}{Z^2} .
\end{equation}
The specific heat at constant volume is
\[
c_v(\vr, \vt) = \partial_\vt e(\vr, \vt) = \frac{9}{4} \frac{\frac{5}{3} P(Z) - P'(Z) Z}{Z} + \frac{4a}{\vr} \vt^3 .
\]
Thermodynamic stability, $\partial_\vr p > 0$ and $c_v > 0$, holds if
\begin{equation} \label{c2}
	P'(Z) > 0, \qquad \frac{\frac{5}{3} P(Z) - P'(Z) Z}{Z} > 0, \qquad Z > 0,
\end{equation}
cf. \cite[Chapter 4, Section 2.4]{MURU}. The third law of thermodynamics \cite{BEL1}, \cite{BEL2} reads
\begin{equation} \label{3rdlaw}
	\mathcal{S}(Z) \to 0 \ \mbox{as} \ Z \to \infty .
\end{equation}
We strengthen \eqref{c2} to
\begin{equation} \label{c2a}
	0 < \frac{\frac{5}{3} P(Z) - P'(Z) Z}{Z} < \Ov{P}, \qquad Z > 0 .
\end{equation}
In the non-degenerate regime, $P(Z) \approx Z$ (Boyle--Mariotte law). This motivates
\begin{equation} \label{c2b}
	P \in C^2[0, \infty), \qquad P(0) = 0, \qquad P''(0) = 0, \qquad \frac{P(Z)}{Z} \geq \underline{P} > 0, \quad Z > 0,
\end{equation}
which implies
\begin{equation} \label{c2ba}
	P'(0) > 0 .
\end{equation}
Finally, we assume
\begin{equation} \label{UB:Pinf}
	\lim_{Z \to \infty} \frac{P(Z)}{Z^{5/3}} = P_\infty > 0 .
\end{equation}
Hypothesis \eqref{c2a} implies that $Z \mapsto P(Z) Z^{-5/3}$ is decreasing. Hence $P(Z) \geq P_\infty Z^{5/3}$ and
\begin{equation} \label{UB:Pinf2}
	\vr e(\vr, \vt) \geq \frac{3}{2} P_\infty \vr^{5/3} + a \vt^4 .
\end{equation}

\paragraph{Transport coefficients.} As in \cite{ChauFei}, \cite[Chapter 12]{FeiNovOpen}, we assume $\mu$, $\eta$, $\kappa \in C^1[0, \infty)$ and
\begin{align}
	\underline{\mu} (1 + \vt) \leq \mu(\vt) &\leq \mu^\sharp (1 + \vt), \qquad |\mu'(\vt)| \leq c, \label{mu}\\
	0 \leq \eta(\vt) &\leq \eta^\sharp (1 + \vt), \label{eta}\\
	\underline{\kappa} (1 + \vt^\beta) \leq \kappa(\vt) &\leq \kappa^\sharp (1 + \vt^\beta), \qquad \beta > 6, \label{kappa}
\end{align}
with positive constants $\underline{\mu}$, $\mu^\sharp$, $\eta^\sharp$, $\underline{\kappa}$, $\kappa^\sharp$, $c$. The restriction $\beta > 6$ is technical, cf. \cite{ChauFei}.

\subsection{Reference states and harmonic lifting}
\label{HL}

\paragraph{Constants.} Let $\Ov{\vr}, \Ov{\vt} > 0$. For $f = f(\vr, \vt)$, we write
\[
\Ov{f} = f(\Ov{\vr}, \Ov{\vt}), \qquad \Ov{f}_\vr = \partial_\vr f(\Ov{\vr}, \Ov{\vt}), \qquad \Ov{f}_\vt = \partial_\vt f(\Ov{\vr}, \Ov{\vt}), \qquad
\Ov{\mu} = \mu(\Ov{\vt}), \qquad \Ov{\kappa} = \kappa(\Ov{\vt}) .
\]
Gibbs' equation \eqref{Gib} gives
\begin{equation} \label{FL:Maxwell}
	\partial_\vr s = - \frac{\partial_\vt p}{\vr^2}, \qquad
	c_v = \vt \, \partial_\vt s = \partial_\vt e, \qquad
	c_p = c_v + \frac{\vt}{\vr^2} \frac{(\partial_\vt p)^2}{\partial_\vr p} .
\end{equation}
We set
\begin{equation} \label{FL:alpha}
	\alpha := \frac{1}{\Ov{\vr}} \frac{\Ov{p}_\vt}{\Ov{p}_\vr} > 0, \qquad
	\Ov{c}_p = \Ov{c}_v + \frac{\Ov{\vt} \alpha \Ov{p}_\vt}{\Ov{\vr}}, \qquad
	\Ov{\vr} \, \Ov{c}_p - \Ov{\vt} \alpha \Ov{p}_\vt = \Ov{\vr} \, \Ov{c}_v > 0 .
\end{equation}

\paragraph{Hydrostatic profile.} Let
\[
h(\vr) := \int_{\Ov{\vr}}^{\vr} \frac{\partial_\vr p(y, \Ov{\vt})}{y} \, {\rm d}y, \qquad
h(\Ov{\vr}) = 0, \qquad h'(\Ov{\vr}) = \frac{\Ov{p}_\vr}{\Ov{\vr}} > 0 .
\]
Let $\ep_0 > 0$ be small, such that $\ep G(z)$ lies in the range of $h$ and $L_\ep \geq 2 \ell$ for $0 < \ep \leq \ep_0$. We set
\begin{equation} \label{UB:hydro}
	\vr_{s,\ep}(z) := h^{-1} \big( \ep G(z) \big), \qquad z \in [0,1] .
\end{equation}
Then
\begin{equation} \label{UB:hydro1}
	\begin{gathered}
		\Grad p(\vr_{s,\ep}, \Ov{\vt}) = \ep \vr_{s,\ep} \Grad G, \qquad
		\| \vr_{s,\ep} - \Ov{\vr} \|_{C^2[0,1]} \leq C \ep, \\
		\Big\| \frac{\vr_{s,\ep} - \Ov{\vr}}{\ep} - r_h \Big\|_{C[0,1]} \leq C \ep, \qquad
		r_h := \frac{\Ov{\vr}}{\Ov{p}_\vr} G .
	\end{gathered}
\end{equation}

\paragraph{Harmonic lifting.} Let $\Theta_\infty \in C^2(\Ov{\Omega})$ be the bounded solution of
\begin{equation} \label{HL:inf}
	\Delta \Theta_\infty = 0 \ \mbox{in} \ \Omega, \qquad
	\Theta_\infty|_{z = 0} = \Theta^0_B, \qquad
	\Theta_\infty|_{z = 1} = \Theta^1_B .
\end{equation}
We define the $2 L_\ep$-periodic function
\begin{equation} \label{HL:sum}
	\Theta_H(x_h, z) := \sum_{j \in \mathbb{Z}^{d-1}} \Theta_\infty \big( x_h + 2 L_\ep j, z \big) .
\end{equation}
The next lemma relates $\Theta_H$ and $\Theta_\infty$.

\begin{Lemma} \label{HL:L}
	There exist $\gamma = \gamma(d) > 0$ and $C = C \big( d, \ell, \Theta^0_B, \Theta^1_B \big) > 0$, independent of $L_\ep \geq 2 \ell$, such that $\Theta_H \in C^2(\Ov{\Ome})$ is the unique solution of
	\begin{equation} \label{HL:def}
		\Delta \Theta_H = 0 \ \mbox{in} \ \Ome, \qquad
		\Theta_H|_{z = 0} = \Theta^0_B, \qquad
		\Theta_H|_{z = 1} = \Theta^1_B,
	\end{equation}
	and, for $k = 0,1,2$,
	\begin{align}
		&\| \Theta_H \|_{L^\infty(\Ome)} \leq \max_{i = 0,1} \| \Theta^i_B \|_{L^\infty}, \label{HL:max}\\
		&|D^k \Theta_\infty(x_h, z)| \leq C e^{- \gamma |x_h|}, \qquad (x_h, z) \in \Omega, \label{HL:dec}\\
		&|D^k (\Theta_H - \Theta_\infty)(x_h, z)| \leq C e^{- \gamma L_\ep}, \qquad x_h \in [-L_\ep, L_\ep]^{d-1}, \label{HL:per}\\
		&\| D^k \Theta_H \|_{L^1 \cap L^\infty(\Ome)} \leq C . \label{HL:L1}
	\end{align}
\end{Lemma}

{
	We give the proof in Appendix~\ref{app:lift}.
}

\subsection{Weak solutions}
\label{RE:weak}

We recall that $W^{1,2}_0(\Ome)$ is the closure of $C^\infty_c \big( \mathbb{T}^{d-1}_{L_\ep} \times (0,1) \big)$ in $W^{1,2}(\Ome)$. We set
\[
\sigma(\vr, \vt, \Grad \vu) := \frac{1}{\vt} \Big( \ep^2 \mathbb{S}(\vt, \Grad \vu) : \Grad \vu + \frac{\kappa(\vt) |\Grad \vt|^2}{\vt} \Big) \geq 0 .
\]
We leave the dependence on $\Grad\vt$ implicit.

\begin{Definition} \label{RE:D}
	Let $\vr_0 \geq 0$, $\vt_0 > 0$, $\vu_0$ satisfy
	\[
	\int_{\Ome} \Big( \frac{1}{2} \vr_0 |\vu_0|^2 + \vr_0 e(\vr_0, \vt_0) + \vr_0 |s(\vr_0, \vt_0)| \Big) \dx < \infty .
	\]
	A triple $(\vr, \vt, \vu)$ is a weak solution of \eqref{NSF1}, \eqref{NSF2}, \eqref{NSF4}, \eqref{BC:Vel}, \eqref{BC:Temp} in $(0,T) \times \Ome$ if the following holds.
	\begin{itemize}
		\item \emph{Regularity.}
		\begin{align}\label{def:reg}
			\begin{split}
				&	\vr \geq 0, \qquad \vr \in C_{\rm weak}([0,T]; L^{5/3}(\Ome)), \qquad \vr \vu \in C_{\rm weak}([0,T]; L^{5/4}(\Ome; \R^d)), \\
				& \vu \in L^2(0,T; W^{1,2}_0(\Ome; \R^d)), \qquad \vt > 0 \ \mbox{a.a.}, \qquad \vt \in L^\infty(0,T; L^4(\Ome)), \\
				&	\vt^{\beta/2}, \ \log \vt \in L^2(0,T; W^{1,2}(\Ome)), \qquad
				\vt - \tH \in L^2(0,T; W^{1,2}_0(\Ome))
			\end{split}
		\end{align}
		for some (hence all) $\tH \in C^1([0,T] \times \Ov{\Ome})$, $\tH > 0$, $\tH|_{\partial \Ome} = \vt_B$.
		
		\item \emph{Continuity equation.} For all $\tau \in [0,T]$ and $\psi \in C^1([0,T] \times \Ov{\Ome})$,
		\begin{equation} \label{RE:wc}
			\Big[ \int_{\Ome} \vr \psi \dx \Big]_{t = 0}^{t = \tau}
			= \int_0^\tau \int_{\Ome} \big( \vr \pt \psi + \vr \vu \cdot \Grad \psi \big) \dxdt,
			\qquad \vr(0, \cdot) = \vr_0 .
		\end{equation}
		
		\item \emph{Momentum equation.} For all $\tau \in [0,T]$ and $\bfvarphi \in C^1([0,T] \times \Ov{\Ome}; \R^d)$, $\bfvarphi|_{\partial \Ome} = 0$,
		\begin{equation} \label{RE:wm}
			\begin{aligned}
				\Big[ \int_{\Ome} \vr \vu \cdot \bfvarphi \dx \Big]_{t = 0}^{t = \tau}
				= \int_0^\tau \int_{\Ome} \Big( & \vr \vu \cdot \pt \bfvarphi + \vr \vu \otimes \vu : \Grad \bfvarphi
				+ \frac{1}{\ep^2} p(\vr, \vt) \Div \bfvarphi \\
				& - \mathbb{S}(\vt, \Grad \vu) : \Grad \bfvarphi + \frac{1}{\ep} \vr \Grad G \cdot \bfvarphi \Big) \dxdt,
			\end{aligned}
		\end{equation}
		with $(\vr \vu)(0, \cdot) = \vr_0 \vu_0$.
		
		\item \emph{Entropy inequality.} For all $\varphi \in C^1_c([0,T) \times \Ome)$, $\varphi \geq 0$,
		\begin{equation} \label{RE:ws}
			\begin{aligned}
				- \int_0^T \int_{\Ome} \Big( \vr s(\vr, \vt) \big( \pt \varphi + \vu \cdot \Grad \varphi \big)
				+ \frac{\vc{q}(\vt, \Grad \vt)}{\vt} \cdot \Grad \varphi \Big) \dxdt & \\
				\geq \int_0^T \int_{\Ome} \varphi \, \sigma(\vr, \vt, \Grad \vu) \dxdt
				+ \int_{\Ome} \vr_0 s(\vr_0, \vt_0) \varphi(0, \cdot) \dx & .
			\end{aligned}
		\end{equation}
		
		\item \emph{Ballistic energy inequality.} For a.a. $\tau \in (0,T)$ and all $\tH \in C^1([0,T] \times \Ov{\Ome})$, $\tH > 0$, $\tH|_{\partial \Ome} = \vt_B$,
		\begin{equation} \label{RE:wb}
			\begin{aligned}
				\Big[ \int_{\Ome} & \Big( \frac{1}{2} \vr |\vu|^2 + \frac{1}{\ep^2} \big( \vr e(\vr, \vt) - \tH \vr s(\vr, \vt) \big) \Big) \dx \Big]_{t = 0}^{t = \tau}
				+ \frac{1}{\ep^2} \int_0^\tau \int_{\Ome} \tH \sigma(\vr, \vt, \Grad \vu) \dxdt \\
				& \leq \int_0^\tau \int_{\Ome} \Big( \frac{1}{\ep} \vr \vu \cdot \Grad G
				- \frac{1}{\ep^2} \vr s(\vr, \vt) \big( \pt \tH + \vu \cdot \Grad \tH \big)
				- \frac{1}{\ep^2} \frac{\vc{q}(\vt, \Grad \vt)}{\vt} \cdot \Grad \tH \Big) \dxdt .
			\end{aligned}
		\end{equation}
	\end{itemize}
\end{Definition}

For the existence theory with Dirichlet boundary data, see \cite{ChauFei}, \cite[Chapter 12]{FeiNovOpen}. Here \eqref{MT:conv} and \eqref{UB:hydro1} ensure that the initial density and temperature are bounded away from zero for small $\ep$.

\begin{Lemma} \label{UB:Lbd}
	Let $(\vr_\ep, \vt_\ep, \vu_\ep)$ be a weak solution in the sense of Definition \ref{RE:D}, $\tH$ as in Definition \ref{RE:D}, and $M \geq \max \tH$. Let
	\[
	w_M := \big( \vt_\ep^{\beta/2} - M^{\beta/2} \big)^+, \qquad
	\mathcal{K}(\vt) := \int_{\Ov{\vt}}^{\vt} \frac{\kappa(y)}{y} \, {\rm d}y .
	\]
	Then
	\begin{align}
		&	\log \vt_\ep - \log \tH \in L^2(0,T; W^{1,2}_0(\Ome)), \label{RE:log}\\
		&	w_M \in L^2(0,T; W^{1,2}_0(\Ome)), \qquad
		\Grad w_M = \mathds{1}_{\{ \vt_\ep > M \}} \Grad \vt_\ep^{\beta/2}, \label{UB:wM}\\
		&	\mathcal{K}(\vt_\ep) - \mathcal{K}(\tH) \in L^1(0,T; W^{1,1}_0(\Ome)) . \label{HB:K}
	\end{align}
\end{Lemma}
We prove Lemma~\ref{UB:Lbd} in Appendix~\ref{App}.
\subsection{Main result}
\label{MT:sec}

\paragraph{Target system.} The limit system is \eqref{OB}, \eqref{OB:bc} on $\Omega = \R^{d-1} \times (0,1)$.
The density perturbation is $R = - \Ov{\vr} \alpha \Theta$, see Section \ref{FL:sec}.

\begin{Proposition} \label{CV:Pstrong}
	Let $G \in C^\infty[0,1]$, $\Theta^0_B, \Theta^1_B \in C^\infty_c \big( (-\ell, \ell)^{d-1} \big)$, and
	\[
	\vU_0, \ \Theta_0 - \Theta_\infty \in W^{5,2}(\Omega), \qquad \Div \vU_0 = 0,
	\]
	satisfy the compatibility conditions on $\partial \Omega$ up to order $2$, in the sense of \eqref{app:compat}. There are $T > 0$ and a unique solution $(\vU, \Theta, \Pi)$ of \eqref{OB}, \eqref{OB:bc} on $(0,T)$ such that
	\begin{equation} \label{MT:reg}
		\begin{gathered}
			\pt^j \Grad^k \vU, \ \pt^j \Grad^k (\Theta - \Theta_\infty) \in L^2(0,T; L^2 \cap L^\infty(\Omega)), \qquad 2j + k \leq 4, \\
			\vU, \ \Theta - \Theta_\infty \in L^\infty(0,T; W^{1,2} \cap W^{1,\infty}(\Omega)), \\
			\Grad \Pi \in L^\infty(0,T; L^2(\Omega)) \cap L^2(0,T; L^5(\Omega)), \qquad
			\Grad \pt \Pi \in L^1(0,T; L^2(\Omega)) .
		\end{gathered}
	\end{equation}
	The pressure $\Pi$ is determined up to the addition of a
	function of time.
	
	For $d=2$, the solution exists globally, and \eqref{MT:reg} holds on every finite time interval.
\end{Proposition}
{
	For a related strong solution result on bounded domains with a non-local boundary condition, see Abbatiello and Feireisl \cite[Theorem~3.1]{AbFe}. We give the argument for the infinite layer in Appendix~\ref{app:strong}.
}

In the Sobolev setting \eqref{MT:reg}, the pointwise far-field conditions \eqref{OB:fc-intro} are replaced by the weaker integrability conditions
\begin{equation} \label{MT:far}
	\vU(t, \cdot) \in L^2(\Omega; \R^d), \qquad \Theta(t, \cdot) - \Theta_\infty \in L^2(\Omega), \qquad t \in [0,T] .
\end{equation}
As $\Theta_\infty \in L^2(\Omega)$ by \eqref{HL:dec}, the second condition is equivalent to $\Theta(t, \cdot) \in L^2(\Omega)$.

In particular, no rate of decay as $|x_h| \to \infty$ is assumed in what follows.

\paragraph{Main theorem.} A function $f$ on $\Omega$ is compared with a function $f_\ep$ on $\Ome$ on the fundamental cell,
\begin{equation} \label{MT:cell}
	\| f_\ep - f \|_{L^2(\Ome)} := \| f_\ep - f \|_{L^2((-L_\ep, L_\ep)^{d-1} \times (0,1))} .
\end{equation}

\begin{Theorem} \label{MT}
	Let $d = 2,3$, $L_\ep \to \infty$ as $\ep \to 0$, and let \eqref{pressure} to \eqref{kappa} and \eqref{BC:data} hold, with $G \in C^2[0,1]$. Let $(\vr_\ep, \vt_\ep, \vu_\ep)_{\ep > 0}$ be a family of weak solutions in $(0,T) \times \Ome$ in the sense of Definition \ref{RE:D}, with the initial data
	\begin{equation} \label{MT:data}
		\vr_{0,\ep} = \vr_{s,\ep} + \ep R_{0,\ep}, \qquad
		\vt_{0,\ep} = \Ov{\vt} + \ep \Theta_{0,\ep}, \qquad
		\vu_{0,\ep},
	\end{equation}
	where
	\begin{equation} \label{MT:conv}
		\begin{gathered}
			\| R_{0,\ep} \|_{L^\infty(\Ome)} + \| \Theta_{0,\ep} \|_{L^\infty(\Ome)} \leq C, \\
			R_{0,\ep} \to R_0, \qquad \Theta_{0,\ep} \to \Theta_0, \qquad \vu_{0,\ep} \to \vU_0 \qquad \mbox{in} \ L^2(\Ome),
		\end{gathered}
	\end{equation}
	\begin{equation} \label{MT:Bous}
		R_0 = - \Ov{\vr} \alpha \Theta_0 .
	\end{equation}
	Let $(\vU, \Theta, \Pi)$ be a solution of \eqref{OB}, \eqref{OB:bc} on $(0,T)$ with the initial data $\vU_0$, $\Theta_0$, in the class \eqref{MT:reg}. Then, for every $\rho > 0$ and
	\[
	\mathcal{C}_\rho := \{ |x_h| < \rho \} \times (0,1),
	\]
	we have
	\begin{align}
		\frac{\vr_\ep - \Ov{\vr}}{\ep} &\to \frac{\Ov{\vr}}{\Ov{p}_\vr} G - \Ov{\vr} \alpha \Theta \quad \mbox{in} \ L^\infty(0,T; L^2 + L^{5/3}(\mathcal{C}_\rho)), \label{MT:c1}\\
		\frac{\vt_\ep - \Ov{\vt}}{\ep} &\to \Theta \quad \mbox{in} \ L^\infty(0,T; L^2(\mathcal{C}_\rho)), \label{MT:c2}\\
		\sqrt{\vr_\ep} \, \vu_\ep &\to \sqrt{\Ov{\vr}} \, \vU \quad \mbox{in} \ L^\infty(0,T; L^2(\mathcal{C}_\rho; \R^d)), \label{MT:c3}\\
		\vu_\ep &\to \vU \quad \mbox{in} \ L^2(0,T; W^{1,2}(\mathcal{C}_\rho; \R^d)) . \label{MT:c4}
	\end{align}
\end{Theorem}
The proof of Theorem \ref{MT} is given in Section \ref{CV}. The theorem assumes a solution in the class \eqref{MT:reg}. Proposition~\ref{CV:Pstrong} provides one for smooth data satisfying the compatibility conditions.

As $\Theta_0 = \Theta_\infty + (\Theta_0 - \Theta_\infty) \in L^2(\Omega)$ by \eqref{HL:dec}, \eqref{MT:reg}, hypothesis \eqref{MT:conv} is meaningful and implies
\begin{equation} \label{UB:data}
	\| R_{0,\ep} \|_{L^2 \cap L^\infty(\Ome)} + \| \Theta_{0,\ep} \|_{L^2 \cap L^\infty(\Ome)} + \| \vu_{0,\ep} \|_{L^2(\Ome)} \leq C .
\end{equation}

\begin{Remark} \label{MT:R}
	No weak limit of $(\vr_\ep, \vt_\ep, \vu_\ep)$ is used, following Feireisl, Ne\v{c}asov\'a and Sun \cite{FeiNecSun14}. The proof is quantitative, see \eqref{CV:final}, \eqref{CV:Lambda}. On the whole slab $\Ome$, the solution is close to an explicit cut-off of the limit, see Lemma \ref{LC:Lglob}.
\end{Remark}

\subsection{Relative energy}
\label{RE:sec}

\subsubsection{Relative energy and coercivity}
\label{RE:rel}

For $\rH, \tH > 0$ let
\begin{equation} \label{RE:gibbs}
	H_{\tH}(\vr, \vt) := \vr \big( e(\vr, \vt) - \tH s(\vr, \vt) \big), \qquad
	g(\vr, \vt) := e(\vr, \vt) - \vt s(\vr, \vt) + \frac{p(\vr, \vt)}{\vr} .
\end{equation}
By \eqref{Gib}, $\partial_\vr H_{\tH}(\rH, \tH) = g(\rH, \tH)$, $\partial_\vt H_{\tH}(\rH, \tH) = 0$, and
\begin{equation} \label{RE:GD}
	\partial_\vr g = \frac{\partial_\vr p}{\vr}, \qquad
	\partial_\vt g = - s + \frac{\partial_\vt p}{\vr} .
\end{equation}
With $\eH = e(\rH, \tH)$, $\sH = s(\rH, \tH)$, $\gH = g(\rH, \tH)$, $\pH = p(\rH, \tH)$, \eqref{RE:GD} gives
\[
\pt \gH = - \sH \pt \tH + \frac{1}{\rH} \pt \pH, \qquad
\Grad \gH = - \sH \Grad \tH + \frac{1}{\rH} \Grad \pH .
\]
The relative energy is
\begin{equation} \label{RE:E}
	E_\ep(\vr, \vt, \vu \,|\, \rH, \tH, \uH)
	:= \frac{1}{2} \vr |\vu - \uH|^2
	+ \frac{1}{\ep^2} \Big( H_{\tH}(\vr, \vt) - \gH (\vr - \rH) - H_{\tH}(\rH, \tH) \Big) .
\end{equation}
As $\rH \gH - \rH \eH + \tH \rH \sH = \pH$,
\begin{equation} \label{RE:Eexp}
	\begin{aligned}
		\int_{\Ome} E_\ep \dx
		= & \int_{\Ome} \Big( \frac{1}{2} \vr |\vu|^2 + \frac{1}{\ep^2} \big( \vr e - \tH \vr s \big) \Big) \dx
		- \int_{\Ome} \vr \vu \cdot \uH \dx \\
		& + \int_{\Ome} \vr \Big( \frac{1}{2} |\uH|^2 - \frac{1}{\ep^2} \gH \Big) \dx
		+ \frac{1}{\ep^2} \int_{\Ome} \pH \dx .
	\end{aligned}
\end{equation}

\paragraph{Essential and residual sets.} Let
\begin{equation} \label{UB:K}
	K := \Big[ \frac{\Ov{\vr}}{2}, 2 \Ov{\vr} \Big] \times \Big[ \frac{\Ov{\vt}}{2}, 2 \Ov{\vt} \Big], \qquad
	K' := \Big[ \frac{3 \Ov{\vr}}{4}, \frac{3 \Ov{\vr}}{2} \Big] \times \Big[ \frac{3 \Ov{\vt}}{4}, \frac{3 \Ov{\vt}}{2} \Big] .
\end{equation}
For a solution $(\vr, \vt)$, $t \in [0,T]$ and a measurable $h$, we define the essential and residual sets
\[
\mathcal{M}_{\rm ess}(t) := \big\{ x \in \Ome \ \big| \ (\vr, \vt)(t, x) \in K \big\}, \qquad
\mathcal{M}_{\rm res}(t) := \Ome \setminus \mathcal{M}_{\rm ess}(t),
\]
\[
[h]_{\rm ess} := h \mathds{1}_{\mathcal{M}_{\rm ess}(t)}, \qquad [h]_{\rm res} := h \mathds{1}_{\mathcal{M}_{\rm res}(t)} .
\]
The sets depend only on the solution, not on the reference state. $|\mathcal{M}_{\rm res}(t)|$ denotes the Lebesgue measure, and we write $\mathcal{M}_{\rm res} = \mathcal{M}_{\rm res}(t)$ if $t$ is fixed. We abbreviate $\int_{\mathcal{M}_{\rm res}}$, $\int_{\mathcal{M}_{\rm ess}}$ and $|\mathcal{M}_{\rm res}|$ by $\int_{\rm res}$, $\int_{\rm ess}$ and $|{\rm res}|$.

\begin{Lemma} \label{UB:Lcoer}
	Let $(\rH, \tH)(t,x) \in K'$ for all $(t,x)$. There is $C > 0$, depending only on $K$, $K'$ and the constitutive relations, such that
	\begin{align}
		C^{-1} \Big[ \frac{|\vr - \rH|^2 + |\vt - \tH|^2}{\ep^2} + |\vu - \uH|^2 \Big]_{\rm ess}
		&\leq \big[ E_\ep(\vr, \vt, \vu \,|\, \rH, \tH, \uH) \big]_{\rm ess} \nonumber\\
		&\leq C \Big[ \frac{|\vr - \rH|^2 + |\vt - \tH|^2}{\ep^2} + |\vu - \uH|^2 \Big]_{\rm ess}, \label{UB:coer1}\\
		C^{-1} \Big[ \frac{1 + \vr e(\vr, \vt) + \vr |s(\vr, \vt)|}{\ep^2} + \vr |\vu - \uH|^2 \Big]_{\rm res}
		&\leq \big[ E_\ep(\vr, \vt, \vu \,|\, \rH, \tH, \uH) \big]_{\rm res} \nonumber\\
		&\leq C \Big[ \frac{1 + \vr e(\vr, \vt) + \vr |s(\vr, \vt)|}{\ep^2} + \vr |\vu - \uH|^2 \Big]_{\rm res} . \label{UB:coer2}
	\end{align}
\end{Lemma}

\begin{proof}
	The lower bounds are \cite[Chapter 5]{FeNo6A}, \cite[(5.1), (5.2)]{BeFeOs}, and use ${\rm dist}[K', \partial K] > 0$. On ${\rm ess}$, the upper bound follows from Taylor's formula, as $\partial_\vt H_{\tH}(\rH, \tH) = 0$, $H_{\tH}$ is of class $C^2$ on $K$, and $\vr \leq 2 \Ov{\vr}$. On ${\rm res}$, $H_{\tH}(\vr, \vt) \leq \vr e + \tH \vr |s|$, $|\gH| + |H_{\tH}(\rH, \tH)| \leq C$ on $K'$, and $\vr \leq 1 + \vr^{5/3} \leq C (1 + \vr e)$ by \eqref{UB:Pinf2}.
\end{proof}

\subsubsection{Relative energy inequality}
\label{RE:REI}

\begin{Proposition} \label{RE:P}
	Let $(\vr_\ep, \vt_\ep, \vu_\ep)$ be a weak solution in the sense of Definition \ref{RE:D}, and let
	\begin{equation} \label{RE:test}
		\begin{gathered}
			\rH, \tH \in C^1([0,T] \times \Ov{\Ome}), \qquad \rH > 0, \qquad \tH > 0, \qquad \tH|_{\partial \Ome} = \vt_B, \\
			\uH \in C^1([0,T] \times \Ov{\Ome}; \R^d), \qquad \uH|_{\partial \Ome} = 0 .
		\end{gathered}
	\end{equation}
	Then, for a.a. $\tau \in (0,T)$,
	\begin{equation} \label{rel_enrgy}
		\begin{aligned}
			\Big[ \int_{\Ome} & E_\ep(\vr_\ep, \vt_\ep, \vu_\ep \,|\, \rH, \tH, \uH) \dx \Big]_{t = 0}^{t = \tau}
			+ \frac{1}{\ep^2} \int_0^\tau \int_{\Ome} \tH \sigma(\vr_\ep, \vt_\ep, \Grad \vu_\ep) \dxdt \\
			\leq & - \int_0^\tau \int_{\Ome} \Big( \vr_\ep (\vu_\ep - \uH) \otimes (\vu_\ep - \uH) - \mathbb{S}(\vt_\ep, \Grad \vu_\ep) \Big) : \Grad \uH \dxdt \\
			& + \int_0^\tau \int_{\Ome} \vr_\ep \Big( \frac{1}{\ep} \Grad G - \pt \uH - (\uH \cdot \Grad) \uH \Big) \cdot (\vu_\ep - \uH) \dxdt \\
			& - \frac{1}{\ep^2} \int_0^\tau \int_{\Ome} \vr_\ep \big( s(\vr_\ep, \vt_\ep) - \sH \big) \big( \pt \tH + \vu_\ep \cdot \Grad \tH \big) \dxdt \\
			& + \frac{1}{\ep^2} \int_0^\tau \int_{\Ome} \frac{\kappa(\vt_\ep)}{\vt_\ep} \Grad \vt_\ep \cdot \Grad \tH \dxdt
			- \frac{1}{\ep^2} \int_0^\tau \int_{\Ome} p(\vr_\ep, \vt_\ep) \Div \uH \dxdt \\
			& + \frac{1}{\ep^2} \int_0^\tau \int_{\Ome} \Big( \Big( 1 - \frac{\vr_\ep}{\rH} \Big) \pt \pH - \frac{\vr_\ep}{\rH} \vu_\ep \cdot \Grad \pH \Big) \dxdt .
		\end{aligned}
	\end{equation}
\end{Proposition}

{
	In \eqref{RE:Eexp} we use \eqref{RE:wb}, test \eqref{RE:wm} by $\uH$ and \eqref{RE:wc} by $\frac12 |\uH|^2-\ep^{-2}\gH$. The identities \eqref{RE:GD} combine the entropy and pressure terms. The details are given in Appendix~\ref{app:rei}. We use \eqref{rel_enrgy} with two choices of test functions: the static state \eqref{HL:ref} for the uniform bounds in Section~\ref{UB}, and the cut-off limit solution \eqref{CV:test} for the convergence in Section~\ref{CV}.
}

\section{Uniform bounds}
\label{UB}

Throughout, $C$ denotes a generic constant independent of $\ep$ and $L_\ep$.

\subsection{Auxiliary lemmas}

\begin{Lemma}[Poincar\'e inequality in the slab] \label{UB:LP}
	For $f \in W^{1,2}(\Ome)$ with $f|_{\partial \Ome} = 0$,
	\[
	\| f \|_{L^2(\Ome)} \leq C_P \| \partial_z f \|_{L^2(\Ome)}, \qquad C_P = \frac{1}{\pi} .
	\]
\end{Lemma}
This is the standard Poincar\'e inequality on domains bounded in one direction. It follows from $\int_0^1 |g|^2 \, {\rm d}z \leq \pi^{-2} \int_0^1 |g'|^2 \, {\rm d}z$, $g(0) = g(1) = 0$, applied to $g = f(x_h, \cdot)$ and integrated in $x_h$. In particular, $C_P$ is independent of $L_\ep$.

\begin{Lemma}[Korn inequality in the slab] \label{UB:LK}
	For $\vu \in W^{1,2}_0(\Ome; \R^d)$,
	\[
	\int_{\Ome} \Big| \Grad \vu + \Grad^t \vu - \frac{2}{d} \Div \vu \, \mathbb{I} \Big|^2 \dx \geq 2 \| \Grad \vu \|^2_{L^2(\Ome)},
	\qquad
	\| \vu \|^2_{W^{1,2}(\Ome)} \leq (1 + C_P^2) \| \Grad \vu \|^2_{L^2(\Ome)} .
	\]
\end{Lemma}
This is the standard Korn inequality for fields with zero boundary values. As $\int_{\Ome} \Grad \vu : \Grad^t \vu \dx = \int_{\Ome} |\Div \vu|^2 \dx$, the left-hand side equals $2 \| \Grad \vu \|^2_{L^2} + (2 - \frac{4}{d}) \| \Div \vu \|^2_{L^2}$, and $d \geq 2$. The second inequality follows from Lemma \ref{UB:LP}. The constants are independent of $L_\ep$.

\begin{Lemma}[Sobolev inequality in the slab] \label{LC:LS}
	Let $d = 2,3$. There is $C_S$, independent of $L_\ep$, such that
	\[
	\| f \|_{L^6(\Ome)} \leq C_S \| f \|_{W^{1,2}(\Ome)}, \qquad f \in W^{1,2}(\Ome) .
	\]
\end{Lemma}
The constant is independent of $L_\ep$, as $\Ome$ satisfies a cone condition with a cone independent of $L_\ep$, see e.g. \cite[Theorem 4.12]{AdamsFournier}.

\begin{Lemma}[Consequence of the third law of thermodynamics] \label{UB:Lsm}
	For all $\vr, \vt > 0$,
	\begin{equation} \label{UB:sm}
		\vr s_m^2(\vr, \vt) \leq C \big( 1 + \vr e(\vr, \vt) \big) .
	\end{equation}
\end{Lemma}

\begin{proof}
	By \eqref{entropy0}, \eqref{c2a}, $\mathcal{S}' < 0$ and $|\mathcal{S}'(Z)| \leq \frac{3}{2} \Ov{P} Z^{-1}$. By \eqref{3rdlaw}, $\mathcal{S}(Z) \to 0$ as $Z \to \infty$. Hence, with $Z = \vr \vt^{-3/2}$,
	\[
	0 \leq s_m(\vr, \vt) = \mathcal{S}(Z) \leq C \big( 1 + [\log Z]^- \big) \leq C \big( 1 + [\log \vr]^- + [\log \vt]^+ \big) .
	\]
	Moreover, $\vr ([\log \vr]^-)^2 \leq C$ and, by Young's inequality and \eqref{UB:Pinf2},
	\[
	\vr ([\log \vt]^+)^2 \leq \vr^{5/3} + ([\log \vt]^+)^5 \leq \vr^{5/3} + C \vt^4 \leq C \vr e(\vr, \vt) .
	\]
	As $\vr \leq 1 + \vr^{5/3} \leq C (1 + \vr e(\vr, \vt))$, this gives \eqref{UB:sm}.
\end{proof}

\paragraph{Bogovskii operators on expanding domains of fixed height.} 

For $\lambda \geq 1$ let
\begin{equation} \label{MT:AQ}
	A_\lambda := \Big\{ \frac{\lambda}{4} < |x_h| < \frac{\lambda}{2} \Big\} \times (0,1), \qquad
	Q_\lambda := (- 2 \lambda, 2 \lambda)^{d-1} \times (0,1) .
\end{equation}
For a bounded domain $Y \subset \R^d$, a Bogovskii operator on $Y$ is a linear operator $\mathcal{B}_Y$ such that, for $1 < p < \infty$ and $k = 0,1$,
\begin{equation} \label{MT:Bog}
	\Div \mathcal{B}_Y[f] = f \ \mbox{in} \ Y, \qquad
	\| \mathcal{B}_Y[f] \|_{W^{k+1,p}_0(Y)} \leq C(Y, p) \| f \|_{W^{k,p}_0(Y)},
\end{equation}
for all $f \in W^{k,p}_0(Y)$ with zero mean on each component of $Y$. Here $W^{0,p}_0 := L^p$. Such an operator exists if $Y$ is star-shaped with respect to a ball, or a finite union of such domains, see Bogovskii \cite{Bogovskii}, Galdi \cite[Theorem III.3.3]{Galdi}. For $A_\lambda$ and $Q_\lambda$ we need the dependence of the constant on $\lambda$.

{
	
}

\begin{Lemma} \label{MT:LB}
	Let $\lambda \geq 1$ and $Y \in \{ A_\lambda, Q_\lambda \}$. There is a Bogovskii operator $\mathcal{B}_Y$ on $Y$ with
	\[
	\| \mathcal{B}_Y[f] \|_{W^{k+1,p}_0(Y)} \leq C_B \lambda \| f \|_{W^{k,p}_0(Y)}, \qquad k = 0,1, \quad 1 < p < \infty,
	\]
	where $C_B$ depends only on $d$ and $p$.
\end{Lemma}

{
	The part of $f$ with zero vertical mean can be treated on sets of bounded diameter. Only the vertical mean has to be transported over distances of order $\lambda$. We give the construction in Appendix~\ref{app:bog}.
}

\subsection{Uniform estimates}
\subsubsection{Reference state and initial data}

In \eqref{rel_enrgy} we take
\begin{equation} \label{HL:ref}
	\rH = \vr_{s,\ep}, \qquad \tH = \Ov{\vt} + \ep \Theta_H, \qquad \uH = 0 .
\end{equation}
By \eqref{UB:hydro1}, \eqref{HL:max}, there is $\ep_0 > 0$ such that, for $0 < \ep \leq \ep_0$,
\begin{equation} \label{HL:refprop}
	\pt \rH = \pt \tH = 0, \qquad \Grad \tH = \ep \Grad \Theta_H, \qquad |\Grad \rH| \leq C \ep, \qquad
	(\rH, \tH)(x) \in K',
\end{equation}
with $K'$ from \eqref{UB:K}. Hence Lemma \ref{UB:Lcoer} applies to \eqref{HL:ref}.

The initial data satisfy \eqref{UB:data}. For $\ep \leq \ep_0$, $(\vr_{0,\ep}, \vt_{0,\ep}) \in K$, see \eqref{UB:K}, so that $\mathcal{M}_{\rm res}(0) = \emptyset$. Hence \eqref{UB:coer1}, \eqref{HL:L1} give
\begin{equation} \label{HL:E0}
	\int_{\Ome} E_\ep(\vr_{0,\ep}, \vt_{0,\ep}, \vu_{0,\ep} \,|\, \rH, \tH, 0) \dx
	\leq C \big( 1 + \| \Theta_H \|^2_{L^2(\Ome)} \big) \leq C .
\end{equation}

\subsubsection{Uniform estimates using the relative energy inequality}\label{HB}

Let
\[
\mathcal{E}_\ep(t) := \int_{\Ome} E_\ep(\vr_\ep, \vt_\ep, \vu_\ep \,|\, \rH, \tH, 0)(t, \cdot) \dx,
\qquad (\rH, \tH) \ \mbox{as in \eqref{HL:ref}} .
\]

\paragraph{Reduced inequality.} Using \eqref{HL:refprop}, the relative energy inequality \eqref{rel_enrgy} reduces to
\begin{equation} \label{HB:REI}
	\big[ \mathcal{E}_\ep \big]_{t = 0}^{t = \tau}
	+ \int_0^\tau \int_{\Ome} \frac{\tH}{\vt_\ep} \Big( \mathbb{S}(\vt_\ep, \Grad \vu_\ep) : \Grad \vu_\ep + \frac{\kappa(\vt_\ep) |\Grad \vt_\ep|^2}{\ep^2 \vt_\ep} \Big) \dxdt
	\leq J_1 + J_2 + J_3,
\end{equation}
\[
\begin{aligned}
	J_1 &:= - \frac{1}{\ep} \int_0^\tau \int_{\Ome} \vr_\ep \big( s(\vr_\ep, \vt_\ep) - \sH \big) \vu_\ep \cdot \Grad \Theta_H \dxdt, \\
	J_2 &:= \frac{1}{\ep} \int_0^\tau \int_{\Ome} \frac{\kappa(\vt_\ep)}{\vt_\ep} \Grad \vt_\ep \cdot \Grad \Theta_H \dxdt, \\
	J_3 &:= \frac{1}{\ep} \int_0^\tau \int_{\Ome} \vr_\ep \vu_\ep \cdot \Grad G \dxdt
	- \frac{1}{\ep^2} \int_0^\tau \int_{\Ome} \frac{\vr_\ep}{\vr_{s,\ep}} \vu_\ep \cdot \Grad \pH \dxdt .
\end{aligned}
\]

\paragraph{Dissipation.} By \eqref{mu}, \eqref{kappa}, \eqref{HL:refprop} and Lemma~\ref{UB:LK}, we obtain
\begin{equation} \label{UB:diss}
	\begin{aligned}
		&	\int_{\Ome} \frac{\tH}{\vt_\ep} \Big( \mathbb{S}(\vt_\ep, \Grad \vu_\ep) : \Grad \vu_\ep + \frac{\kappa(\vt_\ep) |\Grad \vt_\ep|^2}{\ep^2 \vt_\ep} \Big) \dx\\
		&	\geq  \ c_1 \| \vu_\ep \|^2_{W^{1,2}(\Ome)} 
		+ \frac{c_2}{\ep^2} \Big( \| \Grad \log \vt_\ep \|^2_{L^2(\Ome)} + \| \Grad \vt_\ep^{\beta/2} \|^2_{L^2(\Ome)} \Big),
	\end{aligned}
\end{equation}
where
\[
c_1 := \frac{3 \Ov{\vt} \underline{\mu}}{4 (1 + C_P^2)}, \qquad
c_2 := \frac{3 \Ov{\vt} \underline{\kappa}}{\beta^2} .
\]
Indeed, $\mathbb{S} : \Grad \vu \geq 2 \mu(\vt) \big| \mathbb{D}_x \vu - \frac{1}{d} \Div \vu \, \mathbb{I} \big|^2$, $\tH \mu(\vt) / \vt \geq \frac{3}{4} \Ov{\vt} \underline{\mu}$, and
\[
\frac{\tH}{\vt} \frac{\kappa(\vt) |\Grad \vt|^2}{\vt}
\geq \frac{3 \Ov{\vt} \underline{\kappa}}{4} \Big( |\Grad \log \vt|^2 + \frac{4}{\beta^2} |\Grad \vt^{\beta/2}|^2 \Big) .
\]

\paragraph{Term $J_2$.} By \eqref{HB:K}, $\mathcal K(\vt_\ep)-\mathcal K(\tH)$ has zero trace. Since $\Grad\mathcal K(\vt)=\kappa(\vt)\Grad\vt/\vt$ and $\Theta_H$ is harmonic, we have
\[
\int_{\Ome} \Grad \big( \mathcal{K}(\vt_\ep) - \mathcal{K}(\tH) \big) \cdot \Grad \Theta_H \dx
= - \int_{\Ome} \big( \mathcal{K}(\vt_\ep) - \mathcal{K}(\tH) \big) \Delta \Theta_H \dx = 0 .
\]
As $\Grad \mathcal{K}(\tH) = \ep \frac{\kappa(\tH)}{\tH} \Grad \Theta_H$, \eqref{HL:L1} gives
\begin{equation} \label{HB:J2}
	J_2 = \frac{1}{\ep} \int_0^\tau \int_{\Ome} \Grad \mathcal{K}(\tH) \cdot \Grad \Theta_H \dxdt
	= \tau \int_{\Ome} \frac{\kappa(\tH)}{\tH} |\Grad \Theta_H|^2 \dx
	\leq C .
\end{equation}

\paragraph{Term $J_3$.} We first separate the hydrostatic pressure. Its gradient cancels the gravitational force by \eqref{UB:hydro1}, so that
\[
\Grad \pH = \ep \vr_{s,\ep} \Grad G + \Grad P_\ep, \qquad
P_\ep := p(\vr_{s,\ep}, \tH) - p(\vr_{s,\ep}, \Ov{\vt}),
\qquad
J_3 = - \frac{1}{\ep^2} \int_0^\tau \int_{\Ome} \frac{\vr_\ep}{\vr_{s,\ep}} \vu_\ep \cdot \Grad P_\ep \dxdt .
\]
To use the continuity equation, we write $P_\ep$ in terms of the time independent functions
\[
\Psi_\ep := \frac{P_\ep}{\ep \vr_{s,\ep}}, \qquad
\vc{v}_\ep := \frac{\Psi_\ep}{\ep \vr_{s,\ep}} \Grad \vr_{s,\ep},
\]
and use $|P_\ep|\leq C\ep |\Theta_H|$, \eqref{UB:hydro1} and \eqref{HL:L1} to write
\[
\frac{1}{\ep^2 \vr_{s,\ep}} \Grad P_\ep = \frac{1}{\ep} \Grad \Psi_\ep + \vc{v}_\ep,
\qquad
\| \Psi_\ep \|_{L^1 \cap L^\infty(\Ome)} + \| \vc{v}_\ep \|_{L^1 \cap L^\infty(\Ome)} \leq C.
\]
Testing \eqref{RE:wc} by $\Psi_\ep$ and using $\pt\vr_{s,\ep}=0$, we find
\[
J_3 = - \Big[ \int_{\Ome} \frac{\vr_\ep - \vr_{s,\ep}}{\ep} \Psi_\ep \dx \Big]_{t = 0}^{t = \tau}
- \int_0^\tau \int_{\Ome} \vr_\ep \vu_\ep \cdot \vc{v}_\ep \dxdt .
\]
Using the coercivity of relative energy functional \eqref{UB:coer1}, \eqref{UB:coer2} and $|\vr_\ep - \vr_{s,\ep}| \leq C (1 + \vr_\ep e(\vr_\ep, \vt_\ep))$ on the residual set $\mathcal{M}_{\rm res}$, we deduce
\[
\Big| \int_{\Ome} \frac{\vr_\ep - \vr_{s,\ep}}{\ep} \Psi_\ep \dx \Big|
\leq C \mathcal{E}_\ep^{1/2} \| \Psi_\ep \|_{L^2} + C \ep \| \Psi_\ep \|_{L^\infty} \mathcal{E}_\ep
\leq \Big( \frac{1}{4} + C \ep \Big) \mathcal{E}_\ep + C,
\]
\[
\Big| \int_{\Ome} \vr_\ep \vu_\ep \cdot \vc{v}_\ep \dx \Big|
\leq \int_{\Ome} \vr_\ep |\vu_\ep|^2 \dx + 2 \Ov{\vr} \| \vc{v}_\ep \|^2_{L^2} + \| \vc{v}_\ep \|^2_{L^\infty} \int_{\Ome} [\vr_\ep]_{\rm res} \dx
\leq C \mathcal{E}_\ep + C .
\]
For $\ep$ sufficiently small, the coefficient at the upper endpoint is at most $1/2$. Thus
\begin{equation} \label{HB:J3}
	J_3 \leq \frac{1}{2} \mathcal{E}_\ep(\tau) + C \mathcal{E}_\ep(0) + C + C \int_0^\tau \mathcal{E}_\ep \dt .
\end{equation}

\paragraph{Term $J_1$.} On the essential set $\mathcal{M}_{\rm ess}$, we have $|s(\vr_\ep, \vt_\ep) - \sH| \leq C (|\vr_\ep - \rH| + |\vt_\ep - \tH|)$ and $\frac{1}{2} \Ov{\vr} \leq \vr_\ep \leq 2 \Ov{\vr}$ and as a consequence 
\[
\frac{1}{\ep} \Big| \big[ \vr_\ep (s(\vr_\ep, \vt_\ep) - \sH) \big]_{\rm ess} \vu_\ep \cdot \Grad \Theta_H \Big|
\leq C \Big[ \frac{|\vr_\ep - \rH|^2 + |\vt_\ep - \tH|^2}{\ep^2} + \vr_\ep |\vu_\ep|^2 \Big]_{\rm ess}
\leq C [E_\ep]_{\rm ess} .
\]
On the residual set $\mathcal M_{\rm res}$ we use $|\vr(s-\sH)|\leq C\vr+\vr |s_m|+\frac{4a}{3}\vt^3$. For the molecular part, \eqref{UB:coer2} and Lemma~\ref{UB:Lsm} give
\[
\frac{1}{\ep} \big[ (C \vr_\ep + \vr_\ep |s_m|) |\vu_\ep| \big]_{\rm res}
\leq \big[\vr_\ep |\vu_\ep|^2\big]_{\rm res} + \frac{C}{\ep^2} \big[ \vr_\ep + \vr_\ep s_m^2 \big]_{\rm res}
\leq C [E_\ep]_{\rm res} .
\]
For the radiative part, let $M \geq 2 \Ov{\vt}$, $M_1 := 2^{2/\beta} M$, and let $w_M$ be given by \eqref{UB:wM}. Using $|\mathcal{M}_{\rm res}| \leq C \ep^2 \mathcal{E}_\ep$, which follows from \eqref{UB:coer2}, we obtain
\[
\frac{C}{\ep} \int_{\Ome} \big[ \vt_\ep^3 |\vu_\ep| \big]_{\rm res} \mathds{1}_{\{ \vt_\ep \leq M_1 \}} \dx
\leq \frac{C M_1^3}{\ep} |\mathcal{M}_{\rm res}|^{1/2} \| \vu_\ep \|_{L^2}
\leq \frac{c_1}{8} \| \vu_\ep \|^2_{L^2} + C(M_1) \mathcal{E}_\ep .
\]
On the set $\{ \vt_\ep > M_1 \}$ we have $\vt_\ep^{\beta/2} \leq 2 w_M$, implying
\[
\vt_\ep^6 \leq M_1^{6 - \beta} \vt_\ep^\beta \leq 4 M_1^{6 - \beta} w_M^2 .
\]
Combining this with Lemma \ref{UB:LP} and \eqref{UB:wM} yields
\[
\begin{aligned}
	\frac{C}{\ep} \int_{\Ome} \vt_\ep^3 |\vu_\ep| \mathds{1}_{\{ \vt_\ep > M_1 \}} \dx
	&\leq \frac{c_1}{8} \| \vu_\ep \|^2_{L^2} + \frac{C_*}{\ep^2} \int_{\Ome} \vt_\ep^6 \mathds{1}_{\{ \vt_\ep > M_1 \}} \dx \\
	&\leq \frac{c_1}{8} \| \vu_\ep \|^2_{L^2} + \frac{4 C_* C_P^2 M_1^{6 - \beta}}{\ep^2} \| \Grad \vt_\ep^{\beta/2} \|^2_{L^2},
\end{aligned}
\]
where $C_*$ does not depend on $M$. Since $\beta > 6$, we can fix $M$ such that $4 C_* C_P^2 M_1^{6 - \beta} \leq c_2/4$. Collecting the estimates for $J_1$, we conclude
\begin{equation} \label{HB:J1}
	|J_1| \leq \int_0^\tau \Big( \frac{c_1}{4} \| \vu_\ep \|^2_{W^{1,2}} + \frac{c_2}{4 \ep^2} \| \Grad \vt_\ep^{\beta/2} \|^2_{L^2} \Big) \dt + C \int_0^\tau \mathcal{E}_\ep \dt .
\end{equation}

\paragraph{Conclusion.} Therefore, substituting the estimates \eqref{UB:diss}, \eqref{HB:J2}, \eqref{HB:J3}, \eqref{HB:J1} and \eqref{HL:E0} in  \eqref{HB:REI}, we conclude
\[
\frac{1}{2} \mathcal{E}_\ep(\tau)
+ \frac{3}{4} \int_0^\tau \Big( c_1 \| \vu_\ep \|^2_{W^{1,2}}
+ \frac{c_2}{\ep^2} \big( \| \Grad \log \vt_\ep \|^2_{L^2} + \| \Grad \vt_\ep^{\beta/2} \|^2_{L^2} \big) \Big) \dt
\leq C + C \int_0^\tau \mathcal{E}_\ep \dt .
\]
We apply Gronwall's lemma to $\mathcal E_\ep$ and then return to the same inequality to bound the dissipation.

\begin{Proposition} \label{HB:P}
	There exist $\ep_0 > 0$ and $C > 0$, independent of $\ep$ and $L_\ep$, such that, for $0 < \ep \leq \ep_0$, the following uniform bounds hold:
	\begin{align}
		\sup_{t \in (0,T)} \int_{\Ome} E_\ep \big( \vr_\ep, \vt_\ep, \vu_\ep \,\big|\, \vr_{s,\ep}, \Ov{\vt} + \ep \Theta_H, 0 \big) \dx &\leq C, \label{HB:b1}\\
		\int_0^T \Big( \| \vu_\ep \|^2_{W^{1,2}(\Ome)}
		+ \Big\| \frac{\Grad \log \vt_\ep}{\ep} \Big\|^2_{L^2(\Ome)} + \Big\| \frac{\Grad \vt_\ep^{\beta/2}}{\ep} \Big\|^2_{L^2(\Ome)} \Big) \dt &\leq C . \label{HB:b2}
	\end{align}
\end{Proposition}
As a simple consequence of the above proposition, we have 
\begin{Corollary} \label{UB:C}
	Under the hypotheses of Proposition \ref{HB:P},
	\begin{align}
		\sup_{t \in (0,T)} \Big( \Big\| \Big[ \frac{\vr_\ep - \vr_{s,\ep}}{\ep} \Big]_{\rm ess} \Big\|_{L^2(\Ome)} + \Big\| \Big[ \frac{\vt_\ep - \Ov{\vt}}{\ep} \Big]_{\rm ess} \Big\|_{L^2(\Ome)} \Big) &\leq C, \label{UB:c1}\\
		\sup_{t \in (0,T)} \Big( |{\rm res}(t)| + \int_{\Ome} \big[ \vr_\ep e(\vr_\ep, \vt_\ep) + \vr_\ep |s(\vr_\ep, \vt_\ep)| \big]_{\rm res} \dx \Big) &\leq C \ep^2, \label{UB:c2}\\
		\sup_{t \in (0,T)} \int_{\Ome} \vr_\ep |\vu_\ep|^2 \dx &\leq C, \label{UB:c3}\\
		\int_0^T \Big\| \frac{\vt_\ep - \Ov{\vt}}{\ep} \Big\|^2_{W^{1,2}(\Ome)} \dt &\leq C . \label{UB:c4}
	\end{align}
\end{Corollary}

\begin{proof}
	\eqref{UB:c1} to \eqref{UB:c3} follow from \eqref{HB:b1}, \eqref{UB:coer1}, \eqref{UB:coer2} and \eqref{HL:L1}. For \eqref{UB:c4},
	\[
	|\Grad \vt| \leq 2 \Ov{\vt} |\Grad \log \vt| \ \mbox{on} \ \{ \vt \leq 2 \Ov{\vt} \}, \qquad
	|\Grad \vt| \leq C |\Grad \vt^{\beta/2}| \ \mbox{on} \ \{ \vt > 2 \Ov{\vt} \},
	\]
	so that $\| \Grad (\vt_\ep - \tH) / \ep \|_{L^2(0,T; L^2)} \leq C$ by \eqref{HB:b2}, \eqref{HL:L1}. As $\vt_\ep - \tH \in W^{1,2}_0(\Ome)$, Lemma \ref{UB:LP} applies. Finally, $\vt_\ep - \Ov{\vt} = (\vt_\ep - \tH) + \ep \Theta_H$.
\end{proof}

\section{Convergence via the relative energy inequality}
\label{CV}

Throughout this section, the hypotheses of Theorem \ref{MT} hold and $0 < \ep \leq \ep_0$. The constant $C$ is independent of $\ep$ and $L_\ep$, and $a \in L^1(0,T)$ denotes a generic non-negative function independent of $\ep$ and $L_\ep$.
{
	We write $a(t)$ to distinguish this function from the radiation constant in \eqref{pressure}. Suprema involving weak solutions are essential suprema.
	In the relative energy estimates, all integrals in space and all spatial norms without a specified domain are taken over $\Ome$. We indicate explicitly the norms on $\Omega$ and on its subsets.
}

\subsection{Cut-off and test functions}
\label{CV:setup}

\begin{figure}[H]
	\centering
	\begin{tikzpicture}[scale=0.4, >=Stealth]
		\fill[blue!6] (-6,-6) rectangle (6,6);
		\draw[dashed, thick, blue!70!black] (-6,-6) rectangle (6,6);
		\node[blue!70!black, font=\small, anchor=north east] at (5.9,5.9) {$Q_\ep$};
		\draw[thick] (-7.5,-7.5) rectangle (7.5,7.5);
		\node[anchor=south, font=\small] at (0,7.55) {$\mathbb{T}^{d-1}_{L_\ep} \simeq [-L_\ep, L_\ep]^{d-1}$};
		\draw[<->, gray] (-8.1,-2) -- (-8.1,2);
		\draw[<->, gray] (8.1,-2) -- (8.1,2);
		\node[gray, font=\scriptsize, rotate=90] at (-8.8,0) {periodic};
		\draw[dotted, thick, blue!70!black] (0,0) circle (4.0);
		\node[blue!70!black, font=\scriptsize, anchor=west] at (2.9,3.4) {${\rm supp}\, \psi_\ep$};
		\fill[green!18] (0,0) circle (1.5);
		\fill[orange!40, even odd rule] (0,0) circle (2.7) (0,0) circle (1.5);
		\draw[orange!80!black] (0,0) circle (2.7);
		\draw[orange!80!black] (0,0) circle (1.5);
		\fill[red!55] (-0.5,-0.5) rectangle (0.5,0.5);
		\draw[->, thin] (0,0) -- (-1.06,1.06);
		\node[font=\scriptsize, anchor=south east] at (-0.8,0.9) {$\tfrac{\lambda_\ep}{4}$};
		\draw[->, thin] (0,0) -- (2.7,0);
		\node[font=\scriptsize, anchor=south] at (2.05,0) {$\tfrac{\lambda_\ep}{2}$};
		\draw[->, thin] (0,0) -- (0,-4.0);
		\node[font=\scriptsize, anchor=west] at (0,-3.4) {$\lambda_\ep$};
		\draw[->, orange!80!black] (-4.6,-3.6) -- (-2.0,-1.3);
		\node[orange!80!black, font=\small, anchor=north east] at (-4.4,-3.5) {$A_\ep$};
		\draw[->, red!70!black] (4.6,-4.6) -- (0.45,-0.45);
		\node[red!70!black, font=\scriptsize, anchor=north west] at (4.3,-4.5) {$[-\ell,\ell]^{d-1}$};
		\draw[decorate, decoration={brace, amplitude=4pt}] (-6,6.3) -- (6,6.3)
		node[midway, above=3pt, font=\scriptsize] {$4 \lambda_\ep$};
		\draw[decorate, decoration={brace, amplitude=4pt, mirror}] (-7.5,-7.9) -- (7.5,-7.9)
		node[midway, below=4pt, font=\scriptsize] {$2 L_\ep$};
	\end{tikzpicture}
	\caption{Horizontal plane $x_h \in \mathbb{T}^{d-1}_{L_\ep}$. Boundary data on $[-\ell,\ell]^{d-1}$ (red). $\zeta_\ep = 1$ on $\{ |x_h| \leq \lambda_\ep/4 \}$ (green). ${\rm supp}\, \nabla_h \zeta_\ep \subset \Ov{A_\ep}$ (orange). $\vc{V}_\ep$, $\psi_\ep$ supported in $Q_\ep$ (blue). Not to scale.}
	\label{fig:plane}
\end{figure}
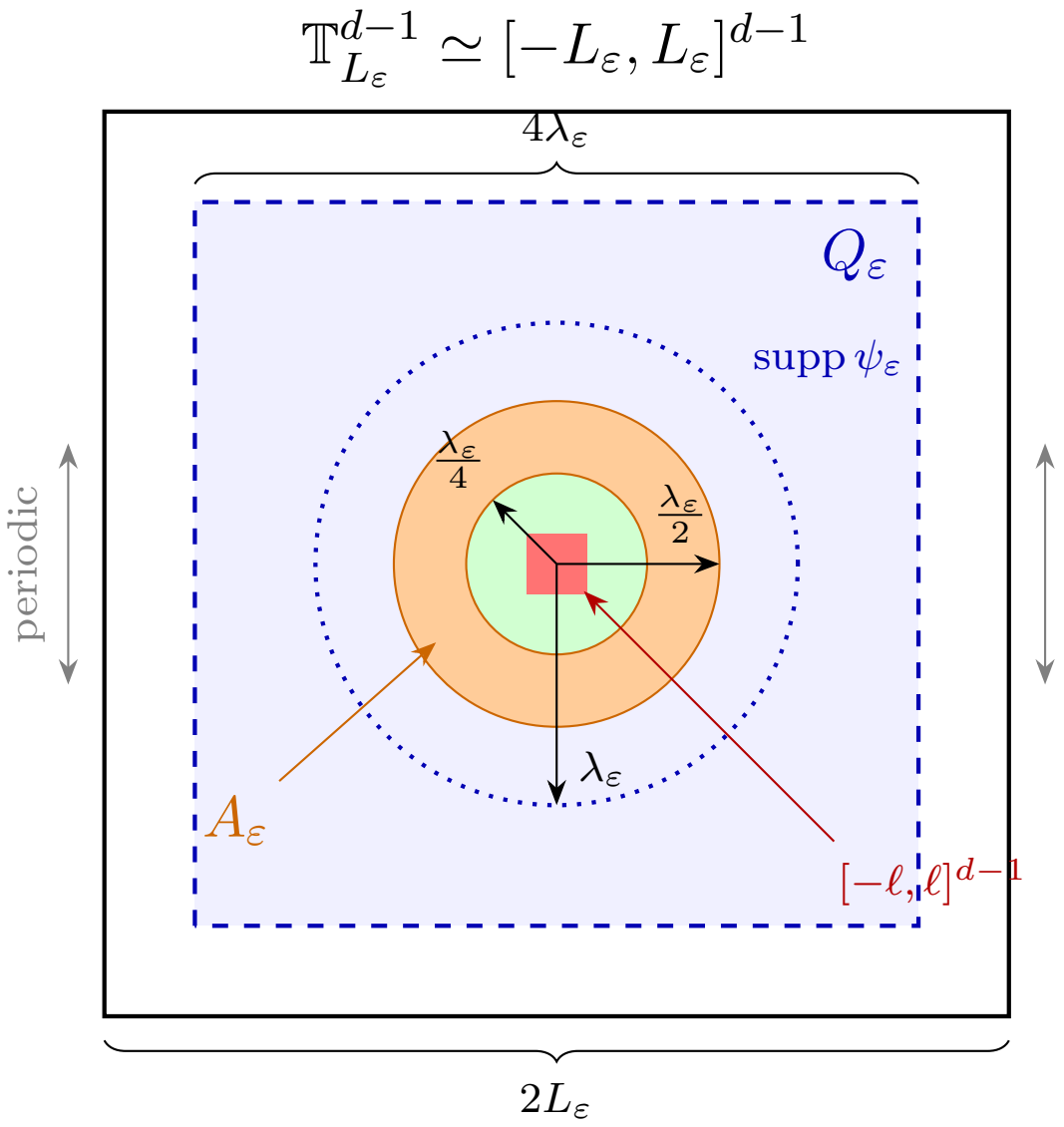

\paragraph{Cut-off.} The solution $(\vU, \Theta, \Pi)$ of Theorem \ref{MT} is defined on $\Omega$ and is not $2 L_\ep$-periodic in $x_h$, so it is not an admissible test function in \eqref{rel_enrgy}. We localize it horizontally by a smooth cut-off function supported in $\{ |x_h| \leq \lambda_\ep/2 \}$, where
\begin{equation} \label{CV:lam}
	4\sqrt{d-1}\,\ell < \lambda_\ep \leq \frac{L_\ep}{2}, \qquad \lambda_\ep \to \infty, \qquad \ep \lambda_\ep \to 0 .
\end{equation}
The condition $\ep \lambda_\ep \to 0$ is needed to control the limit pressure and the corrector, see \eqref{CV:I3est} and \eqref{CV:I21} to \eqref{CV:I24} below. Let $\zeta \in C^\infty_c(\R^{d-1})$, $0 \leq \zeta \leq 1$, $\zeta = 1$ on $\{ |y| \leq \frac{1}{4} \}$, $\zeta = 0$ on $\{ |y| \geq \frac{1}{2} \}$, and

\[
\zeta_\ep(x_h) := \zeta \Big( \frac{x_h}{\lambda_\ep} \Big), \qquad
|\nabla_h \zeta_\ep| \leq \frac{C}{\lambda_\ep}, \qquad |\nabla_h^2 \zeta_\ep| \leq \frac{C}{\lambda_\ep^2} .
\]
We have to use the Bogovskii operators of  Lemma \ref{MT:LB} on two sets of scale $\lambda_\ep$. The annulus $A_\ep$ contains the support of $\nabla_h \zeta_\ep$. On $A_\ep$ we correct the divergence of $\zeta_\ep \vU$, as $\Div (\zeta_\ep \vU) = \nabla_h \zeta_\ep \cdot \vU_h$. The box $Q_\ep$ contains the support of the corrector $\vc{V}_\ep$ defined below. In the notation \eqref{MT:AQ} we set
\[
A_\ep := A_{\lambda_\ep}, \qquad Q_\ep := Q_{\lambda_\ep}, \qquad {\rm supp}\, \nabla_h \zeta_\ep \subset \Ov{A_\ep} .
\]
As $2 \lambda_\ep \leq L_\ep$, both sets lie in the fundamental cell $[-L_\ep, L_\ep]^{d-1} \times (0,1)$, see Figure~\ref{fig:plane}.

\paragraph{Test functions.} We take
\begin{equation} \label{CV:test}
	\rH = \vr_{s,\ep} + \ep R_\ep, \qquad \tH = \Ov{\vt} + \ep \Theta_\ep, \qquad \uH = \vU_\ep + \ep \vc{V}_\ep,
\end{equation}
where
\begin{equation} \label{CV:TU}
	\Theta_\ep := \Theta_H + \zeta_\ep \big( \Theta - \Theta_\infty \big), \qquad
	\vU_\ep := \zeta_\ep \vU + \vc{w}_\ep, \qquad \vc{w}_\ep := \mathcal{B}_{A_\ep} \big[ - \nabla_h \zeta_\ep \cdot \vU_h \big],
\end{equation}
and $R_\ep$ is defined by
\begin{equation} \label{CV:Rdef}
	p \big( \vr_{s,\ep} + \ep R_\ep, \Ov{\vt} + \ep \Theta_\ep \big) = p(\vr_{s,\ep}, \Ov{\vt}) .
\end{equation}
The corrector $\vc{V}_\ep$, defined in \eqref{CV:V} below, is the counterpart of the first-order velocity $\vU^{(1)}$ in \eqref{FL:ansatz}. It cancels the terms in \eqref{rel_enrgy} that are linear in $(\vr_\ep - \rH, \vt_\ep - \tH)$, which are not controlled by the relative energy.

{
	In dimension three, integration of $\Div(\zeta_\ep\vU)$ over the cell gives zero, and $A_\ep$ is connected. In dimension two we use
	\[
	\partial_1\int_0^1 U_1(x_1,z)\,{\rm d}z= -U_2(x_1,1)+U_2(x_1,0)=0 .
	\]
	This constant flux belongs to $L^2(\R)$ and hence vanishes. Thus $\nabla_h\zeta_\ep\cdot\vU_h$ has zero mean on each component of $A_\ep$. By Lemma~\ref{MT:LB},
}
\[
\Div \vU_\ep = 0, \qquad \vU_\ep|_{\partial \Ome} = 0, \qquad \Theta_\ep|_{\partial \Ome} = \Theta_B, \qquad \pt \Theta_\ep = \zeta_\ep \pt \Theta .
\]

\begin{Lemma} \label{CV:LR}
	For $\ep \leq \ep_0$, \eqref{CV:Rdef} has a unique solution $R_\ep$ with $\ep |R_\ep| \leq \Ov{\vr}/4$. It is of class $C^1$, and
	\begin{equation} \label{CV:R1}
		|R_\ep| \leq C |\Theta_\ep|, \qquad
		\big| R_\ep + \Ov{\vr} \alpha \Theta_\ep \big| \leq C \ep |\Theta_\ep| .
	\end{equation}
\end{Lemma}

\begin{proof}
	Existence, uniqueness and regularity follow from $\partial_\vr p > 0$ and the implicit function theorem. The relation \eqref{CV:Rdef} gives
	\[
	a_1 R_\ep + a_2 \Theta_\ep = 0,
	\]
	\[
	a_1 := \int_0^1 \partial_\vr p(\vr_{s,\ep} + \xi \ep R_\ep, \Ov{\vt} + \xi \ep \Theta_\ep) \, {\rm d}\xi, \qquad
	a_2 := \int_0^1 \partial_\vt p(\vr_{s,\ep} + \xi \ep R_\ep, \Ov{\vt} + \xi \ep \Theta_\ep) \, {\rm d}\xi .
	\]
	Since $a_1$ is bounded away from zero and $a_2$ is bounded, $|R_\ep|\le C|\Theta_\ep|$. Now \eqref{UB:hydro1} and the uniform bound on $\Theta_\ep$ imply $|a_1-\Ov p_\vr|+|a_2-\Ov p_\vt|\le C\ep$. Recalling $\Ov{\vr}\alpha=\Ov p_\vt/\Ov p_\vr$, we have
	\[
	\big| R_\ep + \Ov{\vr} \alpha \Theta_\ep \big| = \Big| \frac{a_2}{a_1} - \frac{\Ov{p}_\vt}{\Ov{p}_\vr} \Big| |\Theta_\ep| \leq C \ep |\Theta_\ep| .
	\]
	As $|\Theta_\ep| \leq C$, also $\ep |R_\ep| \leq C \ep$. Together with \eqref{UB:hydro1}, this gives $(\rH, \tH) \in K'$ for $\ep \leq \ep_0$. 
\end{proof}

\paragraph{Corrector.} Let $b \in C^\infty_c(0,1)$, $\int_0^1 b \, {\rm d}z = 1$, and
\[
\psi_\ep := \zeta \Big( \frac{x_h}{2 \lambda_\ep} \Big) b(z), \qquad
m_\ep(t) := \frac{\Ov{p}_\vt}{\Ov{\vr}} \frac{\int_{\Ome} \zeta_\ep \pt \Theta \dx}{\int_{\Ome} \psi_\ep \dx} .
\]
The mean is subtracted on $Q_\ep$ so that the correction vanishes outside this box. We set
\begin{equation} \label{CV:V}
	\vc{V}_\ep := \mathcal{B}_{Q_\ep} \left[ \frac{1}{\Ov{p}_\vr} \Big( \frac{\Ov{p}_\vt}{\Ov{\vr}} \big( \pt \Theta_\ep + \vU_\ep \cdot \Grad \Theta_\ep \big) - \vU_\ep \cdot \Grad G - m_\ep \psi_\ep \Big) \right] .
\end{equation}
As $\int_{\Ome} \vU_\ep \cdot \Grad \Theta_\ep \dx = \int_{\Ome} \vU_\ep \cdot \Grad G \dx = 0$, the argument of $\mathcal{B}_{Q_\ep}$ has zero mean. It has zero trace on the plates since the prescribed temperatures are independent of time and $\vU_\ep=0$ there. Its horizontal support stays away from the sides of $Q_\ep$. Thus $\vc{V}_\ep|_{\partial Q_\ep} = 0$ and
\begin{equation} \label{CV:divV}
	\Ov{p}_\vr \Div \vc{V}_\ep = \frac{\Ov{p}_\vt}{\Ov{\vr}} \big( \pt \Theta_\ep + \vU_\ep \cdot \Grad \Theta_\ep \big) - \vU_\ep \cdot \Grad G - m_\ep \psi_\ep .
\end{equation}

\paragraph{Residual equations.} Let $\Pi_\ep := \zeta_\ep \big( \Pi - \langle \Pi \rangle_{A_\ep} \big)$, where $\langle \cdot \rangle_{A_\ep}$ is the mean over $A_\ep$, and $\Ov{\mathbb{S}}(\Grad \vc{v}) := \mathbb{S}(\Ov{\vt}, \Grad \vc{v})$. 
{
	Define the residuals by
}
\begin{equation} \label{CV:resU}
	\Ov{\vr} \big( \pt \vU_\ep + \vU_\ep \cdot \Grad \vU_\ep \big) + \Grad \Pi_\ep - \Div \Ov{\mathbb{S}}(\Grad \vU_\ep) + \Ov{\vr} \alpha \Theta_\ep \Grad G = \mathcal{R}^{\vU}_\ep,
\end{equation}
\begin{equation} \label{CV:resT}
	\Ov{\vr} \; \Ov{c}_p \big( \pt \Theta_\ep + \vU_\ep \cdot \Grad \Theta_\ep \big) - \Ov{\vr} \Ov{\vt} \alpha \vU_\ep \cdot \Grad G - \Ov{\kappa} \Delta \Theta_\ep = \mathcal{R}^\Theta_\ep .
\end{equation}
{
	For the estimate we set
}

{
	\begin{equation}\label{CV:tail}
		\begin{aligned}
			\varsigma(\lambda) := {}&
			\sum_{2j+k\leq 2}
			\big\|\pt^j\Grad^k(\vU,\Theta-\Theta_\infty)\big\|_{L^2((0,T)\times\{|x_h|>\lambda/4\})}
			+ e^{-\gamma\lambda/8}\\
			&+\|\Grad\Pi\|_{L^2((0,T)\times\{|x_h|>\sqrt\lambda\})}
			+\lambda^{-1/4}\|\Grad\Pi\|_{L^2((0,T)\times\Omega)} .
		\end{aligned}
	\end{equation}
	Here the horizontal restrictions are taken in $\Omega$. By \eqref{MT:reg}, $\varsigma(\lambda)\to0$ as $\lambda\to\infty$.
}
\begin{Lemma} \label{CV:Lres}
	{
		Let $(\vU,\Theta,\Pi)$ satisfy \eqref{OB} and \eqref{MT:reg}, and let $\vU_\ep,\Theta_\ep$ be given by \eqref{CV:TU}. For $\lambda_\ep$ as in \eqref{CV:lam}, the residuals in \eqref{CV:resU}, \eqref{CV:resT} are
		\[
		\begin{aligned}
			\mathcal R^{\vU}_\ep
			={}&\Ov\vr\big(\pt\vc w_\ep+\zeta_\ep\vU\cdot\Grad(\vU_\ep-\vU)
			+\vc w_\ep\cdot\Grad\vU_\ep\big)
			+(\Pi-\langle\Pi\rangle_{A_\ep})\nabla_h\zeta_\ep\\
			&-\Div\Ov{\mathbb S}\big(\vU\otimes\nabla_h\zeta_\ep+\Grad\vc w_\ep\big)
			-\Ov{\mathbb S}(\Grad\vU)\nabla_h\zeta_\ep
			+\Ov\vr\alpha(\Theta_\ep-\zeta_\ep\Theta)\Grad G,\\
			\mathcal R^\Theta_\ep
			={}&\Ov\vr\,\Ov c_p\big(\zeta_\ep\vU\cdot\Grad(\Theta_\ep-\Theta)
			+\vc w_\ep\cdot\Grad\Theta_\ep\big)
			-\Ov\vr\,\Ov\vt\alpha\,\vc w_\ep\cdot\Grad G\\
			&-\Ov\kappa\big(2\nabla_h\zeta_\ep\cdot\nabla_h(\Theta-\Theta_\infty)
			+(\Theta-\Theta_\infty)\Delta_h\zeta_\ep\big).
		\end{aligned}
		\]
		Apart from the terms containing $(1-\zeta_\ep)\Theta_H$ or $\Theta_H-\Theta_\infty$ and its gradient, these terms are supported in $\Ov{A_\ep}$. In both dimensions,
	}
	\begin{equation} \label{CV:resb}
		\| \mathcal{R}^{\vU}_\ep \|_{L^2(0,T; W^{-1,2}(\Ome))} + \| \mathcal{R}^\Theta_\ep \|_{L^2(0,T; L^2(\Ome))} \leq C \varsigma(\lambda_\ep) .
	\end{equation}
\end{Lemma}

{
	The proof is given in Appendix~\ref{app:res}. For $d=2$ we estimate the difference of the pressure means on the two components of $A_\ep$.
}

\paragraph{Notation.} For the solution $(\vr_\ep, \vt_\ep, \vu_\ep)$ let
\[
R^{\rm sol} := \frac{\vr_\ep - \vr_{s,\ep}}{\ep}, \qquad
\Theta^{\rm sol} := \frac{\vt_\ep - \Ov{\vt}}{\ep}, \qquad
\vr_\ep - \rH = \ep (R^{\rm sol} - R_\ep), \qquad
\vt_\ep - \tH = \ep (\Theta^{\rm sol} - \Theta_\ep),
\]
\[
s = s(\vr_\ep, \vt_\ep), \qquad \sH = s(\rH, \tH), \qquad \pH = p(\rH, \tH), \qquad
\vc{q} = \vc{q}(\vt_\ep, \Grad \vt_\ep), \qquad \hat{\vc{q}} = \vc{q}(\tH, \Grad \tH),
\]
\[
\mathcal{E}_\ep(t) := \int_{\Ome} E_\ep(\vr_\ep, \vt_\ep, \vu_\ep \,|\, \rH, \tH, \uH)(t, \cdot) \dx .
\]

\begin{Lemma} \label{CV:Lprop}
	{
		The functions in \eqref{CV:test} are admissible in \eqref{rel_enrgy} by approximation and $(\rH,\tH)\in K'$. On $\Ome$, for a.a. $t\in(0,T)$,
		\begin{equation}\label{CV:prop}
			\begin{aligned}
				\|\Theta_\ep\|_{W^{1,2}\cap W^{1,\infty}}
				+\|(R_\ep,\vU_\ep)\|_{L^2\cap L^\infty}
				+\ep^{-1}\|R_\ep+\Ov\vr\alpha\Theta_\ep\|_{L^2\cap L^\infty}&\le C,\\
				\|\vU_\ep\|_{W^{1,\infty}\cap W^{2,5}}^2+
				\|(\Delta\Theta_\ep,\pt\Theta_\ep,\pt\vU_\ep)\|_{L^2\cap L^\infty}^2&\le a(t),\\
				\sup_{s\in[0,T]}\|\vc V_\ep(s)\|_{W^{1,2}\cap L^\infty}&\le C\lambda_\ep,\\
				\|\vc V_\ep\|_{W^{1,\infty}}^2+\|\pt\vc V_\ep\|_{L^2\cap L^\infty}^2&\le\lambda_\ep^2 a(t).
			\end{aligned}
		\end{equation}
	}
\end{Lemma}

{
	\begin{proof}
		Set $X=(\vU,\Theta-\Theta_\infty)$, $q=2,5$. By \eqref{MT:reg}, $\pt X\in L^2(0,T;W^{2,q}(\Omega))$ and $\pt^2X\in L^2(0,T;L^q(\Omega))$. The time trace embedding $(L^q(\Omega),W^{2,q}(\Omega))_{1/2,2}\hookrightarrow W^{1,q}(\Omega)$ gives
		\[
		X\in C([0,T],W^{2,q}(\Omega)),\qquad \pt X\in C([0,T],W^{1,q}(\Omega)).
		\]
		By Lemma~\ref{MT:LB} and $|\nabla_h^j\zeta_\ep|\le C\lambda_\ep^{-j}$ for $j=1,2$,
		\[
		\|\vc w_\ep\|_{W^{2,q}_0(A_\ep)}+\|\pt\vc w_\ep\|_{W^{1,q}_0(A_\ep)}
		\le C\big(\|\vU\|_{W^{1,q}(A_\ep)}+\|\pt\vU\|_{L^q(A_\ep)}\big).
		\]
		Zero extension, Lemma~\ref{HL:L} and \eqref{CV:R1} prove the first two bounds.
		
		Let $F_\ep$ denote the argument of $\mathcal B_{Q_\ep}$ in \eqref{CV:V}. Since $\int_{\Ome}\psi_\ep\dx=c\lambda_\ep^{d-1}$,
		\[
		\|(\pt^j m_\ep)\psi_\ep\|_{W^{1,q}(Q_\ep)}
		\le C\lambda_\ep^{(d-1)(1/q-1/2)}\|\pt^{j+1}\Theta\|_{L^2(\Omega)},\qquad j=0,1 .
		\]
		The product rule in \eqref{CV:V} and the traces above give
		\[
		F_\ep\in C([0,T],W^{1,q}_0(Q_\ep)),\quad
		\sup_{s\in[0,T]}\|F_\ep(s)\|_{W^{1,q}(Q_\ep)}\le C,\quad
		\|\pt F_\ep(t)\|_{L^q(Q_\ep)}^2\le a(t).
		\]
		Apply Lemma~\ref{MT:LB} with $k=1$ to $F_\ep$ and $k=0$ to $\pt F_\ep$. Sobolev embedding after zero extension gives the last two bounds.
		
		Finally $\rH,\tH$ are $C^1$ by \eqref{CV:Rdef} and the time traces, while
		\[
		\uH\in C([0,T],W^{2,5}(\Ome))\cap W^{1,2}(0,T;W^{1,5}(\Ome)).
		\]
		Reflection and mollification in time preserve the zero boundary values. The approximations converge in $C([0,T],C^1(\Ov{\Ome}))$ and their time derivatives in $L^2(0,T;L^\infty(\Ome))$. By \eqref{def:reg} and \eqref{HB:b1} we may pass to the limit in \eqref{rel_enrgy}.
	\end{proof}
}

\subsection{The relative energy inequality with the test functions}
\label{CV:red-sec}

We apply Proposition~\ref{RE:P} with \eqref{CV:test}. We denote
the six terms on the right of \eqref{rel_enrgy}, in their order
of appearance, by $\int_0^\tau\mathcal J_i\,{\rm d}t$,
$1\le i\le6$. We expand them in Appendix~\ref{app:algebra}.
In \eqref{CV:red}, the three viscous integrands are summed
before integration, and the same convention applies to the
three heat flux integrands.

\begin{Proposition} \label{CV:Pred}
	For a.a. $\tau \in (0,T)$,
	\begin{equation} \label{CV:red}
		\begin{aligned}
			& \mathcal{E}_\ep(\tau)
			+ \int_0^\tau \int_{\Ome} \Big( \frac{\tH}{\vt_\ep} - 1 \Big) \mathbb{S}(\vt_\ep, \Grad \vu_\ep) : \Grad \vu_\ep \dxdt \\
			& + \int_0^\tau \int_{\Ome} \Big( \frac{\vt_\ep}{\tH} - 1 \Big) \mathbb{S}(\tH, \Grad \uH) : \Grad \uH \dxdt \\
			& + \int_0^\tau \int_{\Ome} \Big( \mathbb{S}(\tH, \Grad \uH) - \mathbb{S}(\vt_\ep, \Grad \vu_\ep) \Big) : \Grad (\uH - \vu_\ep) \dxdt \\
			& + \frac{1}{\ep^2} \int_0^\tau \int_{\Ome} \Big( 1 - \frac{\tH}{\vt_\ep} \Big) \frac{\vc{q} \cdot \Grad \vt_\ep}{\vt_\ep} \dxdt
			+ \frac{1}{\ep^2} \int_0^\tau \int_{\Ome} \Big( 1 - \frac{\vt_\ep}{\tH} \Big) \frac{\hat{\vc{q}} \cdot \Grad \tH}{\tH} \dxdt \\
			& + \frac{1}{\ep^2} \int_0^\tau \int_{\Ome} \Big( \frac{\vc{q}}{\vt_\ep} - \frac{\hat{\vc{q}}}{\tH} \Big) \cdot \Grad (\tH - \vt_\ep) \dxdt \\
			& \leq \mathcal{E}_\ep(0) + \int_0^\tau \big( I_1 + I_2 + I_3 + I_4 + I_5 \big) \dt ,
		\end{aligned}
	\end{equation}
	where
	\[
	\begin{aligned}
		I_1 :=& - \big\langle \mathcal{R}^{\vU}_\ep, \vu_\ep - \uH \big\rangle - \frac{1}{\Ov{\vt}} \int_{\Ome} (\Theta^{\rm sol} - \Theta_\ep) \mathcal{R}^\Theta_\ep \dx ,\\
		I_2 := & - \ep \int_{\Ome} \vr_\ep \big( \pt \vc{V}_\ep + \vU_\ep \cdot \Grad \vc{V}_\ep + \vc{V}_\ep \cdot \Grad \vU_\ep + \ep \vc{V}_\ep \cdot \Grad \vc{V}_\ep \big) \cdot (\vu_\ep - \uH) \dx \\
		& - \int_{\Ome} \vr_\ep (s - \sH) \vc{V}_\ep \cdot \Grad \Theta_\ep \dx
		- \ep \int_{\Ome} \Big( R^{\rm sol} - \frac{\vr_\ep R_\ep}{\rH} \Big) \Grad G \cdot \vc{V}_\ep \dx
		- \ep \int_{\Ome} \Grad \Pi_\ep \cdot \vc{V}_\ep \dx ,\\
		I_3 :=& \int_{\Ome} \Grad \Pi_\ep \cdot \vu_\ep \dx ,\\
		I_4 := &\frac{m_\ep}{\Ov{p}_\vr} \int_{\Ome} \Big( \Ov{p}_\vr (R^{\rm sol} - R_\ep) + \Ov{p}_\vt (\Theta^{\rm sol} - \Theta_\ep) \Big) \psi_\ep \dx ,
	\end{aligned}
	\]
	
	and $I_5 := I_{5,1} + \dots + I_{5,5}$,
	\begin{align*}
		I_{5,1} :=& \int_{\Ome} \Big( \Ov{\mathbb{S}}(\Grad \vU_\ep) - \mathbb{S}(\tH, \Grad \uH) \Big) : \Grad (\vu_\ep - \uH) \dx
		+ \int_{\Ome} \Big( \frac{\vt_\ep}{\tH} - 1 \Big) \mathbb{S}(\tH, \Grad \uH) : \Grad \uH \dx ,\\
		I_{5,2} := & \int_{\Ome} \Big( \frac{\Div \big( \kappa(\tH) \Grad \Theta_\ep \big)}{\tH} - \frac{\Ov{\kappa}}{\Ov{\vt}} \Delta \Theta_\ep \Big) (\Theta^{\rm sol} - \Theta_\ep) \dx ,\\
		I_{5,3} := & - \int_{\Ome} \Big[ \frac{\vr_\ep (s - \sH)}{\ep} + \frac{\Ov{p}_\vt}{\Ov{\vr}} (R^{\rm sol} - R_\ep) - \frac{\Ov{\vr} \Ov{c}_v}{\Ov{\vt}} (\Theta^{\rm sol} - \Theta_\ep) \Big]
		\big( \pt \Theta_\ep + \vU_\ep \cdot \Grad \Theta_\ep \big) \dx \\
		& - \frac{1}{\ep} \int_{\Ome} \vr_\ep (s - \sH) (\vu_\ep - \uH) \cdot \Grad \Theta_\ep \dx ,\\
		I_{5,4} := & - \int_{\Ome} \vr_\ep (\vu_\ep - \uH) \otimes (\vu_\ep - \uH) : \Grad \uH \dx
		+ \int_{\Ome} \Big( \Ov{\vr} \alpha \Theta_\ep + \frac{\vr_\ep R_\ep}{\rH} \Big) \Grad G \cdot (\vu_\ep - \uH) \dx \\
		& + \ep \int_{\Ome} \frac{(R^{\rm sol} - R_\ep) R_\ep}{\rH} \Grad G \cdot \vU_\ep \dx
		- \int_{\Ome} (\vr_\ep - \Ov{\vr}) \big( \pt \vU_\ep + \vU_\ep \cdot \Grad \vU_\ep \big) \cdot (\vu_\ep - \uH) \dx ,\\
		I_{5,5} :=& - \int_{\Ome} \Big[ \frac{p(\vr_\ep, \vt_\ep) - \pH}{\ep} - \Ov{p}_\vr (R^{\rm sol} - R_\ep) - \Ov{p}_\vt (\Theta^{\rm sol} - \Theta_\ep) \Big] \Div \vc{V}_\ep \dx .
	\end{align*}
	
\end{Proposition}

\begin{proof}
	{
		We collect the terms linear in $R^{\rm sol}-R_\ep$ and $\Theta^{\rm sol}-\Theta_\ep$. For the detailed expansion of $\mathcal J_1,\ldots,\mathcal J_6$ we refer to Appendix~\ref{app:algebra}. The identity $\Grad\pH=\ep\vr_{s,\ep}\Grad G$ first removes the hydrostatic part of the force. After integration by parts in the heat flux, the linear terms in \eqref{CV:s1}, \eqref{CV:s4b}, \eqref{CV:s5} and \eqref{CV:s6} have the following form.
	}
	\[
	\begin{aligned}
		& \int_{\Ome} (R^{\rm sol} - R_\ep) \Big[ \frac{\Ov{p}_\vt}{\Ov{\vr}} \big( \pt \Theta_\ep + \vU_\ep \cdot \Grad \Theta_\ep \big) - \vU_\ep \cdot \Grad G - \Ov{p}_\vr \Div \vc{V}_\ep \Big] \dx \\
		& + \int_{\Ome} (\Theta^{\rm sol} - \Theta_\ep) \Big[ \frac{\Ov{\kappa}}{\Ov{\vt}} \Delta \Theta_\ep - \frac{\Ov{\vr} \Ov{c}_v}{\Ov{\vt}} \big( \pt \Theta_\ep + \vU_\ep \cdot \Grad \Theta_\ep \big) - \Ov{p}_\vt \Div \vc{V}_\ep \Big] \dx .
	\end{aligned}
	\]
	
	To compare the two brackets we use $\Ov{\vr}(\Ov c_p-\Ov c_v)/\Ov{\vt}=\Ov p_\vt^2/(\Ov{\vr}\,\Ov p_\vr)$ in \eqref{CV:resT}. In particular,
	\[
	\frac{\Ov{\kappa}}{\Ov{\vt}} \Delta \Theta_\ep - \frac{\Ov{\vr} \Ov{c}_v}{\Ov{\vt}} \big( \pt \Theta_\ep + \vU_\ep \cdot \Grad \Theta_\ep \big)
	= \frac{\Ov{p}_\vt}{\Ov{p}_\vr} \Big[ \frac{\Ov{p}_\vt}{\Ov{\vr}} \big( \pt \Theta_\ep + \vU_\ep \cdot \Grad \Theta_\ep \big) - \vU_\ep \cdot \Grad G \Big] - \frac{1}{\Ov{\vt}} \mathcal{R}^\Theta_\ep .
	\]
	Hence the second bracket is $\frac{\Ov{p}_\vt}{\Ov{p}_\vr}$ times the first one, up to $- \frac{1}{\Ov{\vt}} \mathcal{R}^\Theta_\ep$. The corrector equation \eqref{CV:divV} gives
	\[
	\frac{\Ov{p}_\vt}{\Ov{\vr}} \big( \pt \Theta_\ep + \vU_\ep \cdot \Grad \Theta_\ep \big) - \vU_\ep \cdot \Grad G - \Ov{p}_\vr \Div \vc{V}_\ep = m_\ep \psi_\ep .
	\]
	Thus $\Ov{p}_\vr \Div \vc{V}_\ep$ cancels $\frac{\Ov{p}_\vt}{\Ov{\vr}} \big( \pt \Theta_\ep + \vU_\ep \cdot \Grad \Theta_\ep \big) - \vU_\ep \cdot \Grad G$ in both brackets. Only $m_\ep \psi_\ep$ and $\mathcal{R}^\Theta_\ep$ remain, and the sum of the linear terms equals
	\begin{equation} \label{CV:s7}
		\frac{m_\ep}{\Ov{p}_\vr} \int_{\Ome} \Big( \Ov{p}_\vr (R^{\rm sol} - R_\ep) + \Ov{p}_\vt (\Theta^{\rm sol} - \Theta_\ep) \Big) \psi_\ep \dx
		- \frac{1}{\Ov{\vt}} \int_{\Ome} (\Theta^{\rm sol} - \Theta_\ep) \mathcal{R}^\Theta_\ep \dx .
	\end{equation}
	
	{
		The first integral in \eqref{CV:s7} is $I_4$ and the second completes $I_1$. Identity \eqref{CV:I3} separates $I_3$ from the pressure correction in $I_2$. By \eqref{CV:s6b}, the part of the force containing $\vc V_\ep$ combines with the reference pressure in $\mathcal J_5$. The remaining terms form $I_5$ and the other contributions to $I_2$. Integrating in time gives \eqref{CV:red}.
	}
\end{proof}

\subsection{Estimates}
\label{CV:est}

Here $C_\delta$ denotes a constant depending on $\delta>0$, where $\delta$ will be fixed in \eqref{CV:delta}. All norms are taken over $\Ome$.

\paragraph{Uniform information.} The sets $\mathcal{M}_{\rm ess}$, $\mathcal{M}_{\rm res}$ are defined after \eqref{UB:K}. Lemma \ref{CV:Lprop} and \eqref{HL:refprop} give
\[
(\rH, \tH)(t,x) \in K', \qquad (\vr_{s,\ep}, \Ov{\vt} + \ep \Theta_H)(x) \in K' .
\]
Hence Lemma \ref{UB:Lcoer} applies to $(\rH, \tH, \uH)$ and to $(\vr_{s,\ep}, \Ov{\vt} + \ep \Theta_H, 0)$, with the same sets $\mathcal{M}_{\rm ess}$, $\mathcal{M}_{\rm res}$ and the same constant. As $[R^{\rm sol}]_{\rm ess} = [(\vr_\ep - \vr_{s,\ep})/\ep]_{\rm ess}$, Corollary \ref{UB:C} and \eqref{HB:b2} give
\begin{equation} \label{CV:U1}
	\sup_{t \in (0,T)} \| [R^{\rm sol}]_{\rm ess} \|_{L^2} + \int_0^T \Big( \| \vu_\ep \|^2_{W^{1,2}} + \frac{1}{\ep^2} \| \Grad \vt_\ep^{\beta/2} \|^2_{L^2} \Big) \dt \leq C .
\end{equation}
Lemma \ref{CV:Lunif} is the counterpart of Corollary \ref{UB:C} for the reference state $(\rH, \tH, \uH)$. Its bounds are linear in $E_\ep$, as needed for the Gronwall argument.

\begin{Lemma} \label{CV:Lunif}
	With $E_\ep = E_\ep(\vr_\ep, \vt_\ep, \vu_\ep \,|\, \rH, \tH, \uH)$,
	\begin{align}
		& \sup_{t \in (0,T)} \mathcal{E}_\ep \leq C, \label{CV:U0}\\
		& \big[ |R^{\rm sol} - R_\ep|^2 + |\Theta^{\rm sol} - \Theta_\ep|^2 + |\vu_\ep - \uH|^2 \big]_{\rm ess} + \vr_\ep |\vu_\ep - \uH|^2 \leq C E_\ep, \label{CV:U2}\\
		& |\mathcal{M}_{\rm res}| + \int_{\Ome} \big[ \vr_\ep + \vr_\ep e(\vr_\ep, \vt_\ep) + \vr_\ep |s(\vr_\ep, \vt_\ep)| \big]_{\rm res} \dx \leq C \ep^2 \mathcal{E}_\ep, \label{CV:U3}\\
		& \int_{\Ome} \big[ 1 + |R^{\rm sol}| + |R_\ep| + |\Theta^{\rm sol}| + |\Theta_\ep| \big]_{\rm res} \dx \leq C \ep \mathcal{E}_\ep, \label{CV:U4}\\
		& \| (\vr_\ep + 1) \mathds{1}_{\mathcal{M}_{\rm res}} \|_{L^{5/3}} \leq C \ep^{6/5}, \qquad
		\| (\vr_\ep + 1) \mathds{1}_{\mathcal{M}_{\rm res}} \|_{L^{6/5}} \leq C \ep^{5/3}, \label{CV:U5}\\
		& \| \vu_\ep - \uH \|_{L^2} + \| \vu_\ep - \uH \|_{L^6} \leq C \| \Grad (\vu_\ep - \uH) \|_{L^2} . \label{CV:U6}
	\end{align}
\end{Lemma}
\begin{proof}
	We compare the two reference states on the same essential and residual sets.
	\begin{itemize}
		\item[-] \emph{Estimate \eqref{CV:U0}.} Let $\widetilde{E}_\ep := E_\ep \big( \vr_\ep, \vt_\ep, \vu_\ep \,\big|\, \vr_{s,\ep}, \Ov{\vt} + \ep \Theta_H, 0 \big)$. We have $\rH - \vr_{s,\ep} = \ep R_\ep$ and $\tH - \Ov{\vt} - \ep \Theta_H = \ep (\Theta_\ep - \Theta_H)$. The upper bounds of Lemma \ref{UB:Lcoer} for $E_\ep$ and the lower bounds for $\widetilde{E}_\ep$ give
		\[
		E_\ep \leq C \widetilde{E}_\ep + C \big( |R_\ep|^2 + |\Theta_\ep - \Theta_H|^2 + \vr_\ep |\uH|^2 \big) .
		\]
		The right-hand side is bounded in $L^\infty(0,T; L^1(\Ome))$ by \eqref{HB:b1}, \eqref{UB:c2}, Lemma \ref{CV:Lprop} and $\ep \lambda_\ep \leq 1$. Indeed, for the last term we use
		\[
		\int_{\Ome}\vr_\ep|\uH|^2\dx
		\le 2\Ov\vr\|\uH\|_{L^2}^2+
		\|\uH\|_{L^\infty}^2\int_{\rm res}\vr_\ep\dx .
		\]
		\item[-] 	\emph{Estimate \eqref{CV:U2} and \eqref{CV:U3}.} These are the lower bounds in \eqref{UB:coer1}, \eqref{UB:coer2}, with $\vr \leq C (1 + \vr e)$. 
		\item[-] \emph{Estimate \eqref{CV:U4}.} On $\mathcal{M}_{\rm res}$, $\ep |R^{\rm sol}| \leq \vr_\ep + C$, $\ep |\Theta^{\rm sol}| \leq \vt_\ep + C$, and $R_\ep$, $\Theta_\ep$ are bounded. Hence \eqref{CV:U4} follows from \eqref{CV:U3}, as $a \vt^4 \leq \vr e$ and H\"older's inequality give $\int_{\mathcal{M}_{\rm res}} \vt_\ep \dx \leq |\mathcal{M}_{\rm res}|^{3/4} \| [\vt_\ep]_{\rm res} \|_{L^4} \leq C \ep^2 \mathcal{E}_\ep$.
		\item[-] 	\emph{Estimate \eqref{CV:U5} and \eqref{CV:U6}.} Estimate \eqref{CV:U5} follows from \eqref{UB:c2}, $\vr^{5/3} \leq C (1 + \vr e)$ and H\"older's inequality. Estimate \eqref{CV:U6} follows from $\vu_\ep - \uH \in W^{1,2}_0(\Ome)$ and Lemmas \ref{UB:LP}, \ref{LC:LS}.
	\end{itemize}
\end{proof}

\paragraph{Dissipative terms.} In \eqref{CV:red} let $\mathcal D_{\mathbb S}$ denote the sum of the first three dissipation integrands and $\mathcal D_{\vc q}$ the sum of the last three, including the factor $\ep^{-2}$.
Let $\mathbb{D}_0 \vc{v} := \Grad \vc{v} + \Grad^t \vc{v} - \frac{2}{d} \Div \vc{v} \, \mathbb{I}$, so that $\mathbb{S}(\vt, \Grad \vc{v}) : \Grad \vc{v} \geq \frac{\mu(\vt)}{2} |\mathbb{D}_0 \vc{v}|^2$.

\begin{Lemma} \label{CV:Lcoer}
	There is $c_3 > 0$ such that, for any $\delta > 0$,
	\begin{align}
		\int_{\Ome} \mathcal{D}_{\mathbb{S}} \dx &\geq (c_3 - \delta) \| \Grad (\vu_\ep - \uH) \|^2_{L^2} - C_\delta \, a \big( \mathcal{E}_\ep + \ep^2 \big), \label{CV:coerS}\\
		\int_{\Ome} \mathcal{D}_{\vc{q}} \dx &\geq \frac{1}{2 \ep^2} \int_{\Ome} \tH \kappa(\vt_\ep) \big| \Grad (\log \vt_\ep - \log \tH) \big|^2 \dx
		- C \big( \ep^2 \mathcal{E}_\ep + \| \Grad \vt_\ep^{\beta/2} \|^2_{L^2} \big) . \label{CV:coerq}
	\end{align}
\end{Lemma}

\begin{proof}
	\emph{Viscous part.} We first expand $\mathbb S$ in the gradient. By the symmetry of its bilinear form,
	\[
	\begin{aligned}
		\mathcal{D}_{\mathbb{S}}
		= & \ \frac{\tH}{\vt_\ep} \mathbb{S} \big( \vt_\ep, \Grad (\vu_\ep - \uH) \big) : \Grad (\vu_\ep - \uH)
		+ \Big[ \Big( 2 \frac{\tH}{\vt_\ep} - 1 \Big) \mathbb{S}(\vt_\ep, \Grad \uH) - \mathbb{S}(\tH, \Grad \uH) \Big] : \Grad (\vu_\ep - \uH) \\
		& + \Big( \frac{\tH}{\vt_\ep} - 1 \Big) \mathbb{S}(\vt_\ep, \Grad \uH) : \Grad \uH
		+ \Big( \frac{\vt_\ep}{\tH} - 1 \Big) \mathbb{S}(\tH, \Grad \uH) : \Grad \uH .
	\end{aligned}
	\]
	On $\{ \vt_\ep \geq \Ov{\vt}/2 \}$, $(\mu(\vt) + \eta(\vt))/\vt \leq C$, $|\mu'| \leq C$, and $\eta \in C^1$ on $[\Ov{\vt}/2, 2 \Ov{\vt}]$. Hence the coefficients of the bracket and of the second line are bounded by $C |\vt_\ep - \tH|$ on ${\rm ess}$, and by $C (1 + \vt_\ep)$ on ${\rm res}$. 
	{
		For the term containing $|\Grad\uH|^2$ on the essential set we use
		\[
		\int_{\rm ess}|\vt_\ep-\tH|\,|\Grad\uH|^2\dx
		\le C\ep\mathcal E_\ep^{1/2}\|\Grad\uH\|_{L^4}^2
		\le C\mathcal E_\ep+C\ep^2\|\Grad\uH\|_{L^4}^4 .
		\]
		On the residual set, $\int_{\rm res}(1+\vt_\ep)^2\dx\le C\ep^2\mathcal E_\ep$ by \eqref{UB:Pinf2} and \eqref{CV:U3}. Applying Young's inequality to the mixed term, we find
	}
	\[
	\begin{aligned}
		\int_{\{ \vt_\ep \geq \Ov{\vt}/2 \}} \mathcal{D}_{\mathbb{S}} \dx
		&\geq c \int_{\{ \vt_\ep \geq \Ov{\vt}/2 \}} |\mathbb{D}_0 (\vu_\ep - \uH)|^2 \dx - \frac{\delta}{2} \| \Grad (\vu_\ep - \uH) \|^2_{L^2}
		\\ &\quad - C_\delta \big( 1+ \| \Grad \uH \|^2_{L^\infty} + \| \Grad \uH \|^4_{L^4} \big) \big( \mathcal{E}_\ep + \ep^2 \big) .
	\end{aligned}
	\]
	{
		For $\vt_\ep<\Ov{\vt}/2$, the factor $\tH/\vt_\ep$ may be large. We keep it in front of the non-negative quadratic form in $\Grad\vu_\ep$.
	}
	On $\{ \vt_\ep < \Ov{\vt}/2 \} \subset {\rm res}$, the viscosity coefficients at $\vt_\ep$ and $\tH$ are bounded, $\mu(\vt_\ep) \geq \underline{\mu}$, and $\tH / \vt_\ep \geq 1$. By the identity
	\[
	\mathcal{D}_{\mathbb{S}}
	= \frac{\tH}{\vt_\ep} \mathbb{S}(\vt_\ep, \Grad \vu_\ep) : \Grad \vu_\ep + \frac{\vt_\ep}{\tH} \mathbb{S}(\tH, \Grad \uH) : \Grad \uH
	- \big( \mathbb{S}(\vt_\ep, \Grad \vu_\ep) + \mathbb{S}(\tH, \Grad \vu_\ep) \big) : \Grad \uH,
	\]
	separating the deviatoric and bulk parts, and Young's inequality,
	\[
	\begin{aligned}
		\mathcal{D}_{\mathbb{S}}
		&\geq c_0 |\mathbb{D}_0 \vu_\ep|^2 - C |\mathbb{D}_0 \vu_\ep| \, |\mathbb{D}_0 \uH| - C |\Div \vu_\ep| \, |\Div \uH| \\
		&\geq c |\mathbb{D}_0 (\vu_\ep - \uH)|^2 - \frac{\delta}{2} |\Grad (\vu_\ep - \uH)|^2 - C_\delta |\Grad \uH|^2 .
	\end{aligned}
	\]
	The bulk term needs $\delta$, as $|\Div \vu_\ep|$ is not controlled pointwise by $|\mathbb{D}_0 \vu_\ep|$, and $\eta(\vt_\ep)$ may vanish. As $|{\rm res}| \leq C \ep^2 \mathcal{E}_\ep$,
	\[
	\int_{\{ \vt_\ep < \Ov{\vt}/2 \}} \mathcal{D}_{\mathbb{S}} \dx
	\geq c \int_{\{ \vt_\ep < \Ov{\vt}/2 \}} |\mathbb{D}_0 (\vu_\ep - \uH)|^2 \dx
	- \frac{\delta}{2} \| \Grad (\vu_\ep - \uH) \|^2_{L^2}
	- C_\delta \ep^2 \mathcal{E}_\ep \| \Grad \uH \|^2_{L^\infty} .
	\]
	We add the two estimates. By Lemma \ref{UB:LK}, $\int_{\Ome} |\mathbb{D}_0 (\vu_\ep - \uH)|^2 \dx \geq 2 \| \Grad (\vu_\ep - \uH) \|^2_{L^2}$, which gives \eqref{CV:coerS} with $c_3 = 2c$. 
	{
		Here Korn's inequality is applied on the whole layer after adding the two bounds. Also, by Lemma~\ref{MT:LB} for $\vc w_\ep$ and Lemma~\ref{CV:Lprop} for $\vc V_\ep$,
		\[
		\|\Grad\uH\|_{L^2}\le C(1+\ep\lambda_\ep),\qquad
		\|\Grad\uH\|_{L^4}^4\le
		\|\Grad\uH\|_{L^2}^2\|\Grad\uH\|_{L^\infty}^2\le a(t).
		\]
	}
	
	\emph{Heat part.} With $\Grad \vt_\ep = \vt_\ep \big( \Grad (\log \vt_\ep - \log \tH) + \Grad \tH / \tH \big)$ and $\Grad \tH = \ep \Grad \Theta_\ep$,
	\[
	\mathcal{D}_{\vc{q}} = \frac{1}{\ep^2} \tH \kappa(\vt_\ep) \big| \Grad (\log \vt_\ep - \log \tH) \big|^2
	+ \frac{1}{\ep} \Big( \kappa(\vt_\ep) - \frac{\vt_\ep}{\tH} \kappa(\tH) \Big) \Grad (\log \vt_\ep - \log \tH) \cdot \Grad \Theta_\ep .
	\]
	We absorb half of the first term by Young's inequality. For the remaining coefficient we use the local $C^1$ regularity of $\kappa$ on the essential set and \eqref{kappa} on the residual set. Thus
	\[
	\mathcal{D}_{\vc{q}} \geq \frac{1}{2 \ep^2} \tH \kappa(\vt_\ep) \big| \Grad (\log \vt_\ep - \log \tH) \big|^2
	- \frac{C}{\kappa(\vt_\ep)} \Big| \kappa(\vt_\ep) - \frac{\vt_\ep}{\tH} \kappa(\tH) \Big|^2 |\Grad \Theta_\ep|^2 ,
	\]
	\[
	\frac{1}{\kappa(\vt_\ep)} \Big| \kappa(\vt_\ep) - \frac{\vt_\ep}{\tH} \kappa(\tH) \Big|^2
	\leq C \ep^2 \big[ |\Theta^{\rm sol} - \Theta_\ep|^2 \big]_{\rm ess} + C \big[ 1 + \vt_\ep^\beta \big]_{\rm res} .
	\]
	Let $M = 2 \Ov{\vt}$, $M_1 = 2^{2/\beta} M$ and $w_M$ as in \eqref{UB:wM}. On $\{ \vt_\ep > M_1 \}$, $\vt_\ep^\beta \leq 4 w_M^2$. By \eqref{UB:wM} and Lemma \ref{UB:LP},
	\[
	\int_{\Ome} \big[ \vt_\ep^\beta \big]_{\rm res} \dx \leq M_1^\beta |\mathcal{M}_{\rm res}| + 4 \int_{\Ome} w_M^2 \dx \leq C \ep^2 \mathcal{E}_\ep + C \| \Grad \vt_\ep^{\beta/2} \|^2_{L^2} .
	\]
	As $\| \Grad \Theta_\ep \|_{L^\infty} \leq C$, this gives \eqref{CV:coerq}. The last term in \eqref{CV:coerq} has time integral of order $\ep^2$ by \eqref{CV:U1}.
\end{proof}

Next, we estimate the terms $I_1, \dots, I_5$ on the right-hand side of the relative energy inequality \eqref{CV:red}.

\paragraph{$I_1$: residuals.} The Poincar\'e inequality \eqref{CV:U6} gives
\[
\big| \big\langle \mathcal{R}^{\vU}_\ep, \vu_\ep - \uH \big\rangle \big| \leq \delta \| \Grad (\vu_\ep - \uH) \|^2_{L^2} + C_\delta \| \mathcal{R}^{\vU}_\ep \|^2_{W^{-1,2}} .
\]
{
	The heat residual can be estimated directly in $L^2$. Indeed, $\tH$ is bounded and $\vr_\ep e(\vr_\ep,\vt_\ep)\geq a\vt_\ep^4$ by \eqref{UB:Pinf2}. On the residual set,
	\begin{equation}\label{CV:resTheta}
		\int_{\rm res}|\Theta^{\rm sol}-\Theta_\ep|^2\dx
		\le \frac{C}{\ep^2}\int_{\rm res}(1+\vt_\ep^4)\dx
		\le C\mathcal E_\ep
	\end{equation}
	by \eqref{CV:U3}. Together with \eqref{CV:U2}, this gives
	\[
	\left|\int_{\Ome}(\Theta^{\rm sol}-\Theta_\ep)\mathcal R^\Theta_\ep\dx\right|
	\le C\mathcal E_\ep^{1/2}\|\mathcal R^\Theta_\ep\|_{L^2}.
	\]
	Thus
}
\begin{equation} \label{CV:I1}
	|I_1| \leq \delta \| \Grad (\vu_\ep - \uH) \|^2_{L^2} + a \, \mathcal{E}_\ep + C_\delta \big( \| \mathcal{R}^{\vU}_\ep \|^2_{W^{-1,2}} + \| \mathcal{R}^\Theta_\ep \|^2_{L^2} \big) .
\end{equation}

\paragraph{$I_2$: corrector.} We write $I_2 = I_{2,1} + \dots + I_{2,4}$, in the order of Proposition \ref{CV:Pred}. 

Let
\[
\vc{W}_\ep := \pt \vc{V}_\ep + \vU_\ep \cdot \Grad \vc{V}_\ep + \vc{V}_\ep \cdot \Grad \vU_\ep + \ep \vc{V}_\ep \cdot \Grad \vc{V}_\ep.
\]
Lemma~\ref{MT:LB} gives a factor $\lambda_\ep$ for $\vc V_\ep$. This is where the condition $\ep\lambda_\ep\to0$ enters. By \eqref{CV:prop},
\[
\| \vc{V}_\ep \|_{W^{1,2} \cap L^\infty} \leq C \lambda_\ep, \qquad
\| \vc{V}_\ep \|_{W^{1,\infty}} + \| \pt \vc{V}_\ep \|_{L^2 \cap L^\infty} \leq \lambda_\ep \, a^{1/2} .
\]
In the $L^2$ estimate for $\vU_\ep\cdot\Grad\vc V_\ep$ we use $\|\vU_\ep\|_{L^\infty}\|\Grad\vc V_\ep\|_{L^2}$. For $\vc V_\ep\cdot\Grad\vU_\ep$ we use $\|\vc V_\ep\|_{L^2}\|\Grad\vU_\ep\|_{L^\infty}$. The last term carries the additional factor $\ep\lambda_\ep\le1$. Thus
\[
\| \vc{W}_\ep \|_{L^2 \cap L^\infty} \leq \lambda_\ep \, a^{1/2} .
\]
We separate the essential and residual sets as in Lemma~\ref{CV:Lunif}. In $I_{2,2}$ the essential part of $\vr_\ep(s-\sH)$ has $L^2$ norm at most $C\ep\mathcal E_\ep^{1/2}$ by Taylor's formula. Its residual part has $L^1$ norm at most $C\ep^2\mathcal E_\ep$ by \eqref{CV:U3}. Consequently,
\begin{align}
	|I_{2,1}| &\leq C \ep \| \vc{W}_\ep \|_{L^2} \| \vu_\ep - \uH \|_{L^2} + \ep \| \vc{W}_\ep \|_{L^\infty} \Big( \int_{\rm res} \vr_\ep \dx \Big)^{1/2} \Big( \int_{\Ome} \vr_\ep |\vu_\ep - \uH|^2 \dx \Big)^{1/2} \nonumber\\
	&\leq \delta \| \Grad (\vu_\ep - \uH) \|^2_{L^2} + a \, \mathcal{E}_\ep + C_\delta (\ep \lambda_\ep)^2 a, \label{CV:I21}\\
	|I_{2,2}| &\leq C \ep \| \Grad \Theta_\ep \|_{L^\infty} \Big( \| \vc{V}_\ep \|_{L^2} \mathcal{E}_\ep^{1/2} + \ep \| \vc{V}_\ep \|_{L^\infty} \mathcal{E}_\ep \Big)
	\leq C \mathcal{E}_\ep + C (\ep \lambda_\ep)^2, \label{CV:I22}\\
	|I_{2,3}| &\leq C \ep \Big( \| [R^{\rm sol}]_{\rm ess} \|_{L^2} + \| R_\ep \|_{L^2} \Big) \| \vc{V}_\ep \|_{L^2} + C \ep \| \vc{V}_\ep \|_{L^\infty} \ep \mathcal{E}_\ep
	\leq C \ep \lambda_\ep, \label{CV:I23}\\
	|I_{2,4}| &\leq \ep \| \Grad \Pi_\ep \|_{L^2} \| \vc{V}_\ep \|_{L^2} \leq C \ep \lambda_\ep \| \Grad \Pi \|_{L^2(\Omega)} . \label{CV:I24}
\end{align}
{
	In \eqref{CV:I23} we also used \eqref{CV:U0}. For \eqref{CV:I24}, set $B_\ep=\{|x_h|<\lambda_\ep/2\}\times(0,1)$. Since $|B_\ep|/|A_\ep|$ is fixed, Poincar\'e's inequality on $B_\ep$ holds also with the mean over $A_\ep$. For $q=2,5$,
	\[
	\|\Grad\Pi_\ep\|_{L^q(\Ome)}
	\le \|\Grad\Pi\|_{L^q(B_\ep)}
	+\frac{C}{\lambda_\ep}\|\Pi-\langle\Pi\rangle_{A_\ep}\|_{L^q(B_\ep)}
	\le C\|\Grad\Pi\|_{L^q(\Omega)} .
	\]
	
	\paragraph{$I_3$: limit pressure.} To use the continuity equation, write
	\[
	\Ov\vr I_3=\int_{\Ome}\vr_\ep\vu_\ep\cdot\Grad\Pi_\ep\dx
	-\int_{\Ome}(\vr_\ep-\Ov\vr)\vu_\ep\cdot\Grad\Pi_\ep\dx .
	\]
	For fixed $\ep$, \eqref{MT:reg} and the preceding estimate give
	\[
	\Pi_\ep\in W^{1,1}(0,T;L^{5/2}(\Ome))\cap L^1(0,T;W^{1,5}(\Ome)).
	\]
	By \eqref{def:reg}, $\vr_\ep$ and $\vr_\ep\vu_\ep$ are bounded in time in $L^{5/3}(\Ome)$ and $L^{5/4}(\Ome)$, respectively. Approximation by smooth periodic functions in these spaces permits testing \eqref{RE:wc} by $\Pi_\ep$. Since $\pt\vr_{s,\ep}=0$,
	\[
	\int_0^\tau\!\!\int_{\Ome}\vr_\ep\vu_\ep\cdot\Grad\Pi_\ep\dxdt
	=\ep\Big[\int_{\Ome}R^{\rm sol}\Pi_\ep\dx\Big]_0^\tau
	-\ep\int_0^\tau\!\!\int_{\Ome}R^{\rm sol}\pt\Pi_\ep\dxdt .
	\]
	For $j=0,1$, by \eqref{CV:U1}, \eqref{CV:U5}, Poincar\'e's inequality on $B_\ep$ and Lemma~\ref{LC:LS},
	\[
	\ep\Big|\int_{\Ome} R^{\rm sol}\pt^j\Pi_\ep\dx\Big|
	\le C\ep\|\pt^j\Pi_\ep\|_{L^2}
	+C\ep^{5/3}\|\pt^j\Pi_\ep\|_{L^6}
	\le C\ep\lambda_\ep\|\Grad\pt^j\Pi\|_{L^2(\Omega)} .
	\]
	For the second integral, split
	$\vr_\ep-\Ov\vr=(\vr_{s,\ep}-\Ov\vr)+\ep[R^{\rm sol}]_{\rm ess}+[\vr_\ep-\vr_{s,\ep}]_{\rm res}$.
	H\"older's inequality with $(\infty,2,2)$, $(2,10/3,5)$ and $(5/3,5,5)$, respectively, gives
	\[
	\Big|\int_{\Ome}(\vr_\ep-\Ov\vr)\vu_\ep\cdot\Grad\Pi_\ep\dx\Big|
	\le C\ep\|\vu_\ep\|_{W^{1,2}(\Ome)}\|\Grad\Pi\|_{L^2\cap L^5(\Omega)} .
	\]
	Integrating in time and using \eqref{MT:reg}, \eqref{CV:U1},
	\begin{equation}\label{CV:I3est}
		\Big|\int_0^\tau I_3\dt\Big|
		\le C\ep\lambda_\ep\Big(\sup_t\|\Grad\Pi\|_{L^2(\Omega)}
		+\|\Grad\pt\Pi\|_{L^1(0,T;L^2(\Omega))}\Big)+C\ep
		\le C\ep\lambda_\ep .
	\end{equation}
}
\paragraph{$I_4$: non-local term.} Let
\begin{equation} \label{CV:varpi}
	\varpi_\ep(t) := \lambda_\ep^{- \frac{d-1}{2}} \Big| \int_{\Ome} \zeta_\ep \pt \Theta \dx \Big| .
\end{equation}
As $\int_{\Ome} \psi_\ep \dx = c \lambda_\ep^{d-1}$ and $\| \psi_\ep \|_{L^2} \leq C \lambda_\ep^{(d-1)/2}$,
\[
|m_\ep| \big( \| \psi_\ep \|_{L^2} + \| \psi_\ep \|_{L^\infty} \big) \leq C \varpi_\ep .
\]
By \eqref{CV:U2}, \eqref{CV:U4},
\begin{equation} \label{CV:I4}
	|I_4| \leq C \varpi_\ep \big( \mathcal{E}_\ep^{1/2} + \ep \mathcal{E}_\ep \big) \leq C \mathcal{E}_\ep + C \varpi_\ep^2 .
\end{equation}

\begin{Lemma} \label{CV:Lmean}
	$\displaystyle \int_0^T \varpi_\ep^2 \dt \to 0$ as $\ep \to 0$.
\end{Lemma}

\begin{proof}
	By \eqref{MT:reg}, $\pt \Theta = \pt (\Theta - \Theta_\infty) \in L^2(0,T; L^2(\Omega))$. For a.a. $t$, fix $\delta>0$ and take $f_1=\pt\Theta(t)\mathds{1}_{\{|x_h|\le N\}}$, with $N$ large enough that $f_2=\pt\Theta(t)-f_1$ satisfies $\|f_2\|_{L^2(\Omega)}\le\delta$. Since $f_1\in L^1(\Omega)$ and $\|\zeta_\ep\|_{L^2}\le C\lambda_\ep^{(d-1)/2}$,
	\[
	\varpi_\ep(t) \leq \lambda_\ep^{- \frac{d-1}{2}} \| f_1 \|_{L^1(\Omega)} + C \delta, \qquad
	\varpi_\ep(t) \leq C \| \pt \Theta(t) \|_{L^2(\Omega)} .
	\]
	First let $\ep\to0$, then $\delta\to0$ in the first estimate. The second one permits dominated convergence for $\varpi_\ep^2$.
\end{proof}

\paragraph{$I_5$: remainders.}

\emph{$I_{5,1}$.} Since $\Div \vU_\ep=0$, only the shear coefficient enters the difference at $\Grad\vU_\ep$. As $|\mu(\tH) - \Ov{\mu}| \leq C \ep |\Theta_\ep|$ and $\Grad \uH - \Grad \vU_\ep = \ep \Grad \vc{V}_\ep$,
\[
\big| \Ov{\mathbb{S}}(\Grad \vU_\ep) - \mathbb{S}(\tH, \Grad \uH) \big| \leq C \ep \big( |\Grad \vU_\ep| + |\Grad \vc{V}_\ep| \big) .
\]
{
	We pair the preceding difference with $\Grad(\vu_\ep-\uH)$ in $L^2$. For the other integral, \eqref{CV:resTheta} and \eqref{CV:U2} give
	\[
	\int_{\Ome}\left|\frac{\vt_\ep}{\tH}-1\right||\Grad\uH|^2\dx
	\le C\ep\mathcal E_\ep^{1/2}\|\Grad\uH\|_{L^4}^2 .
	\]
	Using the $L^4$ estimate in the proof of Lemma~\ref{CV:Lcoer}, we conclude
}
\begin{equation} \label{CV:I51}
	|I_{5,1}| \leq \delta \| \Grad (\vu_\ep - \uH) \|^2_{L^2} + C_\delta (\ep \lambda_\ep)^2 a + a \big( \mathcal{E}_\ep + \ep^2 \big) .
\end{equation}

\emph{$I_{5,2}$.} As
\[
\frac{\Div \big( \kappa(\tH) \Grad \Theta_\ep \big)}{\tH} - \frac{\Ov{\kappa}}{\Ov{\vt}} \Delta \Theta_\ep
= \Big( \frac{\kappa(\tH)}{\tH} - \frac{\Ov{\kappa}}{\Ov{\vt}} \Big) \Delta \Theta_\ep + \ep \frac{\kappa'(\tH)}{\tH} |\Grad \Theta_\ep|^2,
\]
its $L^2\cap L^\infty$ norm is bounded by $C\ep\,a^{1/2}$. Here $\||\Grad\Theta_\ep|^2\|_{L^2}\le\|\Grad\Theta_\ep\|_{L^\infty}\|\Grad\Theta_\ep\|_{L^2}$. By \eqref{CV:U2} and \eqref{CV:U4},
\begin{equation} \label{CV:I52}
	|I_{5,2}| \leq C \ep \, a^{1/2} \big( \mathcal{E}_\ep^{1/2} + \ep \mathcal{E}_\ep \big) \leq a \big( \mathcal{E}_\ep + \ep^2 \big) .
\end{equation}

\emph{$I_{5,3}$, first line.} On ess, the Taylor expansion of $s$ at $(\rH, \tH)$, \eqref{FL:Maxwell} and $|\rH - \Ov{\vr}| + |\tH - \Ov{\vt}| \leq C \ep$ give
\[
\Big| \frac{\vr_\ep (s - \sH)}{\ep} + \frac{\Ov{p}_\vt}{\Ov{\vr}} (R^{\rm sol} - R_\ep) - \frac{\Ov{\vr} \Ov{c}_v}{\Ov{\vt}} (\Theta^{\rm sol} - \Theta_\ep) \Big|
\leq C \ep \big( |R^{\rm sol} - R_\ep| + |\Theta^{\rm sol} - \Theta_\ep| + E_\ep \big) .
\]
On res, the same quantity is bounded by $\ep^{-1} \vr_\ep (|s| + |\sH|) + C \big( |R^{\rm sol}| + |R_\ep| + |\Theta^{\rm sol}| + |\Theta_\ep| \big)$. {
	Its integral on this set is at most $C\ep\mathcal E_\ep$ by \eqref{CV:U3} and \eqref{CV:U4}. On the essential set we pair the linear errors with $\pt\Theta_\ep+\vU_\ep\cdot\Grad\Theta_\ep$ in $L^2$ and the quadratic error with the same factor in $L^\infty$. This bounds the first line of $I_{5,3}$ by $a(t)(\mathcal E_\ep+\ep^2)$.
}

\emph{$I_{5,3}$, second line.} On ess, $|\vr_\ep (s - \sH)| \leq C \ep \big( |R^{\rm sol} - R_\ep| + |\Theta^{\rm sol} - \Theta_\ep| \big)$, so this part is bounded by $C \mathcal{E}_\ep$. On res, $\vr s = \vr s_m + \frac{4a}{3} \vt^3$, and by \eqref{UB:sm}, \eqref{CV:U3},
\[
\frac{C}{\ep} \int_{\rm res} \vr_\ep (1 + |s_m|) |\vu_\ep - \uH| \dx
\leq C \int_{\Ome} \vr_\ep |\vu_\ep - \uH|^2 \dx + \frac{C}{\ep^2} \int_{\rm res} \vr_\ep \big( 1 + s_m^2 \big) \dx \leq C \mathcal{E}_\ep .
\]
For the radiative part, let $M = 2 \Ov{\vt}$, $M_1 = 2^{2/\beta} M$. On $\{ \vt_\ep > M_1 \}$, $\vt^3_\ep \leq C w_M$, as $\beta > 6$. For the high temperatures we use H\"older's inequality with exponents $3,2,6$ for the characteristic function, $w_M$ and the velocity difference. In particular $|\mathcal M_{\rm res}|^{2/3}\le C\ep^{4/3}$ by \eqref{CV:U0} and \eqref{CV:U3}. Thus
\[
\frac{C}{\ep} \int_{\rm res} \vt_\ep^3 |\vu_\ep - \uH| \mathds{1}_{\{ \vt_\ep \leq M_1 \}} \dx
\leq \frac{C}{\ep} |{\rm res}|^{1/2} \| \vu_\ep - \uH \|_{L^2}
\leq \delta \| \Grad (\vu_\ep - \uH) \|^2_{L^2} + C_\delta \mathcal{E}_\ep,
\]
\[
\begin{aligned}
	\frac{C}{\ep} \int_{\Ome} \vt_\ep^3 |\vu_\ep - \uH| \mathds{1}_{\{ \vt_\ep > M_1 \}} \dx
	&\leq \frac{C}{\ep} |{\rm res}|^{1/3} \| w_M \|_{L^2} \| \vu_\ep - \uH \|_{L^6}\\
	&\leq \delta \| \Grad (\vu_\ep - \uH) \|^2_{L^2} + C_\delta \ep^{4/3} \frac{1}{\ep^2} \| \Grad \vt_\ep^{\beta/2} \|^2_{L^2} .
\end{aligned}
\]
Hence
\begin{equation} \label{CV:I53}
	|I_{5,3}| \leq 2 \delta \| \Grad (\vu_\ep - \uH) \|^2_{L^2} + C_\delta \, a \big( \mathcal{E}_\ep + \ep^2 \big) + C_\delta \ep^{4/3} \frac{1}{\ep^2} \| \Grad \vt_\ep^{\beta/2} \|^2_{L^2} .
\end{equation}

\emph{$I_{5,4}$.} First term,
\[
\Big| \int_{\Ome} \vr_\ep (\vu_\ep - \uH) \otimes (\vu_\ep - \uH) : \Grad \uH \dx \Big| \leq 2 \| \Grad \uH \|_{L^\infty} \mathcal{E}_\ep .
\]
Second term, $\Ov{\vr} \alpha \Theta_\ep + \frac{\vr_\ep R_\ep}{\rH} = \big( \Ov{\vr} \alpha \Theta_\ep + R_\ep \big) + \frac{(\vr_\ep - \rH) R_\ep}{\rH}$, with $\| \Ov{\vr} \alpha \Theta_\ep + R_\ep \|_{L^2 \cap L^\infty} \leq C \ep$ by \eqref{CV:R1}. With $\vr_\ep - \rH = \ep (R^{\rm sol} - R_\ep)$ on ess,
\[
\Big| \int_{\Ome} \Big( \Ov{\vr} \alpha \Theta_\ep + \frac{\vr_\ep R_\ep}{\rH} \Big) \Grad G \cdot (\vu_\ep - \uH) \dx \Big|
\leq C \ep \| \vu_\ep - \uH \|_{L^2} + C \ep \mathcal{E}_\ep + C \int_{\rm res} (\vr_\ep + 1) |\vu_\ep - \uH| \dx .
\]
By \eqref{CV:U3}, \eqref{CV:U6},
\[
\begin{aligned}
	\int_{\rm res} (\vr_\ep + 1) |\vu_\ep - \uH| \dx
	&\leq \Big( \int_{\rm res} \vr_\ep \dx \Big)^{1/2} \Big( \int_{\Ome} \vr_\ep |\vu_\ep - \uH|^2 \dx \Big)^{1/2} + |{\rm res}|^{5/6} \| \vu_\ep - \uH \|_{L^6} \\
	&\leq C \ep \mathcal{E}_\ep + C \ep^{5/3} \| \Grad (\vu_\ep - \uH) \|_{L^2} .
\end{aligned}
\]
Third term,
\[
\ep \Big| \int_{\Ome} \frac{(R^{\rm sol} - R_\ep) R_\ep}{\rH} \Grad G \cdot \vU_\ep \dx \Big|
\leq C \ep \| \vU_\ep \|_{L^2} \mathcal{E}_\ep^{1/2} + C \| \vU_\ep \|_{L^\infty} \ep^2 \mathcal{E}_\ep .
\]
Fourth term, with $\vc{F}_\ep := \pt \vU_\ep + \vU_\ep \cdot \Grad \vU_\ep$, $\| \vc{F}_\ep \|_{L^2 \cap L^\infty} \leq a^{1/2}$, and $\vr_\ep - \Ov{\vr} = (\vr_{s,\ep} - \Ov{\vr}) + \ep (R^{\rm sol} - R_\ep) + \ep R_\ep$ on ess,
\[
\Big| \int_{\Ome} (\vr_\ep - \Ov{\vr}) \vc{F}_\ep \cdot (\vu_\ep - \uH) \dx \Big|
\leq C \ep \| \vc{F}_\ep \|_{L^2} \| \vu_\ep - \uH \|_{L^2} + C \ep \| \vc{F}_\ep \|_{L^\infty} \mathcal{E}_\ep
+ \| \vc{F}_\ep \|_{L^\infty} \int_{\rm res} (\vr_\ep + 1) |\vu_\ep - \uH| \dx .
\]
We use the same residual estimate in the second and fourth terms. Young's inequality costs $\delta\|\Grad(\vu_\ep-\uH)\|_{L^2}^2$ in each. The remaining factor $\ep^{10/3}$ is at most $\ep^2$, hence
\begin{equation} \label{CV:I54}
	|I_{5,4}| \leq 2 \delta \| \Grad (\vu_\ep - \uH) \|^2_{L^2} + C_\delta \, a \big( \mathcal{E}_\ep + \ep^2 \big) .
\end{equation}

\emph{$I_{5,5}$.} On ess, the Taylor expansion of $p$ at $(\rH, \tH)$ and $|\partial_\vr \pH - \Ov{p}_\vr| + |\partial_\vt \pH - \Ov{p}_\vt| \leq C \ep$ give
\[
\Big| \frac{p(\vr_\ep, \vt_\ep) - \pH}{\ep} - \Ov{p}_\vr (R^{\rm sol} - R_\ep) - \Ov{p}_\vt (\Theta^{\rm sol} - \Theta_\ep) \Big|
\leq C \ep \big( |R^{\rm sol} - R_\ep| + |\Theta^{\rm sol} - \Theta_\ep| + E_\ep \big) .
\]
On the residual set, $p\le \vr e$ and \eqref{CV:U3}, \eqref{CV:U4} bound the integral of the absolute value of the bracket by $C\ep\mathcal E_\ep$. Here we use \eqref{CV:divV} directly. It gives $\|\Div\vc V_\ep\|_{L^2\cap L^\infty}\le a^{1/2}$ without a factor $\lambda_\ep$. Thus
\begin{equation} \label{CV:I55}
	|I_{5,5}| \leq C \ep \, a^{1/2} \big( \mathcal{E}_\ep^{1/2} + \mathcal{E}_\ep \big) \leq a \big( \mathcal{E}_\ep + \ep^2 \big) .
\end{equation}

\paragraph{Conclusion.} We insert the preceding bounds in \eqref{CV:red}, using \eqref{CV:I3est} only after integration in time. The coefficients of $\delta$ in \eqref{CV:coerS}, \eqref{CV:I1}, \eqref{CV:I21}, \eqref{CV:I51}, \eqref{CV:I53} and \eqref{CV:I54} are $1,1,1,1,2,2$, respectively. We choose
\begin{equation} \label{CV:delta}
	8 \delta = \frac{c_3}{2} .
\end{equation}
By \eqref{CV:U1}, $\int_0^T \| \Grad \vt_\ep^{\beta/2} \|^2_{L^2} \dt \leq C \ep^2$. In particular, after time integration, the last terms of \eqref{CV:coerq} and \eqref{CV:I53} contribute at most $C\ep^2$ and $C_\delta\ep^{4/3}$, respectively. This is bounded by $C_\delta\ep\lambda_\ep$ for $\lambda_\ep\ge 1$. With Lemma \ref{CV:Lres}, $\ep \leq \ep \lambda_\ep$ and $\ep \lambda_\ep \leq 1$, for a.a. $\tau \in (0,T)$,
\begin{equation} \label{CV:Gr}
	\begin{aligned}
		\mathcal{E}_\ep(\tau) &+ \frac{c_3}{2} \int_0^\tau \| \Grad (\vu_\ep - \uH) \|^2_{L^2} \dt
		+ \frac{1}{2 \ep^2} \int_0^\tau \int_{\Ome} \tH \kappa(\vt_\ep) \big| \Grad (\log \vt_\ep - \log \tH) \big|^2 \dxdt \\
		&\leq \mathcal{E}_\ep(0) + \int_0^\tau a(t) \, \mathcal{E}_\ep(t) \dt + C \Lambda_\ep,
	\end{aligned}
\end{equation}
\begin{equation} \label{CV:Lambda}
	\Lambda_\ep := \ep \lambda_\ep + \varsigma(\lambda_\ep)^2 + \int_0^T \varpi_\ep^2 \dt .
\end{equation}

\begin{Proposition} \label{CV:P}
	We have
	\begin{equation} \label{CV:final}
		\sup_{t \in (0,T)} \mathcal{E}_\ep(t)
		+ \int_0^T \| \Grad (\vu_\ep - \uH) \|^2_{L^2} \dt
		+ \int_0^T \Big\| \frac{\Grad (\log \vt_\ep - \log \tH)}{\ep} \Big\|^2_{L^2} \dt
		\leq C \big( \mathcal{E}_\ep(0) + \Lambda_\ep \big),
	\end{equation}
	and $\Lambda_\ep \to 0$.
\end{Proposition}

\begin{proof}
	As $\Lambda_\ep$ is independent of $\tau$, Gronwall's lemma applied to \eqref{CV:Gr} bounds $\sup_t\mathcal E_\ep$ by $C(\mathcal E_\ep(0)+\Lambda_\ep)$. We return to \eqref{CV:Gr} and let $\tau$ increase to $T$ through admissible times. As $\tH\kappa(\vt_\ep)\ge 3\Ov\vt\,\underline\kappa/4$, this proves \eqref{CV:final}. Finally $\Lambda_\ep\to0$ by \eqref{CV:lam}, \eqref{CV:tail} and Lemma~\ref{CV:Lmean}.
\end{proof}

\subsection{Strong convergence}
\label{LC}

Let
\begin{equation} \label{LC:delta}
	\delta_\ep := \mathcal{E}_\ep(0) + \Lambda_\ep .
\end{equation}
By \eqref{CV:final}, $\sup_t \mathcal{E}_\ep \leq C \delta_\ep$.

\paragraph{Convergence on the whole slab.}
We first compare the weak solution with the test functions on the entire cell. The restriction to $\mathcal C_\rho$ is needed only when we remove the cut-off.

\begin{Lemma} \label{LC:Lglob}
	Under the hypotheses of Proposition~\ref{CV:P},
	\begin{align}
		&	\sup_{t \in (0,T)} \int_{\Ome} \vr_\ep |\vu_\ep - \uH|^2 \dx + \int_0^T \| \vu_\ep - \uH \|^2_{W^{1,2}} \dt \leq C \delta_\ep, \label{LC:g1}\\
		&	\sup_{t \in (0,T)} \Big( \big\| [R^{\rm sol} - R_\ep]_{\rm ess} \big\|^2_{L^2} + \big\| [\Theta^{\rm sol} - \Theta_\ep]_{\rm ess} \big\|^2_{L^2} \Big) \leq C \delta_\ep, \label{LC:g2}\\
		&	\sup_{t \in (0,T)} \Big( \big\| [R^{\rm sol} - R_\ep]_{\rm res} \big\|_{L^1}  \Big) \leq C \ep \delta_\ep, \label{LC:g3}\\
		&	\sup_{t \in (0,T)} \big\| [R^{\rm sol} - R_\ep]_{\rm res} \big\|_{L^{5/3}} \leq C \ep^{1/5} \delta_\ep^{3/5}, \label{LC:g4}\\
		&	\sup_{t \in (0,T)} \big\| \Theta^{\rm sol} - \Theta_\ep \big\|^2_{L^2} \leq C \delta_\ep . \label{LC:g5}
	\end{align}
\end{Lemma}

{
	\begin{proof}
		The kinetic part of $E_\ep$, \eqref{CV:final} and \eqref{CV:U6} give \eqref{LC:g1}. The essential and residual bounds \eqref{LC:g2} and \eqref{LC:g3} follow from \eqref{CV:U2} and \eqref{CV:U4}, respectively. For \eqref{LC:g4}, we use \eqref{UB:Pinf2} and \eqref{CV:U3} to write
		\[
		\big\|[R^{\rm sol}-R_\ep]_{\rm res}\big\|_{L^{5/3}}
		\le \frac{C}{\ep}\left(\int_{\rm res}(1+\vr_\ep e)\dx\right)^{3/5}
		\le C\ep^{1/5}\delta_\ep^{3/5}.
		\]
		Finally, \eqref{CV:U2}, \eqref{CV:resTheta} and $\sup_t \mathcal E_\ep \leq C\delta_\ep$ give \eqref{LC:g5}.
	\end{proof}
}

\paragraph{Local convergence.} Let $\rho > 0$ and $\mathcal{C}_\rho = \{ |x_h| < \rho \} \times (0,1)$. For $\ep$ small, $\lambda_\ep > 4 \rho$, so $\mathcal{C}_\rho$ lies in the fundamental cell $\Ome$ and $\zeta_\ep = 1$, $\vc{w}_\ep = 0$ on $\mathcal{C}_\rho$. By \eqref{CV:TU}, \eqref{HL:per}, \eqref{CV:R1} and \eqref{UB:hydro1}, on $\mathcal C_\rho$ we have
\begin{equation} \label{LC:loc}
	\begin{gathered}
		\vU_\ep = \vU, \qquad \uH - \vU = \ep \vc{V}_\ep, \qquad
		|\Theta_\ep - \Theta| = |\Theta_H - \Theta_\infty| \leq C e^{- \gamma L_\ep}, \\
		|R_\ep - R| \leq C \big( \ep + e^{- \gamma L_\ep} \big), \qquad
		\Big| \frac{\vr_{s,\ep} - \Ov{\vr}}{\ep} - r_h \Big| \leq C \ep,
	\end{gathered}
\end{equation}
with $R = - \Ov{\vr} \alpha \Theta$ and $r_h = \Ov{\vr} G / \Ov{p}_\vr$. Moreover, by Lemma \ref{CV:Lprop},
\begin{equation} \label{LC:V}
	\| \ep \vc{V}_\ep \|_{L^\infty(0,T; L^2 \cap L^\infty)} + \| \ep \vc{V}_\ep \|_{L^2(0,T; W^{1,2})} \leq C \ep \lambda_\ep .
\end{equation}

\begin{Proposition} \label{LC:P}
	If $\delta_\ep\to0$, then \eqref{MT:c1} to \eqref{MT:c4} hold for every $\rho>0$.
	The essential part of the density fluctuation converges in $L^\infty(0,T;L^2(\mathcal C_\rho))$.
\end{Proposition}

\begin{proof}
	\begin{itemize}
		\item[-]   On $\mathcal{C}_\rho$, we split $\vu_\ep - \vU = (\vu_\ep - \uH) + \ep \vc{V}_\ep$. The bounds \eqref{LC:g1} and \eqref{LC:V} imply \eqref{MT:c4}.
		\item[-] For the weighted velocity, on the same cylinder we write
		\[
		\sqrt{\vr_\ep} \, \vu_\ep - \sqrt{\Ov{\vr}} \, \vU = \sqrt{\vr_\ep} \, (\vu_\ep - \uH) + \sqrt{\vr_\ep} \, \ep \vc{V}_\ep + \big( \sqrt{\vr_\ep} - \sqrt{\Ov{\vr}} \big) \vU .
		\]
		{
			The first term tends to zero by \eqref{LC:g1}. For the second, by \eqref{LC:V} and \eqref{CV:U3},
			\[
			\int_{\Ome}\vr_\ep|\ep\vc V_\ep|^2\dx
			\le 2\Ov\vr\|\ep\vc V_\ep\|_{L^2}^2+
			\|\ep\vc V_\ep\|_{L^\infty}^2\int_{\rm res}\vr_\ep\dx
			\le C(\ep\lambda_\ep)^2 .
			\]
			For the last term, $|\sqrt{\vr_\ep}-\sqrt{\Ov\vr}|\le C\ep(1+|R^{\rm sol}|)$ on the essential set. By \eqref{CV:U1}, \eqref{CV:U3} and \eqref{MT:reg},
			\[
			\int_{\mathcal C_\rho}|\sqrt{\vr_\ep}-\sqrt{\Ov\vr}|^2|\vU|^2\dx
			\le C\|\vU\|_{L^\infty(\Omega)}^2\left[
			\ep^2\big(|\mathcal C_\rho|+\|[R^{\rm sol}]_{\rm ess}\|_{L^2}^2\big)
			+\int_{\rm res}(1+\vr_\ep)\dx\right]\le C_\rho\ep^2 .
			\]
			All three estimates are uniform in time. This proves \eqref{MT:c3}.
		}
		\item[-] For the density we separate the hydrostatic contribution,
		\[
		\frac{\vr_\ep - \Ov{\vr}}{\ep} - (r_h + R)
		= \Big( \frac{\vr_{s,\ep} - \Ov{\vr}}{\ep} - r_h \Big) + (R^{\rm sol} - R_\ep) + (R_\ep - R) .
		\]
		The first and third terms tend to zero uniformly on $\mathcal C_\rho$ by \eqref{LC:loc}. For the middle term, \eqref{LC:g2} controls its essential part in $L^2$ and \eqref{LC:g4} its residual part in $L^{5/3}$. This proves \eqref{MT:c1}. For the essential part, the omitted part of the bounded limit profile on $\mathcal M_{\rm res}$ has $L^2$ norm at most $C|\mathcal M_{\rm res}|^{1/2}$, which tends to zero uniformly in time.
		\item[-] Similarly, $\Theta^{\rm sol}-\Theta=(\Theta^{\rm sol}-\Theta_\ep)+(\Theta_\ep-\Theta)$. The bounds \eqref{LC:g5} and \eqref{LC:loc} imply \eqref{MT:c2}.
	\end{itemize}
\end{proof}

\subsection{Proof of Theorem \ref{MT}}
\label{CV:proof}
Take $\lambda_\ep=\min\{L_\ep/2,\ep^{-1/2}\}$. Then \eqref{CV:lam} holds for small $\ep$ and $\Lambda_\ep\to0$ by Proposition~\ref{CV:P}. By Proposition~\ref{LC:P} it remains to prove $\mathcal E_\ep(0)\to0$.

\emph{Step 1. Well-prepared data.} The time traces in the proof of Lemma~\ref{CV:Lprop} apply also to $\pt\Theta$. In particular the corrector is defined at $t=0$ and $\|\ep\vc V_\ep(0)\|_{L^2}\le C\ep\lambda_\ep$. By \eqref{CV:TU}, after subtracting $\Theta_H-\Theta_\infty$, the cut-off errors are supported where $|x_h|\ge\lambda_\ep/4$. Hence $\|\vc w_\ep(0)\|_{L^2}\le C\|\vU_0\|_{L^2(A_\ep)}$.
By \eqref{HL:per}, Lemma \ref{MT:LB} and $\vU_0, \ \Theta_0 - \Theta_\infty \in L^2(\Omega)$,
\[
\| \Theta_\ep(0) - \Theta_0 \|_{L^2(\Ome)} + \| \vU_\ep(0) - \vU_0 \|_{L^2(\Ome)}
\leq C L_\ep^{\frac{d-1}{2}} e^{- \gamma L_\ep} + C \big\| \big( \vU_0, \Theta_0 - \Theta_\infty \big) \big\|_{L^2(\{ |x_h| > \lambda_\ep/4 \})} \to 0 .
\]
Since $R_0=-\Ov\vr\alpha\Theta_0$, the triangle inequality and \eqref{MT:conv} give
\begin{equation} \label{MT:wp}
	\begin{aligned}
		\widetilde{\mathcal{E}}_\ep(0) := & \ \big\| R_{0,\ep} + \Ov{\vr} \alpha \Theta_\ep(0) \big\|_{L^2(\Ome)}
		+ \big\| \Theta_{0,\ep} - \Theta_\ep(0) \big\|_{L^2(\Ome)}
		+ \big\| \vu_{0,\ep} - \vU_\ep(0) \big\|_{L^2(\Ome)} \\
		& \to 0 \quad \mbox{as} \ \ep \to 0 .
	\end{aligned}
\end{equation}

\emph{Step 2. Initial relative energy.} {
	It remains to replace $-\Ov\vr\alpha\Theta_\ep(0)$ and $\vU_\ep(0)$ in \eqref{MT:wp} by $R_\ep(0)$ and $\uH(0)$. By \eqref{CV:R1} the first replacement costs at most $C\ep\|\Theta_\ep(0)\|_{L^2}\le C\ep$ in $L^2$. The second costs at most $C\ep\lambda_\ep$ by Step~1. As \eqref{UB:data} and \eqref{UB:hydro1} exclude the residual set at $t=0$ for small $\ep$, we may apply \eqref{UB:coer1} throughout the cell. Together with \eqref{MT:wp} this gives
}
\[
\mathcal{E}_\ep(0) \leq C \big( \widetilde{\mathcal{E}}_\ep(0) \big)^2 + C \ep^2 + C (\ep \lambda_\ep)^2 \to 0 .
\]
Thus $\delta_\ep \to 0$, and Proposition \ref{LC:P} gives \eqref{MT:c1} to \eqref{MT:c4}. \qed
\section{Appendix}
\subsection{Formal asymptotic analysis}
\label{FL:sec}

\paragraph{Ansatz.} We expand in $\ep$ on $\Ome$. As $\Ome$ depends on $\ep$ through $L_\ep$, the profiles below depend on $L_\ep$ as well. We do not write this dependence. Thus $\ep \to 0$ and $L_\ep \to \infty$ are taken together. For well-prepared data we look for
\begin{equation} \label{FL:ansatz}
	\vr_\ep = \Ov{\vr} + \ep r + \ep^2 \vr^{(2)} + \dots, \qquad
	\vu_\ep = \vU + \ep \vU^{(1)} + \dots, \qquad
	\vt_\ep = \Ov{\vt} + \ep \Theta + \ep^2 \Theta^{(2)} + \dots,
\end{equation}
\[
\vU|_{\partial \Ome} = \vU^{(1)}|_{\partial \Ome} = 0, \qquad \Theta|_{\partial \Ome} = \Theta_B, \qquad \Theta^{(k)}|_{\partial \Ome} = 0, \quad k \geq 2 .
\]
The leading order $(\Ov{\vr}, \Ov{\vt})$ is constant.

\paragraph{Continuity equation.} Inserting \eqref{FL:ansatz} in \eqref{NSF1} gives
\begin{equation} \label{FL:div}
	\Div \vU = 0, \qquad
	\pt r + \Div \big( r \vU + \Ov{\vr} \vU^{(1)} \big) = 0 .
\end{equation}

\paragraph{Momentum equation.} For the pressure term, we have
\[
p(\vr_\ep, \vt_\ep) = \Ov{p} + \ep \big( \Ov{p}_\vr r + \Ov{p}_\vt \Theta \big) + \ep^2 \widetilde{\Pi} + o(\ep^2), \qquad
\frac{1}{\ep} \vr_\ep \Grad G = \frac{1}{\ep} \Ov{\vr} \Grad G + r \Grad G + O(\ep),
\]
\[
\widetilde{\Pi} = \Ov{p}_\vr \vr^{(2)} + \Ov{p}_\vt \Theta^{(2)} + \frac{1}{2} \Ov{p}_{\vr \vr} r^2 + \Ov{p}_{\vr \vt} r \Theta + \frac{1}{2} \Ov{p}_{\vt \vt} \Theta^2 .
\]

At order $\ep^{-1}$, $\Grad \big( \Ov{p}_\vr r + \Ov{p}_\vt \Theta \big) = \Ov{\vr} \Grad G$, whence
\begin{equation} \label{boussi}
	\Ov{p}_\vr r + \Ov{p}_\vt \Theta = \Ov{\vr} G + \chi_\ep(t) .
\end{equation}
With $r_h$ from \eqref{UB:hydro1} we split
\begin{equation} \label{FL:split}
	r = r_h + R, \qquad
	\Ov{p}_\vr R + \Ov{p}_\vt \Theta = \chi_\ep(t) .
\end{equation}
At order $\ep^0$, by \eqref{FL:div},
\[
\Ov{\vr} \big( \pt \vU + \Div (\vU \otimes \vU) \big) + \Grad \widetilde{\Pi}= \Ov{\mu} \Delta \vU + r \Grad G,
\]
\[
r \Grad G = \Grad \Big( \frac{\Ov{\vr}}{2 \Ov{p}_\vr} G^2 + \frac{\chi_\ep}{\Ov{p}_\vr} G \Big) - \Ov{\vr} \alpha \Theta \Grad G .
\]
Hence
\begin{equation} \label{FL:mom}
	\Ov{\vr} \big( \pt \vU + \Div (\vU \otimes \vU) \big) + \Grad {\Pi} = \Ov{\mu} \Delta \vU - \Ov{\vr} \alpha \Theta \Grad G,
	\qquad
	\Pi =  \widetilde{\Pi}- \frac{\Ov{\vr}}{2 \Ov{p}_\vr} G^2 - \frac{\chi_\ep}{\Ov{p}_\vr} G .
\end{equation}

\paragraph{Entropy balance.} For the formal expansion we use the entropy equality for smooth solutions. By \eqref{NSF1} and the equality in \eqref{NSF4},
\[
\vr_\ep \big( \pt s(\vr_\ep, \vt_\ep) + \vu_\ep \cdot \Grad s(\vr_\ep, \vt_\ep) \big)
- \Div \Big( \frac{\kappa(\vt_\ep)}{\vt_\ep} \Grad \vt_\ep \Big) = O(\ep^2) .
\]
At order $\ep$,
\begin{equation} \label{FL:ent1}
	\Ov{\vr} \big( \pt + \vU \cdot \Grad \big) \big( \Ov{s}_\vr r + \Ov{s}_\vt \Theta \big) = \frac{\Ov{\kappa}}{\Ov{\vt}} \Delta \Theta .
\end{equation}
By \eqref{FL:Maxwell}, \eqref{FL:alpha}, \eqref{boussi},
\[
\Ov{s}_\vr r + \Ov{s}_\vt \Theta
= - \alpha G - \frac{\alpha}{\Ov{\vr}} \chi_\ep + \frac{\Ov{c}_p}{\Ov{\vt}} \Theta,
\]
and therefore
\begin{equation} \label{FL:temp_eps}
	\Ov{\vr} \; \Ov{c}_p \big( \pt \Theta + \vU \cdot \Grad \Theta \big) - \Ov{\vr} \Ov{\vt} \alpha \vU \cdot \Grad G
	= \Ov{\kappa} \Delta \Theta + \Ov{\vt} \alpha \chi_\ep'(t) .
\end{equation}

\paragraph{The non-local term.} By \eqref{FL:div}, $\frac{\rm d}{{\rm d}t} \int_{\Ome} r \dx = 0$. Integrating \eqref{boussi} over $\Ome$,
\begin{equation} \label{FL:chi1}
	\chi_\ep(t) - \chi_\ep(0) = \frac{\Ov{p}_\vt}{|\Ome|} \Big( \int_{\Ome} \Theta(t, \cdot) \dx - \int_{\Ome} \Theta(0, \cdot) \dx \Big) .
\end{equation}
Integrating \eqref{FL:temp_eps} over $\Ome$ and using \eqref{FL:chi1}, \eqref{FL:alpha},
\begin{equation} \label{FL:nonlocal}
	\Ov{\vt} \alpha \chi_\ep'(t)
	= \frac{\Ov{\vt} \alpha \Ov{p}_\vt \Ov{\kappa}}{\Ov{\vr} \Ov{c}_v} \, \frac{1}{|\Ome|} \int_{\partial \Ome} \Grad \Theta \cdot \vc{n} \, {\rm d}S_x .
\end{equation}
Up to the size of the domain, \eqref{FL:mom}, \eqref{FL:temp_eps} and \eqref{FL:nonlocal} form the limit system of \cite{BeFeOs} on $\Ome$. The non-local term carries the factor $|\Ome|^{-1}$. For fixed $L_\ep = L$ it survives. Here $|\Ome| \to \infty$ together with $\ep \to 0$.

\paragraph{Energy estimate.} Let $\Phi := \Theta - \Theta_H$, $\Phi|_{\partial \Ome} = 0$. As $\Delta \Theta_H = 0$ and $\pt \Theta_H = 0$, \eqref{FL:temp_eps}, \eqref{FL:chi1} give
\begin{equation} \label{FL:Phi}
	\Ov{\vr} \; \Ov{c}_p \big( \pt \Phi + \vU \cdot \Grad \Phi \big) - \Ov{\kappa} \Delta \Phi
	= \frac{\Ov{\vt} \alpha \Ov{p}_\vt}{|\Ome|} \frac{\rm d}{{\rm d}t} \int_{\Ome} \Phi \dx + f,
\end{equation}
\[
f := - \Ov{\vr} \Ov{c}_p \vU \cdot \Grad \Theta_H + \Ov{\vr} \Ov{\vt} \alpha \vU \cdot \Grad G,
\qquad
\| f \|_{L^2(\Ome)} \leq C \| \vU \|_{L^2(\Ome)} .
\]
Multiplying \eqref{FL:Phi} by $\Phi$ and \eqref{FL:mom} by $\vU$,
\begin{align}
	\frac{\rm d}{{\rm d}t} \mathcal{Y}_\Theta + \Ov{\kappa} \| \Grad \Phi \|^2_{L^2(\Ome)} &= \int_{\Ome} f \Phi \dx, \label{FL:enPhi}\\
	\frac{\Ov{\vr}}{2} \frac{\rm d}{{\rm d}t} \| \vU \|^2_{L^2(\Ome)} + \Ov{\mu} \| \Grad \vU \|^2_{L^2(\Ome)} &= - \Ov{\vr} \alpha \int_{\Ome} (\Phi + \Theta_H) \Grad G \cdot \vU \dx, \nonumber
\end{align}
\[
\mathcal{Y}_\Theta := \frac{\Ov{\vr} \Ov{c}_p}{2} \| \Phi \|^2_{L^2(\Ome)} - \frac{\Ov{\vt} \alpha \Ov{p}_\vt}{2 |\Ome|} \Big( \int_{\Ome} \Phi \dx \Big)^2 .
\]
As $\big( \int_{\Ome} \Phi \dx \big)^2 \leq |\Ome| \| \Phi \|^2_{L^2(\Ome)}$, \eqref{FL:alpha} gives
\begin{equation} \label{FL:coerY}
	\frac{\Ov{\vr} \Ov{c}_v}{2} \| \Phi \|^2_{L^2(\Ome)} \leq \mathcal{Y}_\Theta \leq \frac{\Ov{\vr} \Ov{c}_p}{2} \| \Phi \|^2_{L^2(\Ome)} .
\end{equation}
By \eqref{HL:L1} and Gronwall's lemma,
\begin{equation} \label{FL:unifL2}
	\sup_{t \in [0,T]} \Big( \| \vU(t) \|^2_{L^2(\Ome)} + \| \Phi(t) \|^2_{L^2(\Ome)} \Big)
	\leq C(T) \Big( 1 + \| \vU(0) \|^2_{L^2(\Ome)} + \| \Phi(0) \|^2_{L^2(\Ome)} \Big),
\end{equation}
with $C(T)$ independent of $L_\ep$.

\paragraph{Vanishing of $\chi_\ep$.} Let $\| \vU(0) \|_{L^2(\Ome)} + \| \Phi(0) \|_{L^2(\Ome)} + \| R(0) \|_{L^2(\Ome)} \leq C$. By \eqref{FL:chi1}, \eqref{FL:unifL2},
\begin{equation} \label{FL:chirate}
	\sup_{t \in [0,T]} |\chi_\ep(t) - \chi_\ep(0)|
	\leq \frac{\Ov{p}_\vt}{|\Ome|^{1/2}} \sup_{t \in [0,T]} \Big( \| \Phi(t) \|_{L^2(\Ome)} + \| \Phi(0) \|_{L^2(\Ome)} \Big)
	\leq C L_\ep^{- \frac{d-1}{2}} .
\end{equation}
By \eqref{FL:split} at $t = 0$ and \eqref{HL:L1},
\[
|\chi_\ep(0)| = \frac{1}{|\Ome|} \Big| \int_{\Ome} \big( \Ov{p}_\vr R(0) + \Ov{p}_\vt \Phi(0) + \Ov{p}_\vt \Theta_H \big) \dx \Big|
\leq C \big( L_\ep^{- \frac{d-1}{2}} + L_\ep^{-(d-1)} \big) .
\]
Hence $\chi_\ep \to 0$ uniformly on $[0,T]$, so $\chi_\ep'\to0$ in distributions in time. Indeed, against any compactly supported smooth function of time we transfer the derivative to the test function. In the limit \eqref{FL:split} becomes
\begin{equation} \label{FL:bous}
	R = - \Ov{\vr} \alpha \Theta .
\end{equation}

\paragraph{Target system.}
Thus \eqref{FL:mom} and \eqref{FL:temp_eps} give \eqref{OB} with the data \eqref{OB:bc} on the infinite layer. Here
\[
r=r_h+R=\frac{\Ov\vr}{\Ov p_\vr}G-\Ov\vr\alpha\Theta .
\]
In particular $R\to0$ and $r\to r_h$ as $|x_h|\to\infty$.

\subsection{Boundary values of functions of the temperature}
\label{App}

\begin{Lemma}\label{App:Lip}
	Let $F:\R\to\R$ be Lipschitz, $v\in C^1(\Ov{\Ome})$ and $w\in W^{1,2}_0(\Ome)$. Then $F(v+w)-F(v)\in W^{1,2}_0(\Ome)$.
\end{Lemma}
\begin{proof}
	Choose $w_n\in C^\infty_c(\Ome)$ converging to $w$ in $W^{1,2}(\Ome)$. The functions $F(v+w_n)-F(v)$ have compact support, are bounded in $W^{1,2}(\Ome)$ by the chain rule and converge in $L^2(\Ome)$ to $F(v+w)-F(v)$. The assertion follows by weak closedness.
\end{proof}
\begin{proof}[Proof of Lemma~\ref{UB:Lbd}]
	Fix $\ep>0$ and write $\vt=\vt_\ep$. For $0<\delta<\min\tH$ and $N>M$, put $T_{\delta,N}(y)=\min\{N,\max\{\delta,y\}\}$. Each of the functions
	\[
	F(y)=\log y,\qquad F(y)=(y^{\beta/2}-M^{\beta/2})^+,\qquad F(y)=\mathcal K(y)
	\]
	is Lipschitz after composition with $T_{\delta,N}$. As $T_{\delta,N}(\tH)=\tH$, Lemma~\ref{App:Lip} gives
	$F(T_{\delta,N}(\vt))-F(\tH)\in W^{1,2}_0(\Ome)$ for a.a. $t$.
	
	For the first two functions, these are truncations of $\log\vt$ and $w_M$, up to the lifting. Their gradients agree with the corresponding gradients on $\{\delta<\vt<N\}$ before subtraction of the lifting and vanish elsewhere. By \eqref{def:reg} and dominated convergence, the differences converge in $L^2(0,T;W^{1,2}(\Ome))$ as $\delta\downarrow0$, $N\uparrow\infty$. This proves \eqref{RE:log} and \eqref{UB:wM}, including the gradient formula by the chain rule.
	
	For $\delta<\Ov\vt<N$, \eqref{kappa} gives
	\[
	\begin{aligned}
		|\mathcal K(T_{\delta,N}(\vt))|&\le C(1+|\log\vt|+\vt^\beta),\\
		|\Grad\mathcal K(T_{\delta,N}(\vt))|
		&=\mathds{1}_{\{\delta<\vt<N\}}\frac{\kappa(\vt)}{\vt}|\Grad\vt|
		\le C\big(|\Grad\log\vt|+\vt^{\beta/2}|\Grad\vt^{\beta/2}|\big).
	\end{aligned}
	\]
	Both bounds are integrable on $(0,T)\times\Ome$ by \eqref{def:reg}. Dominated convergence now gives convergence in $L^1(0,T;W^{1,1}(\Ome))$. Since $|\Ome|<\infty$, the truncated differences belong to $W^{1,1}_0(\Ome)$ for a.a. $t$. Closedness proves \eqref{HB:K}.
\end{proof}

\subsection{Harmonic lifting on the layer}\label{app:lift}

\begin{proof}[Proof of Lemma~\ref{HL:L}]
	Let $\gamma_0=\pi/2$ and set $\omega(z)=\cos(\gamma_0(z-\tfrac12))$. In $\{x_1>\ell\}\cap\Omega$ compare $\pm\Theta_\infty$ with the harmonic function
	\[
	\omega(z)\left(\frac{\|\Theta_\infty\|_{L^\infty(\Omega)}}{\cos(\gamma_0/2)}
	e^{-\gamma_0(x_1-\ell)}+\delta\sum_{i=1}^{d-1}\cosh(\gamma_0 x_i)\right).
	\]
	It dominates the boundary data and tends to infinity as $|x_h|\to\infty$ for $\delta>0$. Apply the maximum principle on bounded truncations, then let $\delta\downarrow0$. Repeating this for $\pm x_i>\ell$ gives \eqref{HL:dec} with $\gamma=\gamma_0/\sqrt{d-1}$. Local boundary estimates on unit cells give the same decay for the first two derivatives, since the plate data vanish outside a fixed compact set.
	
	For $x_h\in[-L_\ep,L_\ep]^{d-1}$ and $j\ne0$, $|x_h+2L_\ep j|\ge(2|j|_\infty-1)L_\ep$. Thus \eqref{HL:sum} converges in $C^2(\Ov{\Ome})$ and
	\[
	|D^k(\Theta_H-\Theta_\infty)|\le C\sum_{j\ne0}e^{-\gamma(2|j|_\infty-1)L_\ep}
	\le Ce^{-\gamma L_\ep},\qquad 0\le k\le2 .
	\]
	The translated plate data have disjoint supports. The sum solves \eqref{HL:def}, and the maximum principle gives uniqueness and \eqref{HL:max}. Finally, summing over the translated cells gives $\|D^k\Theta_H\|_{L^1(\Ome)}\le\|D^k\Theta_\infty\|_{L^1(\Omega)}$, proving \eqref{HL:L1}.
\end{proof}

\subsection{Strong solutions on the infinite layer}\label{app:strong}

\begin{proof}[Proof of Proposition~\ref{CV:Pstrong}]
	Let $H^m=W^{m,2}(\Omega)$, $\|\cdot\|_p=\|\cdot\|_{L^p(\Omega)}$ and set $Y=(\vU,\Phi)$, $\Phi=\Theta-\Theta_\infty$. Both components have zero trace on the plates. With $\mathbb P$ the orthogonal projection onto $L^2_\sigma(\Omega)$, write $\mathcal P=(\mathbb P,1)$ and
	\[
	\nu=\frac{\Ov\mu}{\Ov\vr},\qquad
	\kappa_0=\frac{\Ov\kappa}{\Ov\vr\,\Ov c_p},\qquad
	A Y=(-\nu\mathbb P\Delta\vU,-\kappa_0\Delta\Phi).
	\]
	On $\mathcal H=L^2_\sigma(\Omega)\times L^2(\Omega)$ we have
	\[
	\pt Y+AY=\mathcal P F(Y),\qquad
	F(Y)=
	\begin{pmatrix}
		-\vU\cdot\Grad\vU-\alpha(\Phi+\Theta_\infty)\Grad G\\
		-\vU\cdot\Grad(\Phi+\Theta_\infty)+(\Ov\vt\alpha/\Ov c_p)\vU\cdot\Grad G
	\end{pmatrix}.
	\]
	By Lemma~\ref{HL:L} and boundary regularity $\Theta_\infty\in H^m$ for all $m$. Let $\mathcal V=\mathcal H\cap H^1_0$. With $Y_0=(\vU_0,\Theta_0-\Theta_\infty)$ the compatibility conditions read
	\begin{equation}\label{app:compat}
		\begin{gathered}
			Y_1=\mathcal P F(Y_0)-AY_0,\qquad
			Y_2=\mathcal P F'(Y_0)Y_1-AY_1,\\
			Y_0\in H^5\cap\mathcal V,\qquad Y_1\in H^3\cap\mathcal V,\qquad Y_2\in\mathcal V .
		\end{gathered}
	\end{equation}
	The positive self-adjoint operator $A$ has form domain $\mathcal V$ and domain $H^2\cap\mathcal V$ by the Dirichlet Stokes estimate of Abe and Shibata \cite[Theorem~1.1]{AbSh} with $p=2$. Testing $\pt W+AW=f$ by $AW$ on spectral truncations and using the vertical Poincar\'e inequality gives
	\[
	\|W\|_{\mathcal X_T}\le C\big(\|W(0)\|_{H^1}+\|f\|_{L^2(0,T;\mathcal H)}\big),\quad
	\mathcal X_T=C([0,T],\mathcal V)\cap L^2(0,T;D(A))\cap H^1(0,T;\mathcal H).
	\]
	For $Z\in\mathcal X_T$ put $Y(t)=Y_0+tY_1+\int_0^t(t-s)Z(s)\,{\rm d}s$ and map $Z$ to $W$ with
	\[
	W(0)=Y_2,\qquad f=\mathcal P\big(F'(Y)Z+F''(Y)[\pt Y,\pt Y]\big).
	\]
	On a ball of radius $M$, $Y,\pt Y$ are bounded in $C([0,T],H^2)$ with differences bounded by $C\sqrt T\|Z-\widetilde Z\|_{\mathcal X_T}$ for $T\le1$. Since
	$\|\vc v\cdot\Grad w\|_2\le C\|\vc v\|_{H^i}\|w\|_{H^{3-i}}$ for $i=1,2$, the $L^2(0,T;\mathcal H)$ norm and Lipschitz constant of $f$ are at most $C_M\sqrt T$. Take $M>2C\|Y_2\|_{H^1}+1$ and then $T$ small. The map is a contraction into this ball. At its fixed point $\pt Y+AY-\mathcal P F(Y)$ has zero second derivative and vanishing initial value and first derivative by \eqref{app:compat}. Testing the difference of two solutions by their difference gives uniqueness by Gronwall's lemma.
	
	For data in $H^m$ the stationary problems give $H^{m+2}$ for $Y$ and $H^m$ for $\Grad\Pi$. Apply the $H^2$ estimate to horizontal difference quotients, then recover the normal derivatives successively from the divergence constraint, the vertical and horizontal momentum equations and the heat equation. Applying these estimates to $F(Y)-\pt Y$ and $F'(Y)\pt Y-\pt^2Y$, first with $m=1$, then $m=2$, gives $Y,\pt Y\in C([0,T],H^3)\cap L^2(0,T;H^4)$. Two further applications to $Y$ give
	\[
	Y\in C([0,T],H^5)\cap L^2(0,T;H^6),\quad
	\Grad\Pi\in C([0,T],H^3),\quad \Grad\pt\Pi\in L^2(0,T;H^2).
	\]
	Together with $\pt^2Y\in\mathcal X_T$ this proves \eqref{MT:reg}.
	
	For $d=2$, testing by $Y$ bounds $Y$ in $L^\infty(0,T;L^2)\cap L^2(0,T;H^1)$ on finite intervals. Testing by $AY$, we use
	\[
	\|\vU\|_4\|\Grad Y\|_4\|AY\|_2
	\le\tfrac14\|AY\|_2^2+C\|Y\|_2^2\|\Grad Y\|_2^4 .
	\]
	Since $\|Y\|_2^2\|\Grad Y\|_2^2$ is integrable, Gronwall's lemma bounds $Y$ in $\mathcal X_T$. Test the differentiated equations by $A\pt^jY$ for $j=1,2$ in turn. The bounds
	\[
	\|F'(Y)Z\|_2\le C(1+\|Y\|_{H^2})\|Z\|_{H^1},\qquad
	\|F''(Y)[\pt Y,\pt Y]\|_2\le C\|\pt Y\|_{H^1}\|\pt Y\|_{H^2}
	\]
	give the same control of both derivatives. The spatial estimates now allow continuation on every finite interval.
\end{proof}

\subsection{Derivation of the relative energy inequality}\label{app:rei}

\begin{proof}[Proof of Proposition~\ref{RE:P}]
	Omit the index $\ep$ on the solution. Denote the four integrals in \eqref{RE:Eexp}, in order and without their signs, by $\mathcal B,\mathcal M,\mathcal C,\mathcal P$. Then
	\begin{equation}\label{RE:split}
		\int_{\Ome} E_\ep\dx=\mathcal B-\mathcal M+\mathcal C+\mathcal P .
	\end{equation}
	Use \eqref{RE:wb} for $\mathcal B$, test \eqref{RE:wm} by $\uH$ and \eqref{RE:wc} by $\frac12|\uH|^2-\ep^{-2}\gH$, and differentiate $\mathcal P$. With $D_t=\pt+\vu\cdot\Grad$, the velocity terms combine as
	\[
	-\vr D_t\uH\cdot(\vu-\uH)
	=-\vr(\pt\uH+\uH\cdot\Grad\uH)\cdot(\vu-\uH)
	-\vr(\vu-\uH)\otimes(\vu-\uH):\Grad\uH .
	\]
	For the thermodynamic terms \eqref{RE:GD} gives
	\[
	-\vr sD_t\tH-\vr D_t\gH+\pt\pH
	=-\vr(s-\sH)D_t\tH+\Big(1-\frac{\vr}{\rH}\Big)\pt\pH
	-\frac{\vr}{\rH}\vu\cdot\Grad\pH .
	\]
	The gravity terms give $\ep^{-1}\vr\Grad G\cdot(\vu-\uH)$. Substitution proves \eqref{rel_enrgy}.
\end{proof}

\subsection{The divergence equation on sets of fixed height}\label{app:bog}

\begin{proof}[Proof of Lemma~\ref{MT:LB}]
	Write $Y=Y_h\times(0,1)$, $Y_h=\lambda D$ and choose $b\in C^\infty_c(0,1)$ of integral one. Put
	\[
	\Ov f(x_h)=\int_0^1 f(x_h,z)\,{\rm d}z,\qquad
	g=f-\Ov f\,b,\qquad \int_0^1g(x_h,z)\,{\rm d}z=0 .
	\]
	For $k=1$, $\Ov f\in W^{1,p}_0(Y_h)$ by approximation, hence $g\in W^{1,p}_0(Y)$.
	
	\emph{Zero vertical mean.} For $1\le\lambda\le4$ bounded rescaling suffices. For $\lambda\ge4$ cover $Y_h$ by patches $D_j$ of bounded diameter and overlap, each star-shaped with respect to a ball of fixed radius. Use boxes for $Q_\lambda$ and intervals for $A_\lambda$ if $d=2$. For the planar annulus use sectors
	\[
	r<|x_h|<r+1,\qquad |\theta-\theta_0|<1/(2r),\qquad r\ge\lambda/4 .
	\]
	Choose radial overlaps comparable to one and angular overlaps comparable to $1/r$, fitting the end intervals to the boundary. The ball of radius $1/8$ about $(r+\tfrac12)e_{\theta_0}$ lies in the angular wedge and the outer disk. For $y$ in this ball and $x_h=|x_h|e_\theta$ in the sector,
	$y\cdot e_\theta\ge(r+\tfrac12)\cos(1/(2r))-\tfrac18>r$.
	Hence the segment from $x_h$ to $y$ avoids the inner disk.
	
	Take a subordinate partition of unity $\varphi_j(x_h)$ vanishing near the artificial boundaries, with $|\nabla_h\varphi_j|\le C$. The factor $1/|x_h|$ offsets the angular derivatives of size $O(r)$. On $Y_j=D_j\times(0,1)$, $\varphi_jg\in W^{k,p}_0(Y_j)$ has zero mean. Extend the local solutions by zero. By \eqref{MT:Bog} and bounded overlap,
	\[
	\vc v=\sum_j\mathcal B_{Y_j}[\varphi_jg],\quad \Div\vc v=g,\quad
	\|\vc v\|_{W^{k+1,p}_0(Y)}^p
	\le C\sum_j\|\varphi_jg\|_{W^{k,p}(Y_j)}^p\le C\|f\|_{W^{k,p}(Y)}^p .
	\]
	
	\emph{Vertical mean.} Since $\Ov f$ has zero mean on each component, take
	$\vc w(x_h)=\lambda\mathcal B_D[\Ov f(\lambda\cdot)](x_h/\lambda)$, using the primitive from the left endpoint on intervals. Then $\operatorname{div}_h\vc w=\Ov f$. Rescaling \eqref{MT:Bog} and using Poincar\'e's inequality on $D$ for $k=1$ gives
	\[
	\|\vc w\|_{L^p(Y_h)}\le C\lambda\|\Ov f\|_{L^p(Y_h)},\qquad
	\|\nabla_h^{m+1}\vc w\|_{L^p(Y_h)}\le C\|\nabla_h^m\Ov f\|_{L^p(Y_h)},\quad 0\le m\le k .
	\]
	Thus $\mathcal B_Y[f]=\vc v+(\vc w\,b,0)\in W^{k+1,p}_0(Y)$ is linear, has divergence $f$ and satisfies the asserted estimate.
\end{proof}

\subsection{The errors due to the cut-off}\label{app:res}

\begin{proof}[Proof of Lemma~\ref{CV:Lres}]
	Subtract \eqref{OB} multiplied by $\zeta_\ep$ from \eqref{CV:resU}, \eqref{CV:resT}. The convection terms follow from $\vU_\ep=\zeta_\ep\vU+\vc w_\ep$. For the diffusion terms use the product rule and $\Delta\Theta_H=\Delta\Theta_\infty=0$. Since
	\[
	\Theta_\ep-\Theta=\Theta_H-\Theta_\infty-(1-\zeta_\ep)(\Theta-\Theta_\infty),\quad
	\Theta_\ep-\zeta_\ep\Theta=(1-\zeta_\ep)\Theta_H+\zeta_\ep(\Theta_H-\Theta_\infty),
	\]
	the support assertion follows. Write $\lambda=\lambda_\ep$ and $\mathcal Z_\ep=(\Pi-\langle\Pi\rangle_{A_\ep})\nabla_h\zeta_\ep$.
	
	For $d=3$, Poincar\'e's inequality on $A_\ep$ gives $\|\mathcal Z_\ep\|_{L^2(A_\ep)}\le C\|\Grad\Pi\|_{L^2(A_\ep)}$. For $d=2$ let $\Pi^\pm$ be the means on $A_\ep^\pm=A_\ep\cap\{\pm x_1>0\}$. Subtracting these means separately gives
	\[
	\|\mathcal Z_\ep\|_{L^2(A_\ep)}\le C\|\Grad\Pi\|_{L^2(A_\ep)}
	+C\lambda^{-1/2}|\Pi^+-\Pi^-| .
	\]
	Average $\Pi(x_1,z)-\Pi(-x_1,z)=\int_{-x_1}^{x_1}\partial_1\Pi(s,z)\,{\rm d}s$ over $A_\ep^+$. Splitting at $|s|=\sqrt\lambda$ and applying Cauchy-Schwarz,
	\[
	|\Pi^+-\Pi^-|\le C\lambda^{1/4}\|\Grad\Pi\|_{L^2(\Omega)}
	+C\lambda^{1/2}\|\Grad\Pi\|_{L^2(\{|x_h|>\sqrt\lambda\})}.
	\]
	Thus for $\lambda\ge16$ in either dimension,
	\begin{equation}\label{app:twoends}
		\|\mathcal Z_\ep\|_{L^2(A_\ep)}
		\le C\|\Grad\Pi\|_{L^2(\{|x_h|>\sqrt\lambda\})}
		+C\lambda^{-1/4}\|\Grad\Pi\|_{L^2(\Omega)} .
	\end{equation}
	By Lemma~\ref{MT:LB} and $|\nabla_h\zeta_\ep|\le C/\lambda$,
	\[
	\|\vc w_\ep\|_{W^{1,q}(A_\ep)}\le C\|\vU\|_{L^q(A_\ep)},\quad q=2,5,\qquad
	\|\pt\vc w_\ep\|_{L^2(A_\ep)}\le C\|\pt\vU\|_{L^2(A_\ep)} .
	\]
	In particular $\vc w_\ep$ is uniformly bounded by zero extension and Sobolev embedding. By \eqref{HL:dec}, \eqref{HL:per} and $L_\ep\ge2\lambda$, the $L^2(\Ome)$ norms of $(1-\zeta_\ep)\Theta_H$ and $\zeta_\ep D^k(\Theta_H-\Theta_\infty)$, $k=0,1$, are bounded by $Ce^{-\gamma\lambda/8}$. Using \eqref{MT:reg} and estimating the divergence in $W^{-1,2}(\Ome)$, we find
	\[
	\begin{aligned}
		\|\mathcal R^{\vU}_\ep\|_{W^{-1,2}(\Ome)}
		&\le C\big(\|(\pt\vU,\vU,\Grad\vU)\|_{L^2(A_\ep)}
		+\|\mathcal Z_\ep\|_{L^2(A_\ep)}+e^{-\gamma\lambda/8}\big),\\
		\|\mathcal R^\Theta_\ep\|_{L^2(\Ome)}
		&\le C\big(\|\vU\|_{L^2(A_\ep)}+\|\Theta-\Theta_\infty\|_{W^{1,2}(A_\ep)}+e^{-\gamma\lambda/8}\big).
	\end{aligned}
	\]
	Taking $L^2(0,T)$ norms and using \eqref{app:twoends} and \eqref{CV:tail} proves \eqref{CV:resb}.
\end{proof}

\subsection{Expansion of the relative energy inequality}\label{app:algebra}

With $\mathcal J_i$ in the order of the six terms on the right of \eqref{rel_enrgy}, Proposition~\ref{RE:P} reads
\begin{equation}\label{CV:REI}
	\mathcal E_\ep(\tau)-\mathcal E_\ep(0)+\frac{1}{\ep^2}\int_0^\tau\int_{\Ome}
	\tH\sigma(\vr_\ep,\vt_\ep,\Grad\vu_\ep)\dxdt
	\le\int_0^\tau\sum_{i=1}^6\mathcal J_i\dt .
\end{equation}
For a.a. $t$, split $\mathcal J_2=\mathcal J_2^G+\mathcal J_2^M$, where
\begin{equation}\label{CV:J}
	\mathcal J_2^G=\frac1\ep\int_{\Ome}\vr_\ep\Grad G\cdot(\vu_\ep-\uH)\dx,\quad
	\mathcal J_2^M=-\int_{\Ome}\vr_\ep(\pt\uH+\uH\cdot\Grad\uH)\cdot(\vu_\ep-\uH)\dx .
\end{equation}
\emph{Step 1. Gravity.} Since $\pt\pH=0$ and $\Grad\pH=\ep\vr_{s,\ep}\Grad G$ by \eqref{CV:Rdef},
\[
\mathcal J_2^G+\mathcal J_6
=\int_{\Ome}\frac{\vr_\ep R_\ep}{\rH}\Grad G\cdot\vu_\ep\dx
-\frac1\ep\int_{\Ome}\vr_\ep\Grad G\cdot\uH\dx .
\]
Use $\int_{\Ome}\vr_{s,\ep}\Grad G\cdot\vU_\ep\dx=0$, $\uH=\vU_\ep+\ep\vc V_\ep$ and
$\vr_\ep/\rH=1+\ep(R^{\rm sol}-R_\ep)/\rH$. Then
\begin{equation} \label{CV:s1}
	\begin{aligned}
		\mathcal{J}_2^G + \mathcal{J}_6 = & - \int_{\Ome} (R^{\rm sol} - R_\ep) \Grad G \cdot \vU_\ep \dx
		+ \int_{\Ome} \frac{\vr_\ep R_\ep}{\rH} \Grad G \cdot (\vu_\ep - \uH) \dx \\
		& + \ep \int_{\Ome} \frac{(R^{\rm sol} - R_\ep) R_\ep}{\rH} \Grad G \cdot \vU_\ep \dx
		- \int_{\Ome} \vr_\ep \Grad G \cdot \vc{V}_\ep \dx
		+ \ep \int_{\Ome} \frac{\vr_\ep R_\ep}{\rH} \Grad G \cdot \vc{V}_\ep \dx .
	\end{aligned}
\end{equation}

\emph{Step 2. Acceleration.} By \eqref{CV:test},
$\pt\uH+\uH\cdot\Grad\uH=\pt\vU_\ep+\vU_\ep\cdot\Grad\vU_\ep+\ep\vc W_\ep$,
where $\vc W_\ep$ is the acceleration correction in $I_2$. Split $\vr_\ep=\Ov\vr+(\vr_\ep-\Ov\vr)$ in front of the first two terms. For the part with $\Ov\vr$ use \eqref{CV:resU} and integrate the stress by parts. Since $\Div\vU_\ep=0$ and $\vU_\ep=0$ on the plates,
\begin{equation} \label{CV:I3}
	\int_{\Ome} \Grad \Pi_\ep \cdot (\vu_\ep - \uH) \dx = I_3 - \ep \int_{\Ome} \Grad \Pi_\ep \cdot \vc{V}_\ep \dx .
\end{equation}
Substitution gives
\begin{equation} \label{CV:s2}
	\begin{aligned}
		\mathcal{J}_2^M = & \ I_3 + \int_{\Ome} \Ov{\mathbb{S}}(\Grad \vU_\ep) : \Grad (\vu_\ep - \uH) \dx
		+ \int_{\Ome} \Ov{\vr} \alpha \Theta_\ep \Grad G \cdot (\vu_\ep - \uH) \dx
		- \big\langle \mathcal{R}^{\vU}_\ep, \vu_\ep - \uH \big\rangle \\
		& - \int_{\Ome} (\vr_\ep - \Ov{\vr}) \big( \pt \vU_\ep + \vU_\ep \cdot \Grad \vU_\ep \big) \cdot (\vu_\ep - \uH) \dx
		- \ep \int_{\Ome} \Grad \Pi_\ep \cdot \vc{V}_\ep \dx \\
		& - \ep \int_{\Ome} \vr_\ep \big( \pt \vc{V}_\ep + \vU_\ep \cdot \Grad \vc{V}_\ep + \vc{V}_\ep \cdot \Grad \vU_\ep + \ep \vc{V}_\ep \cdot \Grad \vc{V}_\ep \big) \cdot (\vu_\ep - \uH) \dx .
	\end{aligned}
\end{equation}

\emph{Step 3. Viscous terms.} The viscous dissipation in \eqref{CV:REI}, the viscous part of $\mathcal{J}_1$, and the second term of \eqref{CV:s2} give
\begin{equation} \label{CV:s3}
	\begin{aligned}
		\frac{\tH}{\vt_\ep} \mathbb{S}(\vt_\ep, \Grad \vu_\ep) : \Grad \vu_\ep
		& - \mathbb{S}(\vt_\ep, \Grad \vu_\ep) : \Grad \uH
		- \Ov{\mathbb{S}}(\Grad \vU_\ep) : \Grad (\vu_\ep - \uH) \\
		= & \Big( \frac{\tH}{\vt_\ep} - 1 \Big) \mathbb{S}(\vt_\ep, \Grad \vu_\ep) : \Grad \vu_\ep
		+ \Big( \frac{\vt_\ep}{\tH} - 1 \Big) \mathbb{S}(\tH, \Grad \uH) : \Grad \uH \\
		& + \Big( \mathbb{S}(\tH, \Grad \uH) - \mathbb{S}(\vt_\ep, \Grad \vu_\ep) \Big) : \Grad (\uH - \vu_\ep) \\
		& - \Big( \Ov{\mathbb{S}}(\Grad \vU_\ep) - \mathbb{S}(\tH, \Grad \uH) \Big) : \Grad (\vu_\ep - \uH)
		- \Big( \frac{\vt_\ep}{\tH} - 1 \Big) \mathbb{S}(\tH, \Grad \uH) : \Grad \uH .
	\end{aligned}
\end{equation}
The first two lines on the right are the viscous terms in \eqref{CV:red}. The last line is minus the integrand of $I_{5,1}$.

\emph{Step 4. Heat flux.} The heat dissipation in \eqref{CV:REI} and $\mathcal{J}_4$ give
\begin{equation} \label{CV:s4}
	\begin{aligned}
		\frac{1}{\ep^2} \frac{\tH \kappa(\vt_\ep) |\Grad \vt_\ep|^2}{\vt_\ep^2}
		- \frac{1}{\ep^2} \frac{\kappa(\vt_\ep)}{\vt_\ep} \Grad \vt_\ep \cdot \Grad \tH
		= & \frac{1}{\ep^2} \Big( 1 - \frac{\tH}{\vt_\ep} \Big) \frac{\vc{q} \cdot \Grad \vt_\ep}{\vt_\ep}
		+ \frac{1}{\ep^2} \Big( 1 - \frac{\vt_\ep}{\tH} \Big) \frac{\hat{\vc{q}} \cdot \Grad \tH}{\tH} \\
		& + \frac{1}{\ep^2} \Big( \frac{\vc{q}}{\vt_\ep} - \frac{\hat{\vc{q}}}{\tH} \Big) \cdot \Grad (\tH - \vt_\ep)
		- \frac{1}{\ep^2} \hat{\vc{q}} \cdot \Grad \frac{\vt_\ep}{\tH} .
	\end{aligned}
\end{equation}
Move the last term to the right. Since $\hat{\vc q}=-\ep\kappa(\tH)\Grad\Theta_\ep$ and $\vt_\ep/\tH-1=\ep(\Theta^{\rm sol}-\Theta_\ep)/\tH\in W^{1,2}_0(\Ome)$, integration by parts gives
\begin{equation} \label{CV:s4b}
	\frac{1}{\ep^2} \int_{\Ome} \hat{\vc{q}} \cdot \Grad \frac{\vt_\ep}{\tH} \dx
	= \int_{\Ome} \frac{\Div \big( \kappa(\tH) \Grad \Theta_\ep \big)}{\tH} (\Theta^{\rm sol} - \Theta_\ep) \dx
	= \frac{\Ov{\kappa}}{\Ov{\vt}} \int_{\Ome} \Delta \Theta_\ep \, (\Theta^{\rm sol} - \Theta_\ep) \dx + I_{5,2} .
\end{equation}

\emph{Step 5. $\mathcal{J}_3$ and $\mathcal{J}_5$.} We have
\[
\pt \tH + \vu_\ep \cdot \Grad \tH = \ep \big( \pt \Theta_\ep + \vU_\ep \cdot \Grad \Theta_\ep \big) + \ep^2 \vc{V}_\ep \cdot \Grad \Theta_\ep + \ep (\vu_\ep - \uH) \cdot \Grad \Theta_\ep .
\]
By \eqref{FL:Maxwell}, the linear terms at $(\Ov\vr,\Ov\vt)$ read
\begin{equation} \label{CV:s5}
	\begin{aligned}
		\mathcal{J}_3 = & \int_{\Ome} \Big( \frac{\Ov{p}_\vt}{\Ov{\vr}} (R^{\rm sol} - R_\ep) - \frac{\Ov{\vr} \Ov{c}_v}{\Ov{\vt}} (\Theta^{\rm sol} - \Theta_\ep) \Big) \big( \pt \Theta_\ep + \vU_\ep \cdot \Grad \Theta_\ep \big) \dx \\
		& - \int_{\Ome} \vr_\ep (s - \sH) \vc{V}_\ep \cdot \Grad \Theta_\ep \dx + I_{5,3} .
	\end{aligned}
\end{equation}
In $\mathcal J_5$ use $\Div\uH=\ep\Div\vc V_\ep$ and integrate $\pH\Div\vc V_\ep$ by parts, using $\Grad\pH=\ep\vr_{s,\ep}\Grad G$ and $\vc V_\ep|_{\partial Q_\ep}=0$. This gives
\begin{equation} \label{CV:s6}
	\mathcal{J}_5 = - \int_{\Ome} \Big( \Ov{p}_\vr (R^{\rm sol} - R_\ep) + \Ov{p}_\vt (\Theta^{\rm sol} - \Theta_\ep) \Big) \Div \vc{V}_\ep \dx
	+ \int_{\Ome} \vr_{s,\ep} \Grad G \cdot \vc{V}_\ep \dx + I_{5,5} .
\end{equation}
The second term of \eqref{CV:s6} and the fourth term of \eqref{CV:s1} give
\begin{equation} \label{CV:s6b}
	\int_{\Ome} (\vr_{s,\ep} - \vr_\ep) \Grad G \cdot \vc{V}_\ep \dx = - \ep \int_{\Ome} R^{\rm sol} \Grad G \cdot \vc{V}_\ep \dx .
\end{equation}

{
	The remaining linear terms are combined in the proof of Proposition~\ref{CV:Pred}, see \eqref{CV:s7}.
}
{To identify $I_5$, the last line of \eqref{CV:s3} changes sign when moved to the right, giving $I_{5,1}$. The heat flux, entropy and pressure remainders in \eqref{CV:s4b}, \eqref{CV:s5} and \eqref{CV:s6} are $I_{5,2}$, $I_{5,3}$ and $I_{5,5}$, respectively. The convective part of $\mathcal J_1$, the second and third terms of \eqref{CV:s1}, and the third and fifth terms of \eqref{CV:s2} give $I_{5,4}$.}

\section*{Acknowledgements}
The work of N.C. is supported by the NAWA ULAM grant BPN/SEL/2025/1/00005/U/00001. The work of M.P. was supported by the Czech Science Foundation (GA\v CR), Grant Agreement 24--11034S. The Institute of Mathematics of the Academy of Sciences of the Czech Republic is supported by RVO:67985840. The authors would like to thank Prof. Eduard Feireisl (AV\v{C}R) for the problem suggestion and discussions.  

\IfFileExists{ref.bib}{%
	\bibliography{ref}
	\bibliographystyle{siam}
}{}

\end{document}